\documentclass[10pt,letterpaper,twoside,reqno]{amsart}

\usepackage[T1]{fontenc}
\usepackage{lmodern}
\usepackage{amsmath,amssymb,mathtools}
\usepackage{mathrsfs}
\DeclareFontFamily{U}{rsfs}{\skewchar\font127}
\DeclareFontShape{U}{rsfs}{m}{n}{<-6> rsfs5 <6-8> rsfs7 <8-> rsfs10}{}
\usepackage{tikz-cd}
\usepackage{enumitem}
\usepackage{booktabs,tabularx}
\usepackage{needspace}
\usepackage{cite}
\usepackage{xcolor}
\usepackage[hidelinks,hyperfootnotes=false,colorlinks,linkcolor=blue,anchorcolor=blue,citecolor=blue]{hyperref}
\usepackage{microtype}
\usepackage{etoolbox}
\makeatletter
\let\egv@displayopen\[
\def\[{\@ifnextchar\begin{\egv@displayopen}{\egv@fitdisplay}}
\long\def\egv@fitdisplay#1\]{\begin{gather*}#1\end{gather*}}
\makeatother
\AtBeginEnvironment{thebibliography}{\let\small\footnotesize}

\numberwithin{equation}{section}
\newcommand{\numberthis}{\refstepcounter{equation}\tag{\theequation}}

\newtheorem{theorem}{Theorem}[section]
\newtheorem{proposition}[theorem]{Proposition}
\newtheorem{lemma}[theorem]{Lemma}
\newtheorem{corollary}[theorem]{Corollary}
\theoremstyle{definition}
\newtheorem{definition}[theorem]{Definition}
\newtheorem{setup}[theorem]{Set-up}
\newtheorem{conjecture}[theorem]{Conjecture}
\newtheorem{question}[theorem]{Question}
\newtheorem{example}[theorem]{Example}
\theoremstyle{remark}
\newtheorem{remark}[theorem]{Remark}

\theoremstyle{plain}
\newtheorem*{maintheoremA}{Theorem A}
\newtheorem*{maintheoremB}{Theorem B}
\newtheorem*{maintheoremC}{Theorem C}
\newtheorem*{maintheoremD}{Theorem D}

\newcommand{\Pic}{\operatorname{Pic}}
\newcommand{\Supp}{\operatorname{Supp}}
\newcommand{\Ann}{\operatorname{Ann}}
\newcommand{\codim}{\operatorname{codim}}
\newcommand{\rk}{\operatorname{rk}}
\newcommand{\length}{\operatorname{length}}
\newcommand{\Ext}{\operatorname{Ext}}
\newcommand{\Hom}{\operatorname{Hom}}
\newcommand{\cl}{\operatorname{cl}}
\newcommand{\ch}{\operatorname{ch}}
\newcommand{\td}{\operatorname{td}}
\newcommand{\cO}{\mathcal O}
\newcommand{\cP}{\mathcal P}
\newcommand{\cH}{\mathcal H}
\newcommand{\cI}{\mathcal I}
\newcommand{\cD}{\mathcal D}

\newcommand{\FM}{\mathrm{FM}}
\newcommand{\Coh}{\operatorname{Coh}}
\newcommand{\End}{\operatorname{End}}
\newcommand{\cHom}{\mathcal Hom}
\newcommand{\cExt}{\mathcal Ext}
\newcommand{\Tor}{\operatorname{Tor}}
\newcommand{\EGV}{\mathsf{EGV}}
\newcommand{\FS}{\mathsf S}
\newcommand{\depth}{\operatorname{depth}}

\title[Extremal GV sheaves]{Extremal generic vanishing sheaves}
\subjclass[2020]{Primary 14K05; Secondary 14F08, 14F17}
\keywords{Generic vanishing, abelian varieties, Fourier--Mukai transform,
derived categories, self-extensions}
\author{Yuesen Chen}
\address{Department of Mathematical Sciences, Chongqing University of Technology}
\email{otomihs@gmail.com}
\date{}
\hypersetup{
  pdftitle={Extremal generic vanishing sheaves},
  pdfauthor={Yuesen Chen},
  pdfsubject={Extremal generic vanishing, derived equivalence, and minimal self-extensions},
  pdfkeywords={Abelian varieties, generic vanishing, Fourier--Mukai transform, derived equivalence, self-extensions}
}

\begin{document}

\begin{abstract}
Let $A$ be a complex abelian variety of dimension $g$, and write
$\widehat F$ for the symmetric Fourier--Mukai transform of $F$. A
non-zero generic vanishing (GV) sheaf $F$ on $A$ is extremal if
$\dim\Supp F+\dim\Supp\widehat F=g$, the smallest possible sum. The
extremal sheaves of fixed support dimension $d$, together with the
zero sheaf, form an abelian category $\EGV_d(A)$ of finite length.
In analogy with Beilinson's realization theorem for holonomic
$\mathcal D$-modules, we identify $D^b(\EGV_d(A))$ with the full
subcategory of $D^b(A)$ of complexes whose cohomology sheaves belong
to $\EGV_d(A)$. We also prove a factorization theorem for morphisms in
$D^b(A)$ between extremal sheaves of different support dimensions.
For $g>0$, every extremal sheaf $F$ with $\End_A(F)=\mathbb C$
satisfies $\dim_{\mathbb C}\Ext_A^1(F,F)\ge g$. Equality holds exactly
when $F$ is, up to translation, a line bundle in $\Pic^0(B)$ on an
abelian subvariety $B\subseteq A$. For $g\ge3$, we recover $A$ and the
reduced supports of all objects from $\EGV_1(A)$ as a
$\mathbb C$-linear abelian category.
\end{abstract}

\maketitle

\tableofcontents

\section*{Introduction}
\label{sec:introduction}

A non-zero function and its Fourier transform cannot both be
concentrated on small sets. For a non-zero function $f$ on a finite
abelian group $G$, the uncertainty principle \cite{DS89} reads
\[
 |\Supp f|\cdot|\Supp\widehat f|\ge|G|.
\]
Equality holds precisely when $f$ is, up to a scalar, a character of $G$
restricted to a coset of a subgroup and extended by zero
\cite[\S1]{Tao05}. The functions of minimal uncertainty
are exactly those that come from subgroups.

Let $A$ be a complex abelian variety of dimension $g$ and let
$\widehat A=\Pic^0(A)$. The Fourier--Mukai transform takes the place of
the Fourier transform, and dimensions take the place of cardinalities.
Suppose that the symmetric Fourier--Mukai transform $\widehat F$ of a
non-zero coherent sheaf $F$, defined below, is again a sheaf. Then
Proposition~\ref{lem:uncertainty} gives
\[
 \dim\Supp F+\dim\Supp\widehat F\ge g.
\]
What are the sheaves of minimal uncertainty, for which equality holds?

The first examples are the line bundles in $\Pic^0(B)$ on an abelian
subvariety $B\subseteq A$, and their translates. There are many more.
Every integral curve in $A$ supports such a sheaf, and so does every
Brill--Noether locus $W_d(C)$, $0<d<g$, in the Jacobian of a smooth
projective curve $C$ of genus $g$. Still, these sheaves have a rigid
structure. Together with the zero sheaf, those of a fixed
support dimension form an abelian category, which computes its own
extensions as holonomic $\cD$-modules do. Abelian subvarieties, the
analogues of subgroups, reappear through the simple objects whose space
of first-order deformations has the smallest dimension. Finally, the category of extremal
sheaves supported on curves determines $A$ when $g\ge3$, although the
derived category $D^b(A)$ does not even distinguish $A$ from
$\widehat A$.

\subsection*{Extremal sheaves}

Green and Lazarsfeld \cite{GL87,GL91} introduced generic vanishing.
A coherent sheaf $F$ on $A$ is a \emph{GV sheaf} if its cohomological
support loci
\[
 V^i(A,F)=\{\alpha\in\widehat A\mid H^i(A,F\otimes P_\alpha)\ne0\}
\]
satisfy $\codim_{\widehat A}V^i(A,F)\ge i$ for every $i>0$.
Here $P_\alpha$ denotes the line bundle corresponding to $\alpha$.
Hacon \cite{Hac04} and Pareschi--Popa \cite{PP03,PP11a,PP11b}
related this condition to the Fourier--Mukai transform \cite{Muk81}.
Let $\Phi_A:D^b(A)\to D^b(\widehat A)$ be the transform with
kernel the normalized Poincar\'e bundle. Following Schnell
\cite{Sch22}, we use the symmetric transform
\[
 \FM_A=\Phi_A\circ\mathbf R\cHom_A(-,\cO_A[g]):
 D^b(A)^{\mathrm{op}}\longrightarrow D^b(\widehat A).
\]
Then $F$ is GV if and only if $\FM_A(F)\in\Coh(\widehat A)$
\cite{Hac04,PP11a,Sch22}. In this case we write $\widehat F=\FM_A(F)$.
The inequality above follows from Grothendieck vanishing and
\cite[Proposition~3.15]{PP11a}. We call a non-zero GV sheaf
$F$ \emph{extremal} if equality holds. For $0\le d\le g$,
let $\EGV_d(A)\subset\Coh(A)$ consist of zero and the extremal GV
sheaves of support dimension $d$.

At the two ends we find familiar objects. For $d=0$ we obtain the sheaves
of finite length and for $d=g$ the homogeneous vector bundles
\cite{Muk78,Muk81}. Here are some examples in between.
\begin{itemize}
\item Let $i:B\hookrightarrow A$ be the inclusion of an abelian subvariety
of dimension $d$ and let $P\in\Pic^0(B)$. Then $i_*P\in\EGV_d(A)$, and
$\widehat{i_*P}$ is the structure sheaf of a translate of the kernel of
$\widehat A\to\widehat B$ (Example~\ref{ex:subvariety-line-bundle}).
Thus $i_*P$ is the analogue of a character on a subgroup.
\item Let $i:Z\hookrightarrow A$ be the inclusion of a reduced curve,
possibly singular or reducible. There are line bundles $L$ on $Z$ with
$H^0(Z,L)=H^1(Z,L)=0$, and $i_*L\in\EGV_1(A)$ for each of them
(Corollary~\ref{cor:reduced-curves}).
\item Let $A$ be the Jacobian of a smooth projective curve $C$ of genus $g\ge2$ and let
$0<d<g$. Then $W_d(C)$ supports a simple object of $\EGV_d(A)$ of rank
one. Its transform is supported, up to sign, on a translate of
$W_{g-d}(C)$ (Example~\ref{ex:Wd-simple-EGV}).
\end{itemize}

\subsection*{An abelian category}

GV sheaves are not in general closed under kernels in $\Coh(A)$.
For instance, if $g>0$, both $\cO_A$ and $k(0)$ are GV, but the
kernel of $\cO_A\twoheadrightarrow k(0)$ has Euler characteristic
$-1$ and hence is not GV. Both sheaves in this example are
extremal, so extremality alone does not help. Their supports, however,
have different dimensions. Once the support dimension is fixed, kernels
and cokernels stay in the category.

\begin{maintheoremA}
Let $0\le d\le g$.
\begin{enumerate}[label=\textup{(\roman*)}]
\item $\EGV_d(A)$ is a full abelian subcategory of $\Coh(A)$.
It has finite length and is closed under extensions. Its kernels
and cokernels are computed in $\Coh(A)$.
\item Every non-zero object of $\EGV_d(A)$ is Cohen--Macaulay and pure
of dimension $d$.
\item The ordinary and symmetric Fourier--Mukai transforms
induce exact equivalences
\[
 \begin{aligned}
 R^d\Phi_A &: \EGV_d(A)\xrightarrow{\sim}
                    \EGV_{g-d}(\widehat A),\\
 \FM_A &: \EGV_d(A)^{\mathrm{op}}\xrightarrow{\sim}
                    \EGV_{g-d}(\widehat A).
 \end{aligned}
\]
\end{enumerate}
\end{maintheoremA}

By \textup{(iii)}, Fourier duality exchanges the support dimensions $d$
and $g-d$.
A non-zero object of $\EGV_d(A)$ is simple if and only if it has
no non-zero proper GV subsheaf (Proposition~\ref{prop:EGV-category}).

The assertion about kernels and cokernels comes from an uncertainty
principle for complexes. Put $\Supp K=\bigcup_i\Supp\cH^i(K)$ for
$K\in D^b(A)$. By Theorem~\ref{thm:dr-derived-support}, every non-zero
$K$ satisfies
\[
 \dim\Supp K+\dim\Supp\Phi_A(K)\ge g,
\]
and the extremal complexes are those built from extremal sheaves:
\[
 \left.
 \begin{aligned}
 \dim\Supp K&\le d\\
 \dim\Supp\Phi_A(K)&\le g-d
 \end{aligned}
 \right\}
 \quad\Longleftrightarrow\quad
 \cH^i(K)\in\EGV_d(A)\quad\text{for all }i.
\]
Here we use the ordinary transform, whose support for a GV sheaf is the
negative of that of the symmetric transform. The cone of a morphism in
$\EGV_d(A)$ satisfies the two bounds, so its cohomology sheaves, the kernel
and the cokernel, are again in $\EGV_d(A)$. In contrast with the
perverse coherent $t$-structures used by Popa \cite[\S3]{Pop12} for GV
sheaves, the standard $t$-structure suffices here.

\subsection*{Does the category know its own extensions?}

Since $\EGV_d(A)$ is closed under extensions in $\Coh(A)$, it has the
correct groups $\Ext^1$. Higher extensions are more delicate. A
class in $\Ext_A^q(F,G)$ is represented by an exact sequence of coherent
sheaves whose middle terms need not be extremal. For holonomic
$\cD$-modules, Beilinson \cite{Beil87} proved that the
corresponding problem does not arise. We prove the
same for extremal sheaves.

Write $D^b_{\mathrm{supp}\le d}(A)$ for the full subcategory of
$D^b(A)$ of complexes $K$ with $\dim\Supp K\le d$, and
$D^b_{\EGV_d(A)}(A)$ for that of complexes $K$ with
$\cH^i(K)\in\EGV_d(A)$ for all $i$.

\begin{maintheoremB}
The inclusion $\EGV_d(A)\hookrightarrow\Coh(A)$ induces an
equivalence of triangulated categories
\[
 D^b(\EGV_d(A))\xrightarrow{\sim}D^b_{\EGV_d(A)}(A)=
 D^b_{\mathrm{supp}\le d}(A)
 \cap\Phi_A^{-1}D^b_{\mathrm{supp}\le g-d}(\widehat A).
\]
\end{maintheoremB}

In particular, $\Ext^q_{\EGV_d(A)}(F,G)\simeq\Ext_A^q(F,G)$ for
all $F,G\in\EGV_d(A)$ and $q\ge0$. By
Theorem~\ref{thm:dr-derived-support}, the standard $t$-structure of
$D^b(A)$ restricts to $D^b_{\EGV_d(A)}(A)$, with heart $\EGV_d(A)$.

As in \cite{Beil87}, we have to efface each class in $\Ext_A^q(F,G)$
with $q>0$. That is, we need a monomorphism $G\hookrightarrow Y$ in
$\EGV_d(A)$ under which the class maps to zero in $\Ext_A^q(F,Y)$. The
difficulty is that both $Y$ and its transform must have small support. We induct on $d$. The key step
(Lemma~\ref{lem:dr-moving}) embeds $F$ in a sheaf $V$ which contains
many subsheaves $N\in\EGV_d(A)$ with $V/N\in\EGV_{d-1}(A)$. Given
$Y\in\EGV_d(A)$, we can move $N$ inside $V$ until $\Supp\widehat N$ and
$\Supp\widehat Y$ share no component.

The main tool is a factorization theorem. It shows that morphisms
$F\to G[n]$ in $D^b(A)$ between extremal sheaves of different support
dimensions pass through all the dimensions in between. Let $F\in\EGV_a(A)$ and $G\in\EGV_b(A)$, and let $r$ be an
integer between $a$ and $b$, or more generally any integer $0\le r\le g$ with
\[
 \dim(\Supp F\cap\Supp G)\le r\le
       \codim_{\widehat A}(\Supp\widehat F\cap\Supp\widehat G).
\]
Then every non-zero morphism $F\to G[n]$ factors as $F\to H[p]\to G[n]$ with
$H\in\EGV_r(A)$, and the possible shifts are precisely
\[
 \max(r-a,0)\le p\le n-\max(b-r,0)
\]
(Theorem~\ref{thm:dr-intermediate-slice} and
Corollary~\ref{cor:dr-all-shifts}). For fixed $G$ and finitely many
$F$, one can choose the intermediate objects simultaneously
(Corollary~\ref{cor:dr-uniform-intermediate}).

\subsection*{Subgroups revisited}

On a finite abelian group, minimal uncertainty alone singles out the
characters on cosets of subgroups. On $A$ this is no longer
enough. Among the extremal sheaves with scalar endomorphisms, those that
come from abelian subvarieties are the ones whose space of first-order
deformations has the smallest possible dimension.

\begin{maintheoremC}
Let $g>0$ and $F\in\EGV_d(A)$ with $\End_A(F)=\mathbb C$. Then
\[
 \dim_{\mathbb C}\Ext_A^1(F,F)\ge g.
\]
Equality holds if and only if $F\simeq t_a^*i_*P$ for some
$d$-dimensional abelian subvariety $i:B\hookrightarrow A$, some point
$a\in A$ and some line bundle $P\in\Pic^0(B)$.
\end{maintheoremC}

The $g$ dimensions have a geometric meaning. Translating $B$ in $A$
accounts for $g-d$ of them, and varying $P$ in $\Pic^0(B)$ for the
other $d$. For any other extremal sheaf with scalar endomorphisms, the space
of first-order deformations has dimension greater than $g$.
In the equality case $F$ is simple in $\EGV_d(A)$ and
$\dim_{\mathbb C}\Ext_A^q(F,F)=\binom gq$ for all $q\ge0$.
For $0<d<g$, Theorems~B and~C show that $\EGV_d(A)$ detects
whether $A$ contains an abelian subvariety of dimension $d$
(Corollary~\ref{cor:self-ext-detects-subvarieties}).

\Needspace{8\baselineskip}
\subsection*{How much of \texorpdfstring{$A$}{A} does the category remember?}

Mukai's equivalence $D^b(A)\simeq D^b(\widehat A)$ \cite{Muk81} shows
that the derived category does not determine $A$, since $A$ and
$\widehat A$ need not be isomorphic. By Theorem~A\textup{(iii)}, the
same equivalence acts on extremal sheaves, but there it exchanges $d$ and
$g-d$. The category $\EGV_d(A)$ thus cannot distinguish $(A,d)$ from
$(\widehat A,g-d)$. For $d=1$ and $g\ge3$ this is the only ambiguity, and
the category recovers $A$ together with the reduced supports of all its
objects.

\begin{maintheoremD}
Let $B$ be a complex abelian variety, $0<d<g$ and $0<e<\dim B$.
Suppose there is a $\mathbb C$-linear exact equivalence
\[
 \Psi:\EGV_d(A)\xrightarrow{\sim}\EGV_e(B).
\]
\begin{enumerate}[label=\textup{(\roman*)}]
\item We have $\dim B=g$ and $e\in\{d,g-d\}$.
In particular, $2d=g\iff 2e=g$.
\item Suppose $g\ge3$ and $d\in\{1,g-1\}$. Then $B\simeq A$
if $e=d$, and $B\simeq\widehat A$ if $e=g-d$, as abelian varieties.

More precisely, put $(A',T_A)=(A,\mathrm{id})$ if $d=1$ and
$(A',T_A)=(\widehat A,R^{g-1}\Phi_A)$ if $d=g-1$, and define
$(B',T_B)$ similarly in terms of $e$. For the equivalence
\[
 \Psi'=T_B\circ\Psi\circ T_A^{-1}:
 \EGV_1(A')\xrightarrow{\sim}\EGV_1(B')
\]
there is a unique isomorphism of varieties $f:A'\xrightarrow{\sim}B'$ such that
\[
 f(\Supp F)=\Supp\Psi'(F)\qquad\text{for every }F\in\EGV_1(A').
\]
\end{enumerate}
\end{maintheoremD}

In Theorem~D, the distinction between isomorphisms of varieties and
isomorphisms of abelian varieties is essential. Translation acts on $\EGV_1(A')$ by
an exact autoequivalence, so the supports cannot single out
the origin. The equivalence determines $f$ uniquely, and
$f-f(0)$ is an isomorphism of abelian varieties.

\Needspace{7\baselineskip}
How does one find the points of $A$ in an abstract category? We first
recover the dimensions. The Yoneda global dimension of $\EGV_d(A)$ is
$g$. For any fixed non-zero $F\in\EGV_d(A)$, the first non-zero
extension degrees give the smaller of $d$ and $g-d$,
\[
 \max_{\substack{G\ \mathrm{simple}\\\Ext^\bullet(F,G)\ne0}}\min\{q\ge0\mid \Ext^q(F,G)\ne0\}
 =\min(d,g-d).
\]
For $g\ge3$ and $d=1$, the rest of the reconstruction uses only first
extensions. Write $h(F,T)=\dim_{\mathbb C}\Ext^1(F,T)$.
\begin{itemize}
\item \emph{Curves.} We have $\Supp F\subseteq\Supp G$ precisely when
$h(F,T)$ stays bounded as $T$ ranges over simple objects with $h(G,T)=0$.
\item \emph{Points.} If $\Supp F\cap\Supp T$ is finite, then
$h(F,T)=\length(F\otimes\cExt_A^{g-1}(T,\cO_A))$. Two reduced curves $U,V$
with no common component meet in a single reduced point exactly when
$h(F,T)=1$ for some $F,T$ with $\Supp F=U$ and $\Supp T=V$. Such crossings
recover the points of $A$, and then the tangent directions and the line
bundles on smooth curves.
\item \emph{Algebraic structure.} For a line bundle $F$ on a suitable smooth
curve $C$, the middle terms of the self-extensions $0\to F\to E\to F\to0$
recover a linear system embedding $C$ in projective space.
\end{itemize}
An equivalence $\Psi:\EGV_1(A)\xrightarrow{\sim}\EGV_1(B)$ preserves the
numbers $h(F,T)$, so it induces a bijection $A\to B$ on points. The
linear systems show that it is a morphism on many curves, and addition on
$A$ extends this to all of $A$.

We conjecture that the supports can also be recovered for
$2\le d\le g/2$ (Conjecture~\ref{conj:egv-torelli}).

\subsection*{Numerical criteria and convolution}

Extremality can be read off from a single Hilbert polynomial. A non-zero
GV sheaf $F$ belongs to $\EGV_d(A)$ if and only if
$\chi(A,F\otimes L^t)=\kappa t^d$ for some ample $L$ and $\kappa>0$, or
equivalently $\ch(F)=\ch_{g-d}(F)$ in $H^\bullet(A,\mathbb Q)$
(Theorem~\ref{thm:chern-moment-criterion}). This has an
arithmetic consequence. If
$i:\Theta\hookrightarrow A$ is a smooth theta divisor and
$0\ne i_*E\in\EGV_{g-1}(A)$, then $E$ is locally free and every
prime $p\le g/2$ divides its rank
(Theorem~\ref{thm:theta-rank-singularities}).

New extremal sheaves arise by convolution.
Let $F_i\in\EGV_{d_i}(A)$ for $1\le i\le n$ and let
$d=\sum_i d_i\le g$. If $\dim\bigcap_i\Supp\widehat F_i\le g-d$,
then Theorem~\ref{thm:convolution-proper-intersection} gives
\[
 K=F_1\star\cdots\star F_n\in\EGV_d(A),\qquad
 \widehat K\simeq\widehat F_1\otimes\cdots\otimes\widehat F_n.
\]
For $n=2$ the bound holds after a general $\Pic^0(A)$-twist of either factor.

\subsection*{The analogy with holonomic \texorpdfstring{$\cD$}{D}-modules}

Holonomic $\cD$-modules are also defined by equality in a dimension bound,
Bernstein's inequality for the characteristic variety. The following table
compares the two theories.

\par\medskip
\noindent
\begin{minipage}{\linewidth}
\noindent
Let $X$ be a smooth complex quasi-projective variety of dimension $g$.
The dimension inequalities below apply to any non-zero coherent
$\cD_X$-module $M$ and any non-zero coherent sheaf $F$ on $A$.

\medskip
\small
\setlength{\tabcolsep}{4pt}
\renewcommand{\arraystretch}{1.26}
\noindent
\begin{tabularx}{\linewidth}{@{}
  >{\raggedright\arraybackslash}p{.222\linewidth}
  >{\raggedright\arraybackslash}p{.337\linewidth}
  >{\raggedright\arraybackslash}X@{}}
\toprule
\textbf{Property} & \textbf{Holonomic $\cD_X$-modules} & $\EGV_d(A)$ \\
\midrule
Full subcategory of & Coherent $\cD_X$-modules & $\Coh(A)$ \\
Dimension bound
  & $\dim\operatorname{Ch}(M)\ge g$
  & $\dim\Supp F+\dim\Supp\Phi_A(F)\ge g$ \\
Extremal case
  & $\dim\operatorname{Ch}(M)=g$
  & Equality with $\dim\Supp F=d$ \\
\midrule
Abelian & Yes & Yes (Theorem~A) \\
Finite length & Yes & Yes (Theorem~A) \\
Cohen--Macaulay property
  & As a $\cD_X$-module
  & As a coherent $\cO_A$-module \\
Exact contravariant duality
  & Holonomic duality
  & CM duality and the symmetric Fourier--Mukai transform \\
Fourier transform
  & Preserves holonomicity for the Weyl algebra
  & $R^d\Phi_A:\EGV_d(A)\xrightarrow{\sim}\EGV_{g-d}(\widehat A)$ \\
Derived realization
  & Beilinson's theorem \cite{Beil87}
  & Theorem~B \\
Support cycles
  & Characteristic cycle in $T^*X$
  & Fundamental cycles $[F]_d$ and~$[\widehat F]_{g-d}$ \\
\midrule
Geometric description of simple objects
  & Intermediate extensions of irreducible integrable connections on smooth locally closed subvarieties
    \cite[Theorem~3.4.2]{HTT08}
  & A general geometric classification remains open \\
Decomposition theorem
  & For projective direct images under suitable purity or semisimplicity hypotheses
    \cite[Theorem~1.4.1]{Moc11}
  & A general analogue remains open \\
\bottomrule
\end{tabularx}
\end{minipage}
\par

\subsection*{Organization}

Sections~\ref{sec:FM-background} and~\ref{sec:extremal-category}
establish Theorem~A. Section~\ref{sec:chern-moment-geometry} gives
the numerical criteria. We prove Theorem~B in
Section~\ref{sec:beilinson-equivalence} and Theorems~C and~D in
Section~\ref{sec:minimal-self-extensions}.
Section~\ref{sec:open-questions} contains open questions on minimal Euler
characteristics, on ranks of extremal sheaves on theta divisors and on
Theorem~D in higher support dimensions.

\Needspace{10\baselineskip}
\section{Preliminaries}
\label{sec:FM-background}

\subsection{Conventions and Fourier--Mukai transforms}
\begin{setup}\label{setup:ambient}
Throughout the paper, let $A$ be a complex abelian variety of
dimension $g$. Let $\widehat A=\Pic^0(A)$ be its dual and let
$\cP$ be the normalized Poincar\'e bundle on $A\times\widehat A$.
For each abelian variety, fix a non-zero invariant volume form
to trivialize its canonical bundle. On products use the exterior
products of these forms.
\end{setup}

Write $D^b(A)=D^b(\Coh(A))$. We use cohomological shifts,
so $\cH^i(E[n])=\cH^{i+n}(E)$. We write $D^{[a,b]}(A)$ for the
full subcategory of complexes $K$ with $\cH^i(K)=0$ for
$i\notin[a,b]$, and similarly for $D^{\le a}(A)$ and $D^{\ge a}(A)$.
Let $\Supp K=\bigcup_i\Supp\cH^i(K)$. We use the conventions
\[
 \dim\varnothing=-\infty,\qquad \codim\varnothing=+\infty.
\]

For $x\in A$, let $t_x:A\to A$ be translation, $t_x(y)=y+x$.
Write $[-1]_A$ for inversion.
For a point $x$, let $k(x)$ be its residue field. When $x$ is
closed, we also write $k(x)$ for the skyscraper sheaf at $x$.
For a complex vector space $V$, let
$V^\vee=\Hom_{\mathbb C}(V,\mathbb C)$.

Let $p_A$ and $p_{\widehat A}$ be the projections from
$A\times\widehat A$. For $\alpha\in\widehat A$, let
$P_\alpha=\cP|_{A\times\{\alpha\}}$. For a point $\alpha\in\widehat A$,
let $i_\alpha:\operatorname{Spec}k(\alpha)\to\widehat A$ be the canonical
morphism.
We use Schnell's convention for the symmetric Fourier--Mukai
transform \cite{Sch22} (see also \cite[\S\S2.1--2.3]{Par25}).
We set
\[
 \Phi_A:D^b(A)\longrightarrow D^b(\widehat A),\qquad
 E\longmapsto\mathbf Rp_{\widehat A*}(p_A^*E\otimes\cP),
 \\
 \Delta_A:D^b(A)^{\mathrm{op}}\longrightarrow D^b(A),\qquad
 E\longmapsto\mathbf R\cHom_A(E,\cO_A[g]),
 \\
 \FM_A=\Phi_A\circ\Delta_A:
 D^b(A)^{\mathrm{op}}\longrightarrow D^b(\widehat A).
\]
Let $\Phi_{\widehat A}:D^b(\widehat A)\to D^b(A)$ be the ordinary
Fourier--Mukai transform with the normalized Poincar\'e bundle
on $\widehat A\times A$. For
$E\in D^b(A)$ and $G\in D^b(\widehat A)$, Mukai's inversion theorem
\cite[Theorem~2.2]{Muk81} gives
\begin{equation}\label{eq:ordinary-Mukai-composition}
 \Phi_{\widehat A}\Phi_A(E)\simeq[-1]_A^*E[-g],\qquad
 \Phi_A\Phi_{\widehat A}(G)\simeq[-1]_{\widehat A}^*G[-g].
\end{equation}
The identities $([-1]_A\times\operatorname{id}_{\widehat A})^*\cP\simeq\cP^\vee$
and $(\operatorname{id}_A\times[-1]_{\widehat A})^*\cP\simeq\cP^\vee$ give
\begin{equation}\label{eq:ordinary-inversion}
 \Phi_A([-1]_A^*E)\simeq[-1]_{\widehat A}^*\Phi_A(E),\qquad
 \Phi_{\widehat A}([-1]_{\widehat A}^*G)\simeq[-1]_A^*\Phi_{\widehat A}(G).
\end{equation}
By Mukai's theorem and Grothendieck duality, $\FM_A$ is an exact
anti-equivalence with quasi-inverse $\FM_{\widehat A}$
\cite[Theorem~1.1]{Sch22}.

For a coherent sheaf $F$, write $h^i(A,F)=\dim H^i(A,F)$ and
\[
 V^i(A,F)=\{\alpha\in\widehat A\mid H^i(A,F\otimes P_\alpha)\ne0\}.
\]
We say that $F$ is \emph{GV} if $\codim_{\widehat A}V^i(A,F)\ge i$
for every $i>0$ \cite{Hac04,PP11a}. By
\cite[Corollary~3.12]{PP11a}, this holds exactly when $\FM_A(F)$
is a sheaf. In this case we write $\widehat{F}=\FM_A(F)$.
The hat on a sheaf always denotes the symmetric transform.

Let $F$ be GV. By biduality, $\widehat{F}$ is GV and
$\widehat{\widehat{F}}\simeq F$. For each closed point
$\alpha\in\widehat A$, we have
\[
 \widehat{F}\otimes k(\alpha)
 \simeq H^0(A,F\otimes P_{-\alpha})^\vee.
\]
The support and rank of $\widehat{F}$ are given by
\begin{equation}\label{eq:hat-support-rank}
 \Supp(\widehat{F})=-V^0(A,F),\qquad
 \rk(\widehat{F})=\chi(A,F).
\end{equation}
Its derived dual satisfies
\begin{equation}\label{eq:symmetric-duality}
 \mathbf R\cHom_{\widehat A}(\widehat{F},\cO_{\widehat A})
  \simeq[-1]_{\widehat A}^*\Phi_A(F).
\end{equation}
Biduality, the fiber identity, and the support equality follow from
\cite[Theorem~1.1, Equation~(3) and Equation~(10)]{Sch22}.
For the rank formula and \eqref{eq:symmetric-duality}, see
\cite[Proposition~1.6 and Equation~(4)]{Par12} and
\cite[Remark~3.13]{PP11a}.
The first equality in \eqref{eq:hat-support-rank} is set-theoretic.
In particular, $V^0(A,F)\ne\varnothing$ for any non-zero GV sheaf
$F$ \cite[Lemma~1.12(a)]{Par12}.

\subsubsection*{WIT and cohomological conventions}
For a coherent sheaf $E$, write
$R^j\Phi_A(E)=\cH^j(\Phi_A(E))$. The sheaf satisfies
\emph{WIT$_i$} (the weak index theorem in degree $i$) if
$R^j\Phi_A(E)=0$ for $j\ne i$, i.e.,
$\Phi_A(E)\simeq R^i\Phi_A(E)[-i]$. In this case we call
$R^i\Phi_A(E)$ its \emph{WIT transform} \cite{Muk81}. The zero
sheaf satisfies WIT$_i$ for any $i$.

For coherent sheaves $E,G$ on a scheme $Z$, we write
$\Hom_Z(E,G)$ and $\Ext_Z^j(E,G)$ for the global groups.
We write $\cHom_Z(E,G)$ and $\cExt_Z^j(E,G)$ for the
corresponding sheaves. For $E,G\in D^b(Z)$ and $n\in\mathbb Z$, set
\[
 \Ext_Z^n(E,G)=\Hom_{D^b(Z)}(E,G[n]).
\]
For $E,G\in\Coh(Z)$, we have $\Ext_Z^n(E,G)=0$ for $n<0$.
For a coherent sheaf $G$ on $Z$, its ordinary sheaf dual is
$G^\vee=\cHom_Z(G,\cO_Z)$.

A perfect complex $K$ on $Z$ has \emph{cohomological amplitude}
in $[a,b]$ if $\cH^i(K)=0$ for $i\notin[a,b]$. It has
\emph{Tor amplitude} in $[a,b]$ if $\cH^i(\mathbf L z^*K)=0$
for every $i\notin[a,b]$ and every geometric point $z$ of $Z$.

\subsubsection*{Purity, duality and support}
A non-zero coherent sheaf $F$ is \emph{pure of dimension $d$}
if $\dim\Supp G=d$ for every $0\ne G\subseteq F$. A coherent
sheaf $G$ on $Z$ is \emph{Cohen--Macaulay} (CM) if
$\depth_{\cO_{Z,z}}G_z=\dim_{\cO_{Z,z}}G_z$ for all
$z\in\Supp G$, where the right side is the dimension of the
local module. It is \emph{maximal Cohen--Macaulay} if
$\depth_{\cO_{Z,z}}G_z=\dim\cO_{Z,z}$ for all such $z$.

Let $X$ be a smooth variety with canonical line bundle $\omega_X$.
For a CM sheaf $G$ of pure codimension $c$, its
\emph{Cohen--Macaulay dual} is $\cExt_X^c(G,\omega_X)$
(see \cite{Eis95} for the conventions in commutative algebra).
On an abelian variety, the chosen
volume form identifies the CM dual with $\cExt_X^c(G,\cO_X)$.

For a coherent sheaf $F$ on $A$, let
$\Supp_{\mathrm{sch}}(F)=V(\Ann_{\cO_A}F)$ be its
scheme-theoretic support. For a closed subscheme $Z$, let $|Z|$
be its underlying closed set and write $Z_{\mathrm{reg}}$ for its
smooth locus. In this notation, $\Supp F=|\Supp_{\mathrm{sch}}(F)|$. We take the rank $\rk(F)$ on $A$.
If $E$ is a sheaf on an integral subscheme $Z$, we write
$\rk_Z(E)$ for its generic rank on $Z$. On a reduced reducible
scheme we specify a single rank only when the generic ranks on the
components agree.

\subsubsection*{Minimality and simplicity}
A non-zero GV sheaf $F$ is \emph{minimal} if it has no GV subsheaf
$0\ne G\subsetneq F$. A \emph{simple object} of an exact category
is a non-zero object with no non-zero proper admissible subobject.

\subsubsection*{Cycles and Chern characters}
We take Chern characters and cycle classes in rational cohomology
\cite{Ful98}. On a smooth projective variety $X$ of dimension $n$,
we write $\ch_j(F)\in H^{2j}(X,\mathbb Q)$ for the component of
$\ch(F)$ in codimension $j$, and $\td(X)$ for the Todd class.
Since $\td(A)=1$, Hirzebruch--Riemann--Roch gives
$\chi(A,F)=\int_A\ch(F)$.

Let $F$ be a coherent sheaf on $X$ with $\dim\Supp F\le e$.
Its cycle in dimension $e$ is
\[
 [F]_e=\sum_\eta
 \length_{\cO_{X,\eta}}(F_\eta)\,[\overline{\{\eta\}}]
 \in Z_e(X),
\]
where $\eta$ runs through the generic points of the $e$-dimensional
components of $\Supp F$ \cite[Example~15.1.5]{Ful98}. We work in
the free abelian group $Z_e(X)$ on the integral subvarieties of
dimension $e$, before passing to rational equivalence. An empty
sum is zero. In particular, $[0]_e=0$ for any $e$.

We denote the cycle class map by
$\cl:Z_e(X)\to H^{2(n-e)}(X,\mathbb Q)$, using the integral class
when integral cohomology is specified. For $\dim\Supp F\le e$,
\cite[Example~18.3.11]{Ful98} gives
\[
 \ch_j(F)=0\quad(j<n-e),\qquad
 \ch_{n-e}(F)=\cl([F]_e).
\]

\subsubsection*{The cohomological Fourier transform}
The normalized Poincar\'e bundle defines a map
\[
 \mathscr F_A:H^\bullet(A,\mathbb Q)\longrightarrow
     H^\bullet(\widehat A,\mathbb Q),\qquad
 \mathscr F_A(\gamma)=p_{\widehat A*}
     \bigl(p_A^*\gamma\,\exp(c_1(\cP))\bigr).
\]
It induces isomorphisms
$H^k(A,\mathbb Q)\xrightarrow{\sim}H^{2g-k}(\widehat A,\mathbb Q)$
\cite[\S1, Proposition~1]{Bea83}, \cite[Lemma~9.23]{Huy06}.
For the analogue on Chow groups, see \cite{Bea83}.
Since $\td(A)=1$,
Grothendieck--Riemann--Roch gives
\begin{equation*}
 \ch(\Phi_A(E))=\mathscr F_A(\ch(E))\qquad(E\in D^b(A)).
\end{equation*}
Our normalization of $\Delta_A$ gives
$\ch_i(\Delta_AE)=(-1)^{g+i}\ch_i(E)$. Thus, for a GV sheaf $F$,
\begin{equation}\label{eq:symmetric-Chern-sign}
 \ch_j(\widehat{F})
   =(-1)^j\mathscr F_A\bigl(\ch_{g-j}(F)\bigr)
 \qquad(0\le j\le g).
\end{equation}

\subsection{Generic vanishing, amplitude, and the support inequality}

In Set-up~\ref{setup:ambient}, we use the GV criterion
\cite[Corollary~3.12]{PP11a} and biduality for the symmetric
Fourier--Mukai transform \cite[Theorem~1.1]{Sch22}.

\begin{proposition}
\label{prop:GV-exactness}
Let $0\to G\to F\to Q\to0$ be an exact sequence of coherent
sheaves on $A$. Suppose that $G$ and $F$ are GV.
\begin{enumerate}[label=\textup{(\roman*)}]
\item The sheaf $Q$ is GV and the symmetric transform gives an
exact sequence
\begin{equation}\label{eq:hat-exact}
 0\longrightarrow\widehat{Q}
 \longrightarrow\widehat{F}
 \longrightarrow\widehat{G}
 \longrightarrow0.
\end{equation}
\item The map $\widehat{F}\to\widehat{G}$ is an isomorphism if and
only if $G\to F$ is an isomorphism.
\end{enumerate}
\end{proposition}

\begin{proof}
For each $\alpha\in\widehat A$, tensor the sequence with
$P_\alpha$ and take cohomology. Since $F$ and $G$ are GV,
we obtain
\[
 V^i(A,Q)\subseteq V^i(A,F)\cup V^{i+1}(A,G),
 \qquad \codim V^i(A,Q)\ge i\quad(i>0),
\]
so $Q$ is GV. Applying $\FM_A$ to the associated triangle
gives \eqref{eq:hat-exact}, proving \textup{(i)}. For
\textup{(ii)}, exactness and biduality give
\[
 \widehat{F}\xrightarrow{\sim}\widehat{G}
 \quad\Longleftrightarrow\quad \widehat{Q}=0
 \quad\Longleftrightarrow\quad Q=0
 \quad\Longleftrightarrow\quad G\xrightarrow{\sim}F.
\]
\end{proof}

\begin{corollary}
\label{cor:minimal-duality}
A non-zero GV sheaf $F$ is minimal if and only if $\widehat{F}$ is minimal.
\end{corollary}

\begin{proof}
Suppose that $\widehat{F}$ is not minimal. Let
$0\ne G\subsetneq\widehat{F}$ be a GV subsheaf.
By Proposition~\ref{prop:GV-exactness}, we have
\[
 0\longrightarrow G\longrightarrow\widehat{F}
 \longrightarrow Q\longrightarrow0,
 \qquad 0\ne Q\text{ GV}.
\]
Applying $\FM_{\widehat A}$ gives
\[
 0\longrightarrow\widehat{Q}\longrightarrow F
 \longrightarrow\widehat{G}\longrightarrow0,
 \qquad \widehat{Q}\ne0,\quad\widehat{G}\ne0.
\]
Thus $F$ is not minimal. Apply this implication to
$\widehat{F}$ and use $\widehat{\widehat{F}}\simeq F$ to obtain
the converse.
\end{proof}

\begin{lemma}
\label{lem:DCC}
Every descending chain of GV subsheaves of a fixed coherent sheaf
stabilizes. In particular, every non-zero GV sheaf contains a
minimal GV subsheaf.
\end{lemma}

\begin{proof}
Let $G_1\supseteq G_2\supseteq\cdots$ be such a chain.
By Proposition~\ref{prop:GV-exactness}, we have
\[
 \widehat{G_1}\twoheadrightarrow\widehat{G_2}
 \twoheadrightarrow\widehat{G_3}\twoheadrightarrow\cdots,
\]
and hence
\[
 \ker(\widehat{G_1}\to\widehat{G_2})
 \subseteq\ker(\widehat{G_1}\to\widehat{G_3})
 \subseteq\cdots.
\]
Since $\widehat{G_1}$ is coherent, the chain of kernels
stabilizes, so $\widehat{G_i}\xrightarrow{\sim}\widehat{G_{i+1}}$
for $i\gg0$. By Proposition~\ref{prop:GV-exactness}\textup{(ii)},
$G_{i+1}=G_i$ for $i\gg0$.
In particular, the non-zero GV subsheaves of a non-zero GV sheaf have a
minimal element.
\end{proof}

\begin{lemma}
\label{lem:FM-support-amplitude}
Let $0\le s\le g$ and let $M$ be a coherent sheaf on $A$ with
$\dim\Supp M\le s$.
\begin{enumerate}[label=\textup{(\roman*)}]
\item $\FM_A(M)$ is perfect and has cohomological and Tor
amplitude contained in $[-s,0]$.
\item If $M$ is GV, then for any closed point
$\alpha\in\widehat A$ we have
\begin{equation}\label{eq:symmetric-Tor-fibre}
 \Tor_i^{\cO_{\widehat A,\alpha}}
   (\widehat{M}_\alpha,k(\alpha))
 \simeq H^i(A,M\otimes P_{-\alpha})^\vee
 \qquad(i\ge0).
\end{equation}
\item If $M$ is GV, then for any $y\in\Supp\widehat{M}$ we have
\begin{equation}\label{eq:pd-from-twist-loci}
 \operatorname{pd}_{\cO_{\widehat A,y}}\widehat{M}_y
   =\max\{i:y\in -V^i(A,M)\}\le s.
\end{equation}
Here the loci $-V^i(A,M)$ are regarded as closed subsets of
$\widehat A$.
\end{enumerate}
\end{lemma}

\begin{proof}
Since $\widehat A$ is smooth, $\FM_A(M)$ is perfect. For any
point $\alpha\in\widehat A$, perfect base change and Serre duality give
\[
 \mathbf L i_\alpha^*\FM_A(M)
 \simeq\mathbf R\Hom_{k(\alpha)}
 \bigl(\mathbf R\Gamma(A_{k(\alpha)},
                  M_{k(\alpha)}\otimes P_{-\alpha}),k(\alpha)\bigr).
\]
Here $M_{k(\alpha)}$ denotes the pullback of $M$ to
$A_{k(\alpha)}$. This is the derived fiber formula of
\cite[Equation~(9) and the proof of Proposition~1.4]{Sch22}.
By Grothendieck vanishing, the complex of global sections has
cohomology in $[0,s]$. Thus $\mathbf L i_\alpha^*\FM_A(M)$
has cohomology in $[-s,0]$ for every $\alpha\in\widehat A$, so
$\FM_A(M)$ has Tor amplitude, and hence cohomological amplitude,
in $[-s,0]$, proving \textup{(i)}. If $M$ is GV and $\alpha$ is closed, taking
$\cH^{-i}$ gives \eqref{eq:symmetric-Tor-fibre}, proving \textup{(ii)}.

For \textup{(iii)}, assume that $M$ is GV and choose a finite
locally free resolution $(E^\bullet,d^\bullet)$ of $\widehat{M}$.
Write $d^j(y)=d^j\otimes k(y)$ for $y\in\widehat A$. Then
\[
 \Tor_i^{\cO_{\widehat A,y}}(\widehat{M}_y,k(y))\ne0
 \quad\Longleftrightarrow\quad
 \rk d^{-i-1}(y)+\rk d^{-i}(y)<\rk E^{-i}.
\]
This rank condition defines a closed locus. By
\eqref{eq:symmetric-Tor-fibre}, it has the same closed points as
$-V^i(A,M)$. Since $\widehat A$ is of finite type over
$\mathbb C$, the two closed sets agree.

For $y\in\Supp\widehat{M}$, a minimal free resolution gives
\[
 \operatorname{pd}_{\cO_{\widehat A,y}}\widehat{M}_y
 =\max\{i\mid\Tor_i^{\cO_{\widehat A,y}}(\widehat{M}_y,k(y))\ne0\}
 =\max\{i\mid y\in -V^i(A,M)\}.
\]
By \textup{(i)}, this maximum is at most $s$, as asserted in
\eqref{eq:pd-from-twist-loci}.
\end{proof}

\begin{proposition}
\label{ext:prop:gv-depth-defect}
\label{lem:uncertainty}
\label{lem:extremal-support-cm}
Let $F$ be a non-zero GV sheaf on $A$.
\begin{enumerate}[label=\textup{(\roman*)}]
\item We have
\begin{equation}\label{eq:uncertainty}
 \dim\Supp F+\dim\Supp\widehat{F}\ge g.
\end{equation}
\item Let $M$ be a non-zero stalk of either $F$ or $\widehat{F}$,
and let $R$ be the local ring at that point on $A$ or $\widehat A$, respectively.
Then
\[
 0\le\dim_RM-\depth_RM
 \le\dim\Supp F+\dim\Supp\widehat{F}-g.
\]
\item The codimensions in $\widehat A$ of the associated points of
$\widehat{F}$ and of $\Supp_{\mathrm{sch}}(\widehat{F})$ lie in
\[
 [g-\dim\Supp\widehat{F},\,\dim\Supp F],
\]
and those in $A$ of the associated points of $F$ and of
$\Supp_{\mathrm{sch}}(F)$ lie in
\[
 [g-\dim\Supp F,\,\dim\Supp\widehat{F}].
\]
\item If equality holds in \eqref{eq:uncertainty}, both sheaves are
Cohen--Macaulay and pure. Their scheme-theoretic supports are
equidimensional and satisfy Serre's condition $(S_1)$.
\item If $\widehat{F}$ is Cohen--Macaulay and pure, then equality holds in
\eqref{eq:uncertainty} exactly when
$V^{\dim\Supp F}(A,F)$ is non-empty.
\end{enumerate}
\end{proposition}

\begin{proof}
For $y\in\Supp\widehat{F}$, let $R=\cO_{\widehat A,y}$ and
$M=\widehat{F}_y$. Each component of $\Supp\widehat{F}$
through $y$ has codimension at least $g-\dim\Supp\widehat{F}$, so
\[
 \dim R-\dim_RM\ge g-\dim\Supp\widehat{F}.
\]
By \eqref{eq:pd-from-twist-loci} in
Lemma~\ref{lem:FM-support-amplitude}\textup{(iii)},
$\operatorname{pd}_RM\le\dim\Supp F$. Auslander--Buchsbaum
\cite[Tag~\texttt{090V}]{StacksProject} therefore yields
\[
 \begin{aligned}
 \dim_RM-\depth_RM
   &=\operatorname{pd}_RM-(\dim R-\dim_RM)\\
   &\le\dim\Supp F+\dim\Supp\widehat{F}-g.
 \end{aligned}
\]
Since $\depth_R M\le\dim_R M$ and $\widehat{F}\ne0$, this
proves \eqref{eq:uncertainty}. Applying the same argument to
$\widehat{F}$ and using $\widehat{\widehat{F}}\simeq F$
gives \textup{(ii)} for the stalks of $F$ as well.

If $y\in\operatorname{Ass}(\widehat{F})$, then $\depth_RM=0$,
so Auslander--Buchsbaum gives
\[
 g-\dim\Supp\widehat{F}
 \le\dim R=\operatorname{pd}_RM\le\dim\Supp F.
\]
Here $\dim R=\codim_{\widehat A}\overline{\{y\}}$. By biduality,
the same argument gives the bounds for $\operatorname{Ass}(F)$.

If $m_1,\ldots,m_t$ generate a finite $R$-module $M$, the map
$r\mapsto(rm_1,\ldots,rm_t)$ induces an injection
$R/\Ann_RM\hookrightarrow M^{\oplus t}$. Applying this to the
stalks of $F$ gives
\begin{equation*}
 \operatorname{Min}(\cO_A/\Ann F)
 \subseteq\operatorname{Ass}(\cO_A/\Ann F)
 \subseteq\operatorname{Ass}(F).
\end{equation*}
The same inclusions hold for $\widehat{F}$ on $\widehat A$.
The bounds therefore extend to the associated points of the two
scheme-theoretic supports, proving \textup{(iii)}.

Suppose equality holds in \eqref{eq:uncertainty}. Then
$\depth_R M=\dim_R M$ in \textup{(ii)}, and each interval in
\textup{(iii)} is a singleton, so both sheaves are
Cohen--Macaulay and pure. Their scheme-theoretic supports are equidimensional and
have no embedded points, so they satisfy $(S_1)$
\cite[Tag~\texttt{0346}]{StacksProject}.
This proves \textup{(iv)}.

\Needspace{5\baselineskip}
For \textup{(v)}, suppose that $\widehat{F}$ is Cohen--Macaulay
and pure. Its codimension is then $g-\dim\Supp\widehat{F}$. For any
closed point $\alpha\in\Supp\widehat{F}$, Auslander--Buchsbaum gives
$\operatorname{pd}_{\cO_{\widehat A,\alpha}}\widehat{F}_\alpha
=g-\dim\Supp\widehat{F}$, so \eqref{eq:pd-from-twist-loci} gives
\[
 \begin{aligned}
 V^i(A,F)&=\varnothing
   &&\bigl(i>g-\dim\Supp\widehat{F}\bigr),\\
 V^{g-\dim\Supp\widehat{F}}(A,F)
   &=-\Supp\widehat{F}\ne\varnothing.
 \end{aligned}
\]
Since $\dim\Supp F\ge g-\dim\Supp\widehat{F}$ by
\eqref{eq:uncertainty}, we obtain
\[
 V^{\dim\Supp F}(A,F)\ne\varnothing
 \quad\Longleftrightarrow\quad
 \dim\Supp F+\dim\Supp\widehat{F}=g,
\]
as required in \textup{(v)}.
\end{proof}

\Needspace{16\baselineskip}
\section{The abelian category of extremal GV sheaves}
\label{sec:extremal-category}

\subsection{GV subobjects and minimality}
\label{sec:rank-one-criterion}

We work in Set-up~\ref{setup:ambient} and fix $0\le d\le g$.

\begin{definition}\label{def:EGV-slice}
A non-zero GV sheaf is \emph{extremal} if equality holds in
\eqref{eq:uncertainty}. Let $\EGV_d(A)$ be the full subcategory of
$\Coh(A)$ consisting of the zero sheaf and the extremal GV sheaves
of support dimension $d$. We call its objects \emph{$\EGV_d$ sheaves}.
\end{definition}

By \eqref{eq:uncertainty}, a GV sheaf $F$ belongs to $\EGV_d(A)$
if and only if
\begin{equation}\label{eq:EGV-bounds}
 \dim\Supp F\le d,\qquad \dim\Supp\widehat{F}\le g-d.
\end{equation}
If $F\ne0$, both inequalities are then equalities. A sequence in
$\EGV_d(A)$ is called short exact if it is short exact in $\Coh(A)$.

\begin{theorem}
\label{thm:extremal-rigidity}
Let $F\in\EGV_d(A)$ and let $G\subseteq F$ be a GV subsheaf.
Put $Q=F/G$.
\begin{enumerate}[label=\textup{(\roman*)}]
\item $G$ is an $\EGV_d$ sheaf.
\item $Q$ is an $\EGV_d$ sheaf.
\item The symmetric transform gives a short exact sequence
\[
 0\longrightarrow\widehat{Q}
 \longrightarrow\widehat{F}
 \longrightarrow\widehat{G}
 \longrightarrow0.
\]
\end{enumerate}
\end{theorem}

\begin{proof}
By Proposition~\ref{prop:GV-exactness}, $Q$ is GV and the sequence
in \textup{(iii)} is exact. Since
$G\hookrightarrow F\twoheadrightarrow Q$ and
$\widehat{Q}\hookrightarrow\widehat{F}\twoheadrightarrow\widehat{G}$,
we have
\[
 \begin{aligned}
 \Supp G\cup\Supp Q&\subseteq\Supp F,
   &\dim\Supp F&\le d,\\
 \Supp\widehat{Q}\cup\Supp\widehat{G}&\subseteq\Supp\widehat{F},
   &\dim\Supp\widehat{F}&\le g-d.
 \end{aligned}
\]
By \eqref{eq:EGV-bounds}, this proves \textup{(i)} and \textup{(ii)}.
\end{proof}

\begin{corollary}
\label{cor:rank-one}
Let $i:Z\hookrightarrow A$ be the inclusion of an integral
subvariety of dimension $d$, and let $E$ be a torsion-free sheaf
of rank one on $Z$. If $i_*E\in\EGV_d(A)$, then $i_*E$ is minimal.
\end{corollary}

\begin{proof}
Let $0\ne G\subseteq i_*E$ be GV. Since $\cI_ZG=0$, we have
$G=i_*E'$ for a non-zero subsheaf
$E'\subseteq E$. Let $\eta$ be the generic point of $Z$.
Since $E$ is torsion-free of rank one, $E'_\eta=E_\eta$.
Thus $\dim\Supp(i_*E/G)<\dim Z$. By
Theorem~\ref{thm:extremal-rigidity}\textup{(ii)},
$i_*E/G\in\EGV_d(A)$, so a non-zero quotient would have
support dimension $d=\dim Z$. Hence $G=i_*E$.
\end{proof}

\begin{remark}
\label{cor:two-sided-cycle}
\label{cor:generic-multiplicity-one}
\label{rem:prime-cycle-integral-support}
Let $0\ne F\in\EGV_d(A)$. If either $[F]_d$ or
$[\widehat{F}]_{g-d}$ is the cycle of an integral subvariety
with multiplicity one, then $F$ is minimal. By
Theorem~\ref{thm:extremal-rigidity} and additivity of generic lengths,
a GV subsheaf $0\ne G\subsetneq F$ with $Q=F/G$ would give
\[
 [F]_d=[G]_d+[Q]_d,\qquad
 [\widehat{F}]_{g-d}=[\widehat{Q}]_{g-d}+[\widehat{G}]_{g-d},
\]
with all four summands non-zero and effective. This is impossible if
one of the left sides is the cycle of an integral subvariety with
multiplicity one.

Let $Z$ be an integral subvariety of dimension $d$. Then
\[
 [F]_d=[Z]\quad\Longleftrightarrow\quad
 \Supp_{\mathrm{sch}}(F)=Z\quad\text{and}\quad\rk_Z(F)=1.
\]
Suppose that $[F]_d=[Z]$. By
Proposition~\ref{ext:prop:gv-depth-defect}, $F$ is pure and
$\Supp_{\mathrm{sch}}(F)$ satisfies $(S_1)$. Purity excludes
any other component of the support. Since the generic length is
one, $\Supp_{\mathrm{sch}}(F)$ is generically reduced. By $(S_1)$ it
is reduced \cite[Tag~\texttt{031R}]{StacksProject}, so it equals $Z$.
The rank on $Z$ equals the generic length, which is one. Purity
also implies that $F$ is torsion-free on $Z$. Conversely, if
$\Supp_{\mathrm{sch}}(F)=Z$ and $\rk_Z(F)=1$, the length at
the generic point of $Z$ is one. The same argument applies to
$\widehat{F}$.
\end{remark}

\subsection{Recognition and abelian structure}

\begin{proposition}
\label{prop:EGV-category}
The category $\EGV_d(A)$ is closed under extensions in $\Coh(A)$.
For the exact structure inherited from $\Coh(A)$ we have the
following assertions.
\begin{enumerate}[label=\textup{(\roman*)}]
\item The symmetric Fourier--Mukai transform induces an exact
anti-equivalence
\[
 \FM_A:\EGV_d(A)^{\mathrm{op}}\xrightarrow{\sim}
                   \EGV_{g-d}(\widehat A).
\]
\item The admissible subobjects of an $\EGV_d$ sheaf are precisely
its GV subsheaves. Every ascending or descending chain of such
subobjects stabilizes, and every $\EGV_d$ sheaf has a finite
composition series.
\item The simple objects of $\EGV_d(A)$ are precisely the
$\EGV_d$ sheaves that are minimal as GV sheaves.
\end{enumerate}
\end{proposition}

\begin{proof}
Let $0\to G\to F\to Q\to0$ be exact in
$\Coh(A)$ with $G,Q\in\EGV_d(A)$. For any $i$ the long exact
cohomology sequence gives
$V^i(A,F)\subseteq V^i(A,G)\cup V^i(A,Q)$, so $F$ is GV.
By Proposition~\ref{prop:GV-exactness}, we have an exact sequence
\[
 0\longrightarrow\widehat{Q}\longrightarrow\widehat{F}
 \longrightarrow\widehat{G}\longrightarrow0.
\]
The two sequences give
\[
 \Supp F=\Supp G\cup\Supp Q,\qquad
 \Supp\widehat{F}=\Supp\widehat{Q}\cup\Supp\widehat{G}.
\]
Hence $F$ satisfies \eqref{eq:EGV-bounds}, which proves closure under
extensions.

We therefore have the inherited exact structure \cite{Bue10}.
The second sequence gives exactness of $\FM_A$, and symmetric
biduality gives the anti-equivalence in \textup{(i)}.

For $G\subseteq F$ with $F\in\EGV_d(A)$,
Theorem~\ref{thm:extremal-rigidity} gives
\[
 G\text{ is admissible}
 \quad\Longleftrightarrow\quad
 G,F/G\in\EGV_d(A)
 \quad\Longleftrightarrow\quad
 G\text{ is GV}.
\]

Ascending chains stabilize by coherence, so each non-zero $\EGV_d$
sheaf has a maximal proper admissible subobject. Descending chains
stabilize by Lemma~\ref{lem:DCC}, so repeating this construction
gives a finite composition series. This proves \textup{(ii)}.
Now \textup{(iii)} follows from the definition of minimality.
\end{proof}

\begin{definition}\label{def:ordinary-WIT}
For $N\in\EGV_d(A)$ put
\[
 \mathbb O_A(N)=R^d\Phi_A(N),\qquad \FS(N)=\Supp\mathbb O_A(N).
\]
We call $\mathbb O_A(N)$ the \emph{ordinary WIT transform} of $N$.
\end{definition}

\begin{proposition}
\label{prop:WIT-identities}
\label{lem:uniform-WIT-support}
Let $N\in\EGV_d(A)$.
\begin{enumerate}[label=\textup{(\roman*)}]
\item The sheaf $N$ satisfies WIT$_d$. More precisely,
\begin{equation}\label{eq:uniform-WIT}
 \Phi_A(N)\simeq\mathbb O_A(N)[-d],\qquad
 \mathbb O_A(N)\simeq[-1]_{\widehat A}^*
       \cExt^d_{\widehat A}(\widehat{N},\cO_{\widehat A}).
\end{equation}
If $N\ne0$, then $\mathbb O_A(N)$ is Cohen--Macaulay of pure dimension
$g-d$. Mukai inversion gives
\begin{equation}\label{eq:balanced-reverse-WIT}
 \Phi_{\widehat A}(\mathbb O_A(N))
   \simeq[-1]_A^*N[-(g-d)].
\end{equation}
\item For any closed point $\alpha\in\widehat A$,
\begin{equation}\label{eq:extremal-local-Betti}
 H^i(A,N\otimes P_\alpha)
  \simeq\Tor_{d-i}^{\cO_{\widehat A,\alpha}}
             (\mathbb O_A(N)_\alpha,k(\alpha))
 \qquad(0\le i\le d).
\end{equation}
\item The cohomological support loci satisfy
\begin{equation}\label{eq:uniform-WIT-support}
\begin{aligned}
 V^0(A,N)=\cdots=V^d(A,N)
   &=\FS(N)=-\Supp\widehat{N},\\
 V^i(A,N)&=\varnothing\qquad(i>d).
\end{aligned}
\end{equation}
\end{enumerate}
\end{proposition}

\begin{proof}
If $N=0$, all terms vanish. Assume $N\ne0$. By
Proposition~\ref{ext:prop:gv-depth-defect}\textup{(iv)},
$N$ and $\widehat{N}$ are Cohen--Macaulay of pure codimensions
$g-d$ and $d$, respectively. By CM duality
\cite[Tag~\texttt{0B5A}]{StacksProject} and
\eqref{eq:symmetric-duality}, we obtain \eqref{eq:uniform-WIT}. In
particular, $\mathbb O_A(N)$ is Cohen--Macaulay, and
$\FS(N)=-\Supp\widehat{N}$ is of pure dimension $g-d$. Mukai's
composition formula \eqref{eq:ordinary-Mukai-composition} gives
\eqref{eq:balanced-reverse-WIT}, proving \textup{(i)}.

For any closed point $\alpha\in\widehat A$, derived base change in
\eqref{eq:uniform-WIT} gives
\[
 \mathbf L i_\alpha^*\bigl(\mathbb O_A(N)[-d]\bigr)
 \simeq\mathbf R\Gamma(A,N\otimes P_\alpha).
\]
For $0\le i\le d$, taking $\cH^i$ gives
\[
 \begin{aligned}
 H^i(A,N\otimes P_\alpha)
 &\simeq\cH^{i-d}(\mathbf L i_\alpha^*\mathbb O_A(N))\\
 &=\Tor_{d-i}^{\cO_{\widehat A,\alpha}}
       (\mathbb O_A(N)_\alpha,k(\alpha)),
 \end{aligned}
\]
which proves \textup{(ii)}.

If $\alpha\in\FS(N)$, a minimal free resolution of
$\mathbb O_A(N)_\alpha$ has length $d$ by Auslander--Buchsbaum.
Its terms in degrees $0,\ldots,d$ are non-zero and its
differentials vanish after tensoring with $k(\alpha)$. All
the Tor groups in \eqref{eq:extremal-local-Betti} are therefore non-zero
for $\alpha\in\FS(N)$, and they vanish for $\alpha\notin\FS(N)$.
For $i>d$, Grothendieck vanishing gives $V^i(A,N)=\varnothing$.
This proves \textup{(iii)}.
\end{proof}

We give two criteria for membership in $\EGV_d(A)$, one in terms
of the cohomological support loci and one in terms of $\Phi_A$.

\begin{theorem}
\label{thm:extremal-recognition}
\label{ext:thm:total-locus-recognition}
\label{lem:balanced-WIT-recognition}
Let $N$ be a coherent sheaf on $A$ and let $0\le d\le g$.
The following conditions are equivalent.
\begin{enumerate}[label=\textup{(\roman*)}]
\item $N\in\EGV_d(A)$.
\item $\dim\Supp N\le d$ and
      $\codim_{\widehat A}\bigl(\bigcup_{i\ge0}V^i(A,N)\bigr)\ge d$.
\item There exists a coherent sheaf $M$ on $\widehat A$ such that
\begin{equation*}
 \dim\Supp N\le d,\qquad
 \Phi_A(N)\simeq M[-d],\qquad
 \dim\Supp M\le g-d.
\end{equation*}
\end{enumerate}
Under these conditions, $\mathbb O_A(N)\in\EGV_{g-d}(\widehat A)$, and
every $M$ as in \textup{(iii)} is isomorphic to $\mathbb O_A(N)$.
\end{theorem}

\begin{proof}
If $N=0$, then \textup{(i)}--\textup{(iii)} hold with $M=0$.
Assume $N\ne0$.

\emph{Step 1.} In this step we prove
\textup{(i)}$\Leftrightarrow$\textup{(ii)}. For any closed point
$\alpha\in\widehat A$, derived base change gives
\[
 \cH^i(\mathbf L i_\alpha^*\Phi_A(N))\simeq H^i(A,N\otimes P_\alpha).
\]
By Nakayama's lemma applied to a minimal free complex over
$\cO_{\widehat A,\alpha}$,
$\Phi_A(N)_\alpha\simeq0$ if and only if
$\mathbf L i_\alpha^*\Phi_A(N)\simeq0$. It follows that
\begin{equation}\label{eq:total-locus}
 \bigcup_{i\ge0}V^i(A,N)=\Supp\Phi_A(N).
\end{equation}
Assume \textup{(ii)}. By Grothendieck vanishing,
$V^i(A,N)=\varnothing$ for $i>\dim\Supp N$.
For $1\le i\le\dim\Supp N$, the inclusion
$V^i(A,N)\subseteq\bigcup_{j\ge0}V^j(A,N)$ gives
$\codim_{\widehat A}V^i(A,N)\ge d\ge i$. Hence $N$ is GV.
By \eqref{eq:uncertainty}, we have
\[
 \begin{aligned}
 \dim\Supp N
 &\le d\le\codim_{\widehat A}\Bigl(\bigcup_{i\ge0}V^i(A,N)\Bigr)\\
 &\le\codim_{\widehat A}V^0(A,N)
   =\codim_{\widehat A}\Supp\widehat{N}
   \le\dim\Supp N.
 \end{aligned}
\]
All these inequalities are equalities, which proves \textup{(i)}.

Conversely, for a GV sheaf $N$, \eqref{eq:symmetric-Tor-fibre}
gives
\[
 \bigcup_{i\ge0}V^i(A,N)=V^0(A,N)=-\Supp\widehat{N},
\]
so \textup{(i)} implies \textup{(ii)}.

\emph{Step 2.} In this step we prove
\textup{(i)}$\Rightarrow$\textup{(iii)}$\Rightarrow$\textup{(ii)}
and the last assertion. If \textup{(i)} holds,
Proposition~\ref{prop:WIT-identities} gives \textup{(iii)} with
$M=\mathbb O_A(N)$. If \textup{(iii)} holds, taking $\cH^d$ of the given
isomorphism gives $M\simeq R^d\Phi_A(N)$. By \eqref{eq:total-locus},
\[
 \bigcup_{i\ge0}V^i(A,N)=\Supp\Phi_A(N)=\Supp M,
\]
so the two support bounds in \textup{(iii)} imply \textup{(ii)}.

Finally, assume \textup{(i)}. By \eqref{eq:total-locus} on $\widehat A$
and \eqref{eq:balanced-reverse-WIT},
\[
 \bigcup_{i\ge0}V^i(\widehat A,\mathbb O_A(N))
   =\Supp\Phi_{\widehat A}(\mathbb O_A(N))
   =-\Supp N\subseteq A.
\]
Since $\dim\Supp N=d$, this locus has codimension $g-d$ in $A$. As
$\dim\FS(N)=g-d$, the implication
\textup{(ii)}$\Rightarrow$\textup{(i)} on $\widehat A$ gives
$\mathbb O_A(N)\in\EGV_{g-d}(\widehat A)$.
\end{proof}

\begin{corollary}
\label{thm:ordinary-WIT-equivalence}
For any $0\le d\le g$, the functor $\mathbb O_A=R^d\Phi_A$
defines an exact covariant equivalence
\[
 \mathbb O_A:\EGV_d(A)\xrightarrow{\sim}
       \EGV_{g-d}(\widehat A)
\]
with quasi-inverse $[-1]_A^*\circ\mathbb O_{\widehat A}$, where
$\mathbb O_{\widehat A}=R^{g-d}\Phi_{\widehat A}$ on
$\EGV_{g-d}(\widehat A)$.
\end{corollary}

\begin{proof}
By Proposition~\ref{prop:WIT-identities} and
Theorem~\ref{thm:extremal-recognition}, every $N\in\EGV_d(A)$ satisfies
both WIT identities \eqref{eq:uniform-WIT} and
\eqref{eq:balanced-reverse-WIT}, and
$\mathbb O_A(N)\in\EGV_{g-d}(\widehat A)$.
Since $R^j\Phi_A(N)=0$ for $j\ne d$, the long exact cohomology
sequence of any short exact sequence in $\EGV_d(A)$ gives
exactness of $\mathbb O_A$.
Mukai's composition and inversion formulas
\eqref{eq:ordinary-Mukai-composition}--\eqref{eq:ordinary-inversion}
give the two quasi-inverse identities.
\end{proof}

For complexes we use the full subcategories of $D^b(A)$ defined by
\[
 \begin{aligned}
 D^b_{\mathrm{supp}\le d}(A)&=\{K:\dim\Supp K\le d\},\\
 D^b_{\EGV_d(A)}(A)&=\{K:\cH^i(K)\in\EGV_d(A)
                              \text{ for every }i\}.
 \end{aligned}
\]

\Needspace{6\baselineskip}
\begin{theorem}\label{thm:dr-derived-support}
\leavevmode
\begin{enumerate}[label=\textup{(\roman*)}]
\item For any non-zero $K\in D^b(A)$ we have
\[
 \dim\Supp K+\dim\Supp\Phi_AK\ge g.
\]
For $0\le d\le g$, equality holds and $\dim\Supp K=d$ if and only if
$\cH^i(K)\in\EGV_d(A)$ for every $i$.
\item For any $0\le d\le g$ we have
\[
 D^b_{\EGV_d(A)}(A)
 =D^b_{\mathrm{supp}\le d}(A)\cap\Phi_A^{-1}
    D^b_{\mathrm{supp}\le g-d}(\widehat A).
\]
This intersection is stable under standard truncations.
\item With the standard $t$-structures restricted from $D^b(A)$ and
$D^b(\widehat A)$, $\Phi_A[d]$ induces a $t$-exact equivalence from the
intersection in \textup{(ii)} to
$D^b_{\EGV_{g-d}(\widehat A)}(\widehat A)$. For any $K$ in this
intersection and any $i\in\mathbb Z$ we have
\[
 \cH^i\bigl((\Phi_AK)[d]\bigr)=\cH^{i+d}(\Phi_AK)
 \simeq\mathbb O_A(\cH^iK).
\]
\end{enumerate}
\end{theorem}

\begin{proof}
For a non-zero complex $E$, let $b(E)=\max\{i:\cH^i(E)\ne0\}$.
If $E\in\Coh(A)$ and $\dim\Supp E\le s$, Grothendieck vanishing
and derived base change give $\Phi_A(E)\in D^{\le s}(\widehat A)$.
For any non-zero $K\in D^b(A)$, we apply this bound to each
$\cH^i(K)$ and induct on the standard truncations of $K$ to obtain
\[
 b(\Phi_AK)\le b(K)+\dim\Supp K.
\]
By Mukai inversion, $\Phi_{\widehat A}\Phi_A(K)\simeq[-1]_A^*K[-g]$.
Applying the same estimate to $\Phi_AK$ on $\widehat A$, we obtain
\[
 b(K)+g=b(\Phi_{\widehat A}\Phi_AK)
 \le b(\Phi_AK)+\dim\Supp\Phi_AK.
\]
Adding gives $\dim\Supp K+\dim\Supp\Phi_AK\ge g$, as in \textup{(i)}.

Suppose $\dim\Supp K\le d$ and $\dim\Supp\Phi_AK\le g-d$.
If $K=0$, then $\cH^i(K)=0\in\EGV_d(A)$ for all $i$. Otherwise
equality holds in both estimates, so
\[
 \dim\Supp K=d,\qquad \dim\Supp\Phi_AK=g-d,\qquad b(\Phi_AK)=b(K)+d.
\]
Let
\[
 T=\Phi_A[d],\qquad T^{-1}\simeq [-1]_A^*\circ\Phi_{\widehat A}[g-d].
\]
Then $b(TK)=b(K)$. After shifting $K$, we may assume $b(K)=0$.

Let $F=\cH^0(K)$ and $G=\cH^0(TK)$, with canonical maps
$u:K\to F$ and $v:TK\to G$. We show that $TF\simeq G$.
Since $\Supp(\tau_{\le-1}K)\cup\Supp F\subseteq\Supp K$, the
bound on the highest cohomology degree gives
\[
 T(\tau_{\le-1}K)\in D^{\le-1}(\widehat A),\qquad
 TF\in D^{\le0}(\widehat A).
\]
In particular, $\cH^0$ and $\cH^1$ of $T(\tau_{\le-1}K)$ vanish.
The long exact sequence of the transformed truncation triangle gives
an isomorphism $\cH^0(Tu):G\xrightarrow{\sim}\cH^0(TF)$. Let
\[
 t:TF\longrightarrow\cH^0(TF)
       \xrightarrow{\cH^0(Tu)^{-1}}G,
\]
where the first arrow is canonical. By naturality of truncation,
$t\circ Tu=v$. Since $\dim\Supp TK\le g-d$, the same argument
applied to $TK$ and $T^{-1}$ gives a map $s:T^{-1}G\to F$ with
$s\circ T^{-1}v=u$, fitting into the two commutative triangles
\[
\begin{tikzcd}[column sep=normal,row sep=normal]
  & TK \arrow[dl,"Tu"'] \arrow[dr,"v"] & \\
  TF \arrow[rr,"t"'] & & G
\end{tikzcd}
\qquad\qquad
\begin{tikzcd}[column sep=normal,row sep=normal]
  & K \arrow[dl,"T^{-1}v"'] \arrow[dr,"u"] & \\
  T^{-1}G \arrow[rr,"s"'] & & F.
\end{tikzcd}
\]
It follows that
\[
 (s\circ T^{-1}t)\circ u=s\circ T^{-1}v=u.
\]
Applying $\cH^0$ and using $\cH^0(u)=\operatorname{id}_F$ shows
that $s\circ T^{-1}t$ acts as the identity on $\cH^0(F)$.
Since $F$ is a sheaf, this determines the endomorphism in $D^b(A)$.
Applying $T$ gives $(Ts)\circ t=\operatorname{id}_{TF}$. Thus $TF$
is a direct summand of the sheaf $G$ in $D^b(\widehat A)$, so $TF\in\Coh(\widehat A)$. Since
$\cH^0(t)$ is an isomorphism, so is $t$. Now $\dim\Supp F\le d$
and $\dim\Supp G\le g-d$, so $F\in\EGV_d(A)$ by
Theorem~\ref{thm:extremal-recognition}\textup{(iii)}.

Since $t\circ Tu=v$, the truncation triangles give
$T(\tau_{\le-1}K)\simeq\tau_{\le-1}(TK)$, so $\tau_{\le-1}K$
satisfies the same two support bounds as $K$. Induction on the
number of non-zero cohomology sheaves gives
$\cH^i(K)\in\EGV_d(A)$ for all $i$.

Conversely, suppose $\cH^i(K)\in\EGV_d(A)$ for all $i$.
By Proposition~\ref{prop:WIT-identities},
$T(\cH^i(K))\simeq\mathbb O_A(\cH^i(K))$. Applying $T$ to the
successive truncation triangles of $K$ gives both support bounds
and the cohomology isomorphisms in \textup{(iii)}.
For $K\ne0$ both bounds are equalities by \textup{(i)}. This
proves the equivalence in \textup{(i)} and the equality in
\textup{(ii)}, whose left side is stable under standard truncations.
Mukai inversion identifies the intersection with its counterpart
on $\widehat A$, and the cohomology formula gives $t$-exactness,
proving \textup{(iii)}.
\end{proof}

To prove closure under kernels and cokernels and thus complete the
proof of Theorem~A, we apply the support characterization to the
cone of a morphism.

\begin{theorem}
\label{thm:kernel-cokernel-compatibility}
\label{thm:EGV-abelian}
\leavevmode
\begin{enumerate}[label=\textup{(\roman*)}]
\item The category $\EGV_d(A)$ is a full abelian subcategory of
$\Coh(A)$ and has finite length. Its kernels, images and cokernels are
computed in $\Coh(A)$.
\item The functors
\[
 \mathbb O_A:\EGV_d(A)\xrightarrow{\sim}\EGV_{g-d}(\widehat A),
 \qquad
 \FM_A:\EGV_d(A)^{\mathrm{op}}\xrightarrow{\sim}\EGV_{g-d}(\widehat A)
\]
are exact equivalences.
\end{enumerate}
\end{theorem}
\begin{proof}
Let $f:F\to G$ be a morphism in $\EGV_d(A)$ and let
$K=\operatorname{Cone}(f)$. Then $\dim\Supp K\le d$. Since
\[
 \Phi_AK\simeq
 \operatorname{Cone}\bigl(\mathbb O_A(f)\bigr)[-d],
\]
we also have $\dim\Supp\Phi_AK\le g-d$.
By Theorem~\ref{thm:dr-derived-support}, $\cH^{-1}K=\ker f$
and $\cH^0K=\operatorname{coker}f$ belong to $\EGV_d(A)$. Their
ordinary WIT transforms are $\ker\mathbb O_A(f)$ and
$\operatorname{coker}\mathbb O_A(f)$, respectively.
Since $\operatorname{im}f=\ker(G\to\operatorname{coker}f)$,
the category is also closed under images. Thus $\EGV_d(A)$ is
abelian and the inclusion is exact. By
Proposition~\ref{prop:EGV-category}, $\EGV_d(A)$ has finite
length, which proves \textup{(i)}.

The same proposition gives the anti-equivalence induced by $\FM_A$,
and Corollary~\ref{thm:ordinary-WIT-equivalence} gives the
equivalence induced by $\mathbb O_A$. This proves \textup{(ii)}.
\end{proof}

\Needspace{7\baselineskip}
\begin{corollary}[Jordan--H\"older]\label{cor:Jordan-Holder}
Every $\EGV_d$ sheaf $F$ has a finite filtration in $\EGV_d(A)$
\[
 0=F_0\subsetneq F_1\subsetneq\cdots\subsetneq F_n=F
\]
with simple successive quotients. These quotients, counted with
multiplicity, are unique up to isomorphism and permutation.
For the zero sheaf the filtration has length zero.
\end{corollary}

\begin{proof}
By Theorem~\ref{thm:EGV-abelian}, $\EGV_d(A)$ is an abelian
category of finite length. Apply the Jordan--H\"older theorem for
abelian categories \cite[Theorem~1.5.4]{EGNO15}.
\end{proof}

\Needspace{8\baselineskip}

\begin{corollary}
\label{cor:extremal-Hom-vanishing}
Let $0\le d\le g$, and let $S,T\in\EGV_d(A)$ be simple objects.
Then, as complex vector spaces,
\[
 \Hom_A(S,T)\simeq
 \begin{cases}
  0, & S\not\simeq T,\\
  \mathbb C, & S\simeq T.
 \end{cases}
\]
\end{corollary}

\begin{proof}
By Theorem~\ref{thm:EGV-abelian}, $\EGV_d(A)$ is abelian.
Since $A$ is projective, the Hom spaces in $\EGV_d(A)$ are
finite-dimensional over $\mathbb C$. The assertion follows from Schur's lemma
\cite[Lemma~1.5.2]{EGNO15}.
\end{proof}

\begin{proposition}
\label{prop:kashiwara-embedding}
Let $Z\subseteq A$ be a closed subscheme of pure dimension $d$.
Let $i:Z\hookrightarrow A$ be the inclusion and let $\cI_Z$ be the
ideal sheaf of $Z$. Set
\[
 \EGV(Z;A)
 :=\{E\in\Coh(Z):i_*E\in\EGV_d(A)\}.
\]
\begin{enumerate}[label=\textup{(\roman*)}]
\item This full subcategory of $\Coh(Z)$ is abelian. Pushforward
induces an exact fully faithful functor
\[
 i_*:\EGV(Z;A)\hookrightarrow\EGV_d(A),
\]
with essential image
\[
 \{F\in\EGV_d(A):\cI_ZF=0\}.
 \numberthis\label{eq:kashiwara-essential-image}
\]
\item For any $0\ne F\in\EGV_d(A)$, put
\[
 Z_{F}:=\Supp_{\mathrm{sch}}(F)
 =V\bigl(\Ann_{\cO_A}(F)\bigr),\qquad
 i_{F}:Z_{F}\hookrightarrow A,
\]
where the arrow denotes the inclusion. Then there is a sheaf
$E_{F}\in\Coh(Z_{F})$, unique up to isomorphism, such that
\[
 F\simeq(i_{F})_*E_{F}.
 \numberthis\label{eq:kashiwara-factorization}
\]
The sheaf $E_{F}$ is faithful, pure of dimension $d$ and
Cohen--Macaulay on $Z_{F}$. It is simple in $\EGV(Z_{F};A)$
if and only if $F$ is simple in $\EGV_d(A)$.
\end{enumerate}
\end{proposition}

\begin{proof}
Since $i$ is a closed immersion, $i_*$ is exact and identifies
$\Coh(Z)$ with $\{F\in\Coh(A):\cI_ZF=0\}$, proving
\eqref{eq:kashiwara-essential-image}. For $f:F\to G$ with
$\cI_ZF=\cI_ZG=0$, we have
$\cI_Z\ker f=\cI_Z\operatorname{coker}f=0$.
By Theorem~\ref{thm:EGV-abelian}, the
essential image is an abelian subcategory of $\EGV_d(A)$ and the
inclusion is exact. This proves \textup{(i)}.

For \textup{(ii)}, let $0\ne F\in\EGV_d(A)$. By
Proposition~\ref{ext:prop:gv-depth-defect},
$Z_{F}$ is pure of dimension $d$ and $F$ is pure and
Cohen--Macaulay. Applying \textup{(i)} to $Z_{F}$ gives
\eqref{eq:kashiwara-factorization} and uniqueness up to isomorphism.

By the definition of $Z_{F}$, we have
$\Ann_{\cO_{Z_{F}}}E_{F}=0$.
Passing to the quotient $\cO_A\to\cO_{Z_{F}}$ preserves the
submodules, support and depth at each stalk, so $E_{F}$ is
pure and Cohen--Macaulay on $Z_{F}$.

Every subobject of $F$ in $\EGV_d(A)$ is annihilated by
$\cI_{Z_{F}}$. Hence the equivalence in \textup{(i)} identifies
the subobjects of $E_{F}$ with those of $F$. This proves
the equivalence of the two simplicity conditions.
\end{proof}

\begin{remark}
\label{rem:simple-support-functions}
Let $F$ be simple in $\EGV_d(A)$ and put
$Z=\Supp_{\mathrm{sch}}(F)$. Then $H^0(Z,\cO_Z)=\mathbb C$.
Write $F=i_*E$ as in Proposition~\ref{prop:kashiwara-embedding}.
By faithfulness of $E$ and
Corollary~\ref{cor:extremal-Hom-vanishing}, we have
\[
 H^0(Z,\cO_Z)\hookrightarrow\End_Z(E)
 \simeq\End_A(F)=\mathbb C.
\]
The image contains the scalars, so the inclusion is an isomorphism.
In particular, $Z$ is connected.
\end{remark}

\begin{corollary}
\label{lem:dr-cm-duality}
\leavevmode
\begin{enumerate}[label=\textup{(\roman*)}]
\item For $0\le s\le g$, the assignment
\[
 F\longmapsto F^\dagger
      :=\cExt_A^{g-s}(F,\cO_A)
\]
defines an exact anti-equivalence
$\EGV_s(A)^{\mathrm{op}}\to\EGV_s(A)$ whose square is naturally
isomorphic to the identity.
\item For $F\in\EGV_s(A)$ we have
\begin{equation}\label{eq:dr-cm-dual-identities}
\begin{aligned}
 \mathbf R\cHom_A(F,\cO_A)
   &\simeq F^\dagger[-(g-s)],\\
 \widehat{F^\dagger}&\simeq\mathbb O_A(F),
 &\mathbb O_A(F^\dagger)&\simeq\widehat{F}.
\end{aligned}
\end{equation}
The supports satisfy
\begin{equation*}
 \Supp F^\dagger=\Supp F,\qquad
 \FS(F^\dagger)
   =-\FS(F).
\end{equation*}
\item For $F\in\EGV_a(A)$ and $G\in\EGV_d(A)$ there are natural
isomorphisms
\begin{equation*}
 \Ext_A^n(F,G)
  \simeq\Ext_A^{\,n-(d-a)}(G^\dagger,F^\dagger)
 \qquad(n\in\mathbb Z).
\end{equation*}
\end{enumerate}
\end{corollary}

\begin{proof}
All formulas hold for $F=0$. Let $0\ne F\in\EGV_s(A)$.
By Proposition~\ref{ext:prop:gv-depth-defect}, $F$ is
Cohen--Macaulay of pure codimension $g-s$. By CM duality
\cite[Tag~\texttt{0B5A}]{StacksProject}, we have the first identity
in \eqref{eq:dr-cm-dual-identities} and
$\Supp F^\dagger=\Supp F$. The same duality gives exactness and
$(F^\dagger)^\dagger\simeq F$. By the definition of the
symmetric transform and \eqref{eq:uniform-WIT},
\[
 \FM_A(F^\dagger)\simeq\Phi_A(F)[s]
   \simeq\mathbb O_A(F).
\]
By Corollary~\ref{thm:ordinary-WIT-equivalence}, the right side
is an $\EGV_{g-s}$ sheaf. Symmetric biduality now gives
$F^\dagger\in\EGV_s(A)$, which proves \textup{(i)}.

Substituting $F^\dagger$ into the identity
$\FM_A(F^\dagger)\simeq\mathbb O_A(F)$ and using CM
biduality, we obtain
$\mathbb O_A(F^\dagger)\simeq\widehat{F}$.
By \eqref{eq:uniform-WIT-support}, this proves the second
support identity in \textup{(ii)}.

For any $n\in\mathbb Z$, derived duality and \textup{(ii)} give
\[
\begin{aligned}
 \Hom_{D^b(A)}(F,G[n])
 &\simeq\Hom_{D^b(A)}\bigl(G^\dagger[-(g-d)-n],
           F^\dagger[-(g-a)]\bigr)\\
 &\simeq\Ext_A^{n-(d-a)}(G^\dagger,F^\dagger).
\end{aligned}
\]
This is \textup{(iii)} by the definition of the Ext groups.
\end{proof}

\begin{remark}\label{rem:extreme-slices}
The $\EGV_0$ sheaves on $A$ are precisely the coherent sheaves
of finite length. For any such sheaf $F$ we have
$V^i(A,F)=\varnothing$ for $i>0$. If $F\ne0$, then
$V^0(A,F)=\widehat A$. By \eqref{eq:symmetric-Tor-fibre} in
Lemma~\ref{lem:FM-support-amplitude}, $\widehat{F}$ is locally
free, and \eqref{eq:hat-support-rank} gives
$\rk(\widehat{F})=\chi(A,F)=\length(F)$. Thus $\EGV_0(A)=\Coh_0(A)$, the category
of coherent sheaves of finite length, with simple objects $k(x)$
for closed points $x\in A$.

By symmetric biduality,
$\EGV_g(A)=\FM_{\widehat A}(\Coh_0(\widehat A))$.
Since CM duality preserves $\Coh_0(\widehat A)$ and lengths
\cite[Tag~\texttt{0B5A}]{StacksProject}, we also have
$\EGV_g(A)=\Phi_{\widehat A}(\Coh_0(\widehat A))$.
Its objects are Mukai's \emph{homogeneous} vector bundles, characterized
by $t_x^*E\simeq E$ for any $x\in A$
\cite{Muk78}, \cite[Example~3.2]{Muk81}. The simple objects in
$\EGV_g(A)$ are the line bundles $P_\alpha\in\Pic^0(A)$.
Hence every homogeneous vector bundle is an iterated extension of
such line bundles.
\end{remark}

\Needspace{6\baselineskip}
We call a coherent sheaf on a projective scheme \emph{acyclic} if all
its cohomology groups vanish. If the support has dimension at most one,
a single acyclic twist suffices for membership in $\EGV_1(A)$. We use
this repeatedly.

\begin{lemma}
\label{lem:acyclic-twist}
Let $g\ge1$ and let $E$ be a coherent sheaf on $A$ with
$\dim\Supp E\le1$. If $E\otimes P_\alpha$ is acyclic for some
$\alpha\in\widehat A$, then $E\in\EGV_1(A)$.
\end{lemma}

\begin{proof}
By Grothendieck vanishing, $V^i(A,E)=\varnothing$ for $i>1$. By
semicontinuity, $V^1(A,E)$ is closed. Since it does not contain
$\alpha$, it has codimension at least one, so $E$ is GV. Since
$\chi(A,E)=\chi(A,E\otimes P_\alpha)=0$, the rank formula
\eqref{eq:hat-support-rank} gives $\dim\Supp\widehat{E}\le g-1$.
Hence $E\in\EGV_1(A)$ by \eqref{eq:EGV-bounds}.
\end{proof}

\begin{proposition}
\label{prop:curve-stability}
\leavevmode
\begin{enumerate}[label=\textup{(\roman*)}]
\item A non-zero one-dimensional GV sheaf $F$ belongs to
$\EGV_1(A)$ if and only if $\chi(A,F)=0$.
\item Every non-zero $F\in\EGV_1(A)$ is pure and Gieseker
semistable for any polarization. Moreover,
\[
 F\text{ is simple in }\EGV_1(A)
 \quad\Longleftrightarrow\quad
 F\text{ is Gieseker stable for every polarization}.
\]
Gieseker stability for one polarization already implies that $F$ is simple.
\item Let $i:C\hookrightarrow A$ be the inclusion of a smooth
connected curve of genus $g_C$. Let $E$ be a non-zero vector bundle
on $C$ such that $i_*E$ is GV. Then
\[
 i_*E\text{ is simple in }\EGV_1(A)
 \quad\Longleftrightarrow\quad
 E\text{ is slope-stable and }\deg E=\rk(E)(g_C-1).
\]
\end{enumerate}
\end{proposition}

\begin{proof}
For a non-zero GV sheaf $F$ with $\dim\Supp F=1$,
the rank formula \eqref{eq:hat-support-rank} and the support
inequality \eqref{eq:uncertainty} give
\[
 \chi(A,F)=0
 \quad\Longleftrightarrow\quad
 \dim\Supp\widehat{F}=g-1.
\]
This proves \textup{(i)}.

Let $0\ne F\in\EGV_1(A)$. By
Proposition~\ref{ext:prop:gv-depth-defect}, $F$ is pure.
Since $F$ is GV and $\chi(A,F)=0$, there exists
$\alpha\in\widehat A$ such that $F\otimes P_\alpha$ is acyclic.
For any coherent subsheaf $0\ne G\subseteq F$, purity gives
$\dim\Supp G=1$. Since $H^0(A,G\otimes P_\alpha)=0$, we have
\[
 \chi(A,G)=-h^1(A,G\otimes P_\alpha)\le0.
\]
If equality holds, $G\otimes P_\alpha$ is acyclic, so
$G\in\EGV_1(A)$ by Lemma~\ref{lem:acyclic-twist}. Conversely, every $\EGV_1$
sheaf has Euler characteristic zero. Hence for any $G\subseteq F$,
including $G=0$, we have
\[
 \chi(A,G)\le0,\qquad
 \chi(A,G)=0\ \Longleftrightarrow
 G\text{ is a subobject of }F\text{ in }\EGV_1(A).
\]

For any ample divisor $H$ and any $0\ne G\subseteq F$, write
$\chi(A,G(mH))=a_H(G)m+\chi(A,G)$, where
$a_H(G)>0$. The two reduced Hilbert polynomials are
\[
 p_{G,H}(m)=m+\frac{\chi(A,G)}{a_H(G)},
 \qquad p_{F,H}(m)=m.
\]
Thus $p_{G,H}\le p_{F,H}$, so $F$ is Gieseker semistable
\cite[\S1.2]{HL10}. Stability is equivalent to $\chi(A,G)<0$
for any $0\ne G\subsetneq F$, hence to simplicity in
$\EGV_1(A)$. This criterion is independent of $H$, so stability
for one polarization suffices. This proves \textup{(ii)}.

For \textup{(iii)}, the coherent subsheaves of $i_*E$ are precisely
the $i_*E'$ with $E'\subseteq E$. By Riemann--Roch,
$\chi(C,E)=\deg E+\rk(E)(1-g_C)$, so \textup{(i)} gives
$i_*E\in\EGV_1(A)$ if and only if $\deg E=\rk(E)(g_C-1)$.
For each non-zero subsheaf $E'\subseteq E$, comparing the reduced
Hilbert polynomials on $C$ amounts to comparing the slopes
$\mu(E')=\deg(E')/\rk(E')$ and $\mu(E)$. Now \textup{(ii)} gives
the equivalence in \textup{(iii)}.
\end{proof}

\begin{corollary}
\label{cor:reduced-curves}
Let $i:Z\hookrightarrow A$ be the inclusion of a reduced closed
subscheme of pure dimension one.
\begin{enumerate}[label=\textup{(\roman*)}]
\item There is an acyclic line bundle $L$ on $Z$, that is,
$H^0(Z,L)=H^1(Z,L)=0$.
\item For any acyclic line bundle $L$ on $Z$ we have
$i_*L\in\EGV_1(A)$ and $\Supp_{\mathrm{sch}}(i_*L)=Z$. If $Z$ is
integral, $i_*L$ is simple in $\EGV_1(A)$.
\end{enumerate}
In particular, every integral curve in $A$, including a singular
one, is the support of a simple object of $\EGV_1(A)$.
\end{corollary}

\begin{proof}
Start with a sufficiently ample line bundle $L$ on $Z$, so that
$H^1(Z,L)=0$. If $H^0(Z,L)\ne0$, there is a smooth point $z$ of $Z$
at which some section does not vanish, since $Z$ is reduced.
Replacing $L$ by $L(-z)$ lowers $h^0$ by one and preserves
$h^1=0$. After finitely many steps $h^0=0$, proving \textup{(i)}.

In \textup{(ii)}, Lemma~\ref{lem:acyclic-twist} with $\alpha=0$ gives
$i_*L\in\EGV_1(A)$. The scheme-theoretic support is $Z$ since $L$
is a line bundle. For integral $Z$, simplicity follows from
Corollary~\ref{cor:rank-one} and Proposition~\ref{prop:EGV-category}.
\end{proof}

\subsection{Abelian subvarieties and quotients}
\label{subsec:subvarieties-quotients}

Let $f:B\to A$ be a homomorphism of abelian varieties and let
$\widehat f:\widehat A\to\widehat B$ be its dual. For $E\in D^b(B)$
and $F\in D^b(A)$, Schnell's formulas
\cite[Proposition~1.1]{Sch22} give
\begin{equation}\label{eq:homomorphism-FM-compatibility}
 \FM_A(\mathbf Rf_*E)\simeq
       \mathbf L\widehat f^{\,*}\FM_B(E),\qquad
 \FM_B(\mathbf Lf^*F)\simeq
       \mathbf R\widehat f_*\FM_A(F).
\end{equation}

\begin{setup}\label{setup:subvarieties-quotients}
Let $B\subseteq A$ be an abelian subvariety of dimension $b$.
Let $i:B\hookrightarrow A$ be the inclusion and $q:A\to A/B$ the
quotient. Let $\widehat i:\widehat A\to\widehat B$ and
$\widehat q:\widehat{A/B}\hookrightarrow\widehat A$ be the dual
homomorphisms.
\end{setup}

For $f=i$ and $f=q$, the formulas \eqref{eq:homomorphism-FM-compatibility}
used below are the commutative squares
\begin{equation}\label{eq:subvariety-quotient-squares}
\begin{tikzcd}
 D^b(B)^{\mathrm{op}} \arrow[r,"i_*"] \arrow[d,"\FM_B"']
   & D^b(A)^{\mathrm{op}} \arrow[d,"\FM_A"]\\
 D^b(\widehat B) \arrow[r,"\widehat i^{\,*}"'] & D^b(\widehat A)
\end{tikzcd}
\qquad
\begin{tikzcd}
 D^b(A/B)^{\mathrm{op}} \arrow[r,"q^*"] \arrow[d,"\FM_{A/B}"']
   & D^b(A)^{\mathrm{op}} \arrow[d,"\FM_A"]\\
 D^b(\widehat{A/B}) \arrow[r,"\widehat q_*"'] & D^b(\widehat A).
\end{tikzcd}
\end{equation}
In other words, pushforward from a subvariety on one side corresponds to
pullback along a quotient on the other.

\begin{proposition}\label{prop:subvariety-quotient-functoriality}
In Set-up~\ref{setup:subvarieties-quotients} the following hold.
\begin{enumerate}[label=\textup{(\roman*)}]
\item Let $0\le d\le b$ and let $F$ be a coherent sheaf on $B$.
Then $i_*F\in\EGV_d(A)$ if and only if $F\in\EGV_d(B)$.
In this case $\widehat{i_*F}\simeq\widehat i^{\,*}\widehat{F}$.
The functor $i_*:\EGV_d(B)\to\EGV_d(A)$ is exact and fully
faithful. It sends simple objects to simple objects.
\item Let $0\le e\le g-b$ and let $G$ be a coherent sheaf on $A/B$.
Then $q^*G\in\EGV_{e+b}(A)$ if and only if $G\in\EGV_e(A/B)$.
In this case $\widehat{q^*G}\simeq\widehat q_*\widehat{G}$.
The functor $q^*:\EGV_e(A/B)\to\EGV_{e+b}(A)$ is exact and fully
faithful. It sends simple objects to simple objects.
\end{enumerate}
\end{proposition}

\begin{proof}
The quotient maps $q$ and $\widehat i$ are smooth and faithfully
flat, of relative dimensions $b$ and $g-b$, respectively. The maps
$i$ and $\widehat q$ are closed immersions. Thus each of
$q^*,\widehat i^{\,*},i_*,\widehat q_*$ is exact and faithful.

By \eqref{eq:homomorphism-FM-compatibility},
\[
 \FM_A(i_*F)\simeq\widehat i^{\,*}\FM_B(F).
\]
Since $\widehat i^{\,*}$ is exact and faithful,
$\FM_A(i_*F)$ is concentrated in degree zero if and only if
$\FM_B(F)$ is. Thus $i_*F$ is GV if and only if $F$ is GV.
For $F=0$ both sheaves vanish. For any non-zero GV sheaf
$F$, we have
\[
 \dim\Supp(i_*F)=\dim\Supp F,\qquad
 \dim\Supp(\widehat{i_*F})=\dim\Supp\widehat{F}+g-b.
\]
Thus $i_*F\in\EGV_d(A)\Longleftrightarrow F\in\EGV_d(B)$
for $0\le d\le b$.

The functor $i_*$ is exact and fully faithful on $\Coh(B)$,
hence also on $\EGV_d(B)$. Every coherent subsheaf of
$i_*F$ is annihilated by $\cI_B$, so it has the form
$i_*G$ for a subsheaf $G\subseteq F$.
As just proved, $i_*G$ is GV if and only if $G$ is GV.
By Proposition~\ref{prop:EGV-category}\textup{(ii)}, $i_*$
preserves simple objects. This proves \textup{(i)}.

For $q^*$, \eqref{eq:homomorphism-FM-compatibility} gives
$\FM_A(q^*G)\simeq\widehat q_*\FM_{A/B}(G)$.
Since $\widehat q_*$ is exact and faithful, $q^*G$ is GV if and
only if $G$ is GV. For a non-zero GV sheaf $G$, the identities
\[
 \dim\Supp(q^*G)=\dim\Supp G+b,\qquad
 \dim\Supp(\widehat{q^*G})=\dim\Supp\widehat{G}
\]
give $q^*G\in\EGV_{e+b}(A)\Longleftrightarrow G\in\EGV_e(A/B)$
for $0\le e\le g-b$. This also holds for $G=0$.

Under the symmetric anti-equivalences of
Theorem~\ref{thm:EGV-abelian}, the functor $q^*$ corresponds to
\[
 \widehat q_*:\EGV_{g-b-e}(\widehat{A/B})
               \longrightarrow\EGV_{g-b-e}(\widehat A).
\]
By \textup{(i)} applied to $\widehat q$, this functor is exact,
fully faithful and preserves simple objects, so $q^*$ has the
same properties, proving \textup{(ii)}.
\end{proof}

\begin{example}
\label{ex:subvariety-line-bundle}
Let $i:B\hookrightarrow A$ be as in
Set-up~\ref{setup:subvarieties-quotients}, and let $\beta\in\widehat B$.
By Remark~\ref{rem:extreme-slices}, the line bundle
$P_\beta\in\EGV_b(B)$ is simple. CM duality and the
normalized Poincar\'e transform give
$\Delta_{\widehat B}(k(\beta))\simeq k(\beta)$ and
$\Phi_{\widehat B}(k(\beta))\simeq P_\beta$, respectively, so
$\FM_{\widehat B}(k(\beta))\simeq P_\beta$. By symmetric
biduality, $\FM_B(P_\beta)\simeq k(\beta)$. By
Proposition~\ref{prop:subvariety-quotient-functoriality}\textup{(i)},
$i_*P_\beta\in\EGV_b(A)$ is simple and
$\widehat{i_*P_\beta}\simeq\widehat i^{\,*}k(\beta)
=\cO_{\widehat i^{\,-1}(\beta)}$. This is the structure sheaf of
a translate of $\ker(\widehat i)$.
\end{example}

\begin{example}
\label{ex:Wd-simple-EGV}
Let $C$ be a smooth projective curve of genus $g\ge2$ and fix
$p\in C$. Identify $\widehat J$ with $J=J(C)$ by the principal
polarization. For $1\le d\le g-1$, let $C^{(d)}$ be the $d$-th
symmetric product and let $a_d:C^{(d)}\to J$ be the Abel map
$D\mapsto\cO_C(D-dp)$. Put $W_d=a_d(C^{(d)})$ and
$X_p=p+C^{(d-1)}$. Then the sheaf
\[
 F_d:=a_{d*}\cO_{C^{(d)}}((g-d)X_p)
 \in\EGV_d(J)
\]
is simple in $\EGV_d(J)$ and torsion-free of rank one on $W_d$.

The line bundle $\cO_{C^{(d)}}((g-d)X_p)$ is the $d$-th symmetric
power of $\cO_C((g-d)p)$. By Polishchuk's formula
\cite[Theorem~0.2 and Lemma~3.2(ii)]{Pol04},
$F_d$ satisfies WIT$_d$ and $R^d\Phi_J(F_d)$ is supported
on a translate of $-W_{g-d}$. Since $\dim W_d=d$ and
$\dim W_{g-d}=g-d$, Theorem~\ref{thm:extremal-recognition}\textup{(iii)}
gives $F_d\in\EGV_d(J)$. Since the Abel map is birational onto
the integral variety $W_d$, the sheaf $F_d$ is torsion-free of rank
one on $W_d$. By Corollary~\ref{cor:rank-one} and
Proposition~\ref{prop:EGV-category}\textup{(iii)}, it is simple.
\end{example}

\subsection{Pontryagin convolution}
\label{subsec:pontryagin-convolution}

Let $m:A\times A\to A$ be addition. For $E,F\in D^b(A)$, define
their derived Pontryagin convolution by
\[
 E\star F=\mathbf Rm_*(E\boxtimes^{\mathbf L}F).
\]
For a finite family $E_1,\ldots,E_n\in D^b(A)$, let $m_n:A^n\to A$
be addition. The iterated convolution is
$\mathbf Rm_{n*}(E_1\boxtimes^{\mathbf L}\cdots\boxtimes^{\mathbf L}E_n)$.
The associativity isomorphisms follow from the projection formula
and base change. We have
\begin{equation}\label{eq:EGV-convolution-transform}
 \begin{aligned}
 \Phi_A(E\star F)&\simeq
    \Phi_A(E)\otimes^{\mathbf L}\Phi_A(F),\\
 \FM_A(E\star F)&\simeq
    \FM_A(E)\otimes^{\mathbf L}\FM_A(F).
 \end{aligned}
\end{equation}
The first isomorphism is Mukai's tensor--Pontryagin formula
\cite[(3.7)]{Muk81}. For the second,
use the fixed compatible invariant volume
forms to identify $m^!(\cO_A[g])\simeq\cO_{A\times A}[2g]$.
Grothendieck duality for $m$ gives
$\Delta_A(E\star F)\simeq\Delta_A(E)\star\Delta_A(F)$.
Applying the first identity
to $\Delta_A(E)$ and $\Delta_A(F)$ gives the second.

\begin{setup}\label{setup:convolution}
Let $n\ge1$ and let $F_i\in\EGV_{d_i}(A)$ for $1\le i\le n$.
Assume that $\sum_{i=1}^n d_i\le g$ and
\[
 \dim\bigcap_{i=1}^n\FS(F_i)
 \le g-\sum_{i=1}^n d_i,
\]
where the intersection may be empty.
\end{setup}

\begin{theorem}\label{thm:convolution-proper-intersection}
In Set-up~\ref{setup:convolution} the following hold.
\begin{enumerate}[label=\textup{(\roman*)}]
\item We have
\[
 K:=F_1\star\cdots\star F_n
   \simeq m_{n*}(F_1\boxtimes\cdots\boxtimes F_n)
   \in\EGV_{\sum_i d_i}(A),
\]
and $R^jm_{n*}(F_1\boxtimes\cdots\boxtimes F_n)=0$ for $j>0$.
\item There are natural isomorphisms of coherent sheaves
\begin{equation}\label{eq:EGV-convolution-sheaves}
 \mathbb O_A(K)\simeq\bigotimes_{i=1}^n\mathbb O_A(F_i),
 \qquad
 \widehat{K}\simeq\bigotimes_{i=1}^n\widehat{F_i}.
\end{equation}
Both tensor products in \eqref{eq:EGV-convolution-sheaves} agree
with the corresponding derived tensor products, that is, all higher Tor
sheaves vanish.
\item The convolution $K$ is zero if and only if
$\bigcap_i\FS(F_i)$ is empty.
\end{enumerate}
\end{theorem}

\begin{proof}
If $F_i=0$ for some $i$, both sides of each formula vanish and
the intersection is empty. Suppose $F_i\ne0$ for all $i$.
By \eqref{eq:EGV-convolution-transform} and \eqref{eq:uniform-WIT},
we have
\[
 \Phi_A(K)\Bigl[\sum_{i=1}^n d_i\Bigr]
 \simeq\bigotimes_{i=1}^n{}^{\mathbf L}\mathbb O_A(F_i).
\]
Hence $\Supp K\subseteq m_n(\prod_i\Supp F_i)$ and
$\Supp\Phi_A(K)\subseteq\bigcap_i\FS(F_i)$.
By Set-up~\ref{setup:convolution}, we obtain
\[
 \begin{aligned}
 \dim\Supp K&\le\dim m_n\Bigl(\prod_i\Supp F_i\Bigr)\le\sum_i d_i,\\
 \dim\Supp\Phi_A(K)&\le\dim\bigcap_i\FS(F_i)
                     \le g-\sum_i d_i.
 \end{aligned}
\]
By Theorem~\ref{thm:dr-derived-support}, we have
$K\in D^b_{\EGV_{\sum_i d_i}(A)}(A)$, and $\Phi_A[\sum_i d_i]$
is $t$-exact on this subcategory.

As a derived direct image of a sheaf, $K$ lies in $D^{\ge0}(A)$.
As a derived tensor product of sheaves, $\Phi_A(K)[\sum_i d_i]$
lies in $D^{\le0}(\widehat A)$. By $t$-exactness, both complexes
are concentrated in degree zero, so $K\in\EGV_{\sum_i d_i}(A)$ and
$\mathbb O_A(K)\simeq\bigotimes_i\mathbb O_A(F_i)$.
In particular, the higher direct images under $m_n$ vanish, as do
the higher Tor terms for the ordinary WIT transforms. This proves \textup{(i)}
and the first isomorphism in \eqref{eq:EGV-convolution-sheaves}.

Since $K$ is GV, the second identity in
\eqref{eq:EGV-convolution-transform} gives
\[
 \widehat{K}\simeq\bigotimes_i^{\mathbf L}\widehat{F_i}
               \simeq\bigotimes_i\widehat{F_i}.
\]
Here the second isomorphism holds because the derived tensor
product is a sheaf, so all higher Tor terms vanish. This proves
the second isomorphism in \eqref{eq:EGV-convolution-sheaves}
and completes \textup{(ii)}.

At every point of $\bigcap_i\FS(F_i)$, the fiber
of $\bigotimes_i\mathbb O_A(F_i)$ is a tensor product of
non-zero vector spaces by Nakayama's lemma. Outside this intersection
the tensor product vanishes, so $\FS(K)=\bigcap_i\FS(F_i)$.
The Fourier--Mukai equivalence gives
$K=0\Longleftrightarrow\mathbb O_A(K)=0$, proving \textup{(iii)}.
\end{proof}

By \eqref{eq:uniform-WIT-support},
$\FS(F_i)=-\Supp\widehat{F_i}$, so the support
bound in Set-up~\ref{setup:convolution} is equivalent to
$\dim\bigcap_i\Supp\widehat{F_i}\le g-\sum_i d_i$.

Let $F\in\EGV_d(A)$ and $G\in\EGV_e(A)$ with $d+e\le g$.
If $\dim(\Supp\widehat{F}\cap\Supp\widehat{G})=g-d-e$, then
$\widehat{F}$ and
$\widehat{G}$ are Tor-independent by
Theorem~\ref{thm:convolution-proper-intersection}\textup{(ii)}.
By \textup{(i)}--\textup{(iii)} of that theorem and
Proposition~\ref{ext:prop:gv-depth-defect}\textup{(iv)},
$\widehat{F}\otimes\widehat{G}$ and $F\star G$ are non-zero
Cohen--Macaulay sheaves of pure dimensions $g-d-e$ and $d+e$,
respectively. If the intersection is empty,
$\widehat{F}\otimes\widehat{G}=0$ and $F\star G=0$.
In either case, $R^im_*(F\boxtimes G)=0$ for $i>0$.

After a general twist of either factor by a line bundle in
$\Pic^0(A)$, the supports of the two transforms satisfy the required
bound.

\begin{corollary}\label{cor:generic-twist-convolution}
Let $F\in\EGV_d(A)$ and $G\in\EGV_e(A)$, with $d+e\le g$.
There is a dense open subset $\Omega\subseteq\widehat A$ such that
\[
 F\star(G\otimes P_\alpha)\in\EGV_{d+e}(A)
 \qquad(\alpha\in\Omega).
\]
\end{corollary}

\begin{proof}
If $F=0$ or $G=0$, take $\Omega=\widehat A$. Assume that both
sheaves are non-zero. By Mukai's twisting formula
\cite[(3.1)]{Muk81},
$\widehat{G\otimes P_\alpha}\simeq t_{-\alpha}^*\widehat{G}$.
Its support is $\Supp\widehat{G}+\alpha$. Apply Kleiman's theorem
\cite[Corollary~4\textup{(i)}]{Kle74} to every pair of irreducible
components of $\Supp\widehat{F}$ and $\Supp\widehat{G}$.
Since there are only finitely many pairs, there is a common
dense open subset $\Omega\subseteq\widehat A$ such that, for every
$\alpha\in\Omega$, the intersection
\[
 \Supp\widehat{F}\cap(\Supp\widehat{G}+\alpha)
\]
is empty or pure of dimension $(g-d)+(g-e)-g=g-d-e$.
Theorem~\ref{thm:convolution-proper-intersection}, applied to
$F$ and $G\otimes P_\alpha$, gives
$F\star(G\otimes P_\alpha)\in\EGV_{d+e}(A)$ for all $\alpha\in\Omega$. It vanishes if the intersection is empty.
\end{proof}

\begin{proposition}\label{prop:convolution-cycles}
In Set-up~\ref{setup:convolution} with $n=2$, write
$F=F_1\in\EGV_d(A)$ and $G=F_2\in\EGV_e(A)$,
where $d=d_1$ and $e=d_2$.
\begin{enumerate}[label=\textup{(\roman*)}]
\item The fundamental cycles satisfy
\begin{align*}
 [\widehat{F\star G}]_{g-d-e}
   &=[\widehat{F}]_{g-d}\cdot[\widehat{G}]_{g-e}
       &&\text{in }Z_{g-d-e}(\widehat A),\\
 [F\star G]_{d+e}&=m_*([F]_d\times[G]_e)
       &&\text{in }Z_{d+e}(A).
\end{align*}
The first product is the proper intersection cycle.
\item In rational cohomology we have
\[
 \ch(\widehat{F\star G})=\ch(\widehat{F})\ch(\widehat{G}),
 \qquad
 \ch(F\star G)=\ch(F)\star\ch(G),
\]
where $a\star b=m_*(p_1^*a\cdot p_2^*b)$ for cohomology classes
$a,b$ on $A$, and $p_1,p_2:A\times A\to A$ are the projections.
\end{enumerate}
\end{proposition}

\begin{proof}
If $F=0$ or $G=0$, all terms in the identities vanish.
Assume that both sheaves are non-zero.

Let $\eta$ be the generic point of a component of
$\Supp\widehat{F}\cap\Supp\widehat{G}$. By
Theorem~\ref{thm:convolution-proper-intersection},
$\widehat{F\star G}\simeq\widehat{F}\otimes\widehat{G}$
and the higher Tor terms vanish. By Serre's formula, the local
intersection multiplicity of the two sheaves at $\eta$ is
\[
 \length_{\cO_{\widehat A,\eta}}
     \bigl((\widehat{F}\otimes\widehat{G})_\eta\bigr)
 =\length_{\cO_{\widehat A,\eta}}(\widehat{F\star G}_\eta).
\]
By additivity, this is the coefficient of the component in
$[\widehat{F}]_{g-d}\cdot[\widehat{G}]_{g-e}$
\cite[Proposition~7.1 and Example~7.1.2]{Ful98}. This proves the
first identity in \textup{(i)} when the intersection is non-empty.
If it is empty, both cycles vanish.

For the second identity, we have
$[F\boxtimes G]_{d+e}=[F]_d\times[G]_e$
\cite[\S1.10]{Ful98}. Let $E=F\boxtimes G$ and let $\eta$
be the generic point of a $(d+e)$-dimensional component of
$m(\Supp E)$. Since $\dim\Supp E=d+e$ and $m$ is proper,
$m|_{\Supp E}$ is finite over a neighborhood of $\eta$, and
\[
 \length_{\cO_{A,\eta}}((m_*E)_\eta)
 =\sum_{\substack{\xi\in\Supp E\\m(\xi)=\eta}}
    [k(\xi):k(\eta)]\,\length_{\cO_{A\times A,\xi}}(E_\xi).
\]
The right side is the coefficient at $\eta$ in the proper
pushforward of the cycle $[E]_{d+e}$
\cite[\S1.4]{Ful98}. Components with image of dimension less than
$d+e$ do not contribute. Since $F\star G=m_*(F\boxtimes G)$
and the higher direct images vanish by
Theorem~\ref{thm:convolution-proper-intersection}, this proves the
second identity.

The first equality in \textup{(ii)} follows from the tensor product
formula for the symmetric transform and multiplicativity of the
Chern character for derived tensor products. The second follows
from Grothendieck--Riemann--Roch for $m$, since
$\td(A\times A)=\td(A)=1$.
\end{proof}

For $T\in\EGV_0(A)$ and $F\in\EGV_d(A)$, we have
\[
 \dim\bigl(\FS(T)\cap\FS(F)\bigr)
 \le\dim\FS(F)\le g-d.
\]
Thus Theorem~\ref{thm:convolution-proper-intersection} gives
$T\star F\in\EGV_d(A)$. The functor $T\star-$ is exact since the
exterior product with $T$ is exact over $\mathbb C$ and addition
is finite on $\Supp_{\mathrm{sch}}(T)\times A$.

\begin{example}\label{ex:jet-sheaves-Pontryagin}
Let $n\ge0$ be an integer. Let $A_{(n)}=V(\cI_0^{n+1})$ be the
$n$-th infinitesimal neighborhood of the origin of $A$. Let
$\Delta^{(n)}=V(\cI_\Delta^{n+1})$ be the corresponding neighborhood
of the diagonal in $A\times A$. For a coherent sheaf $F$ on $A$, the
sheaf of principal parts of order $n$ is
\[
 \mathscr P^n_A(F)=p_{1*}(p_2^*F\otimes\cO_{\Delta^{(n)}})
\]
\cite[Tag~\texttt{09CU}]{StacksProject}. The automorphism
$\gamma:(a,x)\mapsto(a+x,x)$ of $A\times A$ identifies $A_{(n)}\times A$
with $\gamma^{-1}(\Delta^{(n)})$. Since $p_1\circ\gamma=m$ and
$p_2\circ\gamma=p_2$, we obtain
\begin{equation}\label{eq:EGV-convolution-jets}
 \mathscr P^n_A(F)=p_{1*}\gamma_*(\cO_{A_{(n)}}\boxtimes F)
 =m_*(\cO_{A_{(n)}}\boxtimes F)\simeq\cO_{A_{(n)}}\star F.
\end{equation}
Hence $\mathscr P^n_A(F)\in\EGV_d(A)$ for any $F\in\EGV_d(A)$.
Principal parts come with surjections onto $F$. For the proof of
Theorem~B we need inclusions instead. In
Subsection~\ref{subsec:dr-infinitesimal} we reverse the arrows by
dualizing the finite local algebras before convolving with $F$.
\end{example}

\section{Numerical characterization of extremality}
\label{sec:chern-moment-geometry}

For a non-zero GV sheaf $F$ and an ample line bundle $L$ on
$A$, let $P_{F,L}(t)=\chi(A,F\otimes L^t)$. We have
$\deg P_{F,L}=\dim\Supp F$ and will prove that
$\operatorname{ord}_{t=0}P_{F,L}=\codim_{\widehat A}\Supp\widehat{F}$.
By \eqref{eq:uncertainty}, these two integers agree precisely when
$F$ is extremal. The formula for the order of vanishing also
follows from the Fourier--Hilbert formulas of Jiang and Pareschi
\cite[Corollary~2.4 and Theorem~5.2(a)]{JP20}. We give a direct
proof using Beauville's identities \cite{Bea83}.

\begin{setup}\label{setup:polarization}
Let $A$ be as in Set-up~\ref{setup:ambient}. For any ample line
bundle $L$ on $A$, write
\[
 \phi_L:A\longrightarrow\widehat A,\qquad
 x\longmapsto t_x^*L\otimes L^{-1}
\]
for its polarization isogeny. Let $h_L$ be the rational ample divisor
class on $\widehat A$ characterized by $\phi_L^*h_L=c_1(L)$.
For any $F\in\Coh(A)$, write $P_{F,L}(t)=\chi(A,F\otimes L^t)$
for its Hilbert polynomial.
\end{setup}

Since $\chi(A,L)>0$ and $\deg\phi_L=\chi(A,L)^2$
\cite[\S3.6]{BL04}, we have
\begin{equation*}
 \chi(A,L)\int_{\widehat A}\frac{h_L^g}{g!}=1.
\end{equation*}
By Beauville's polarization formula
\cite[Proposition~5, p.~248]{Bea83}, we have in rational cohomology
\begin{equation}\label{eq:polarized-Fourier-powers}
 \mathscr F_A\!\left(\frac{c_1(L)^j}{j!}\right)
 =(-1)^{g-j}\chi(A,L)\frac{h_L^{g-j}}{(g-j)!}
 \qquad(0\le j\le g).
\end{equation}

\begin{proposition}
\label{prop:Hilbert-support-order}
In Set-up~\ref{setup:polarization}, let $F$ be a non-zero GV
sheaf on $A$. For any ample line bundle $L$ on $A$, we have
\begin{equation}\label{eq:Hilbert-support-order}
 \operatorname{ord}_{t=0}P_{F,L}(t)
 =\codim_{\widehat A}\Supp\widehat{F}.
\end{equation}
\end{proposition}

\begin{proof}
We express the coefficients of $P_{F,L}$ in terms of the Chern
character of $\widehat{F}$ using adjointness of the cohomological
Fourier transforms. For even classes $\alpha\in H^{2\bullet}(A,\mathbb Q)$ and
$\beta\in H^{2\bullet}(\widehat A,\mathbb Q)$, the Fourier kernel
and the projection formula give
\[
 \int_{\widehat A}\mathscr F_A(\alpha)\,\beta
 =\int_A\alpha\,\mathscr F_{\widehat A}(\beta).
\]
Call a class in $H^{2\bullet}(A,\mathbb Q)$ algebraic if it is a
$\mathbb Q$-linear combination of classes of algebraic cycles, or
equivalently of Chern characters. On such classes,
\eqref{eq:ordinary-Mukai-composition} and
Grothendieck--Riemann--Roch give
$\mathscr F_{\widehat A}\circ\mathscr F_A=(-1)^g[-1]_A^*=(-1)^g$, since
$[-1]_A^*$ is the identity on even cohomology. For algebraic
$\alpha,\gamma\in H^{2\bullet}(A,\mathbb Q)$ we obtain
\[
 \int_{\widehat A}\mathscr F_A(\alpha)
                      \mathscr F_A(\gamma)
 =(-1)^g\int_A\alpha\gamma.
\]
For $0\le j\le g$, take the algebraic classes $\alpha=\ch_{g-j}(F)$ and
$\gamma=c_1(L)^j/j!$. Writing $[t^j]P_{F,L}(t)$ for the coefficient
of $t^j$ in $P_{F,L}(t)$, Hirzebruch--Riemann--Roch,
\eqref{eq:symmetric-Chern-sign} and
\eqref{eq:polarized-Fourier-powers} give
\begin{equation}\label{eq:Hilbert-Fourier-coefficients}
 \begin{aligned}
 [t^j]P_{F,L}(t)
 &=\int_A\ch_{g-j}(F)\frac{c_1(L)^j}{j!}\\
 &=\chi(A,L)\int_{\widehat A}
       \ch_j(\widehat{F})\frac{h_L^{g-j}}{(g-j)!}.
 \end{aligned}
\end{equation}

Let $c=\codim_{\widehat A}\Supp\widehat{F}$. Then
$\ch_j(\widehat{F})=0$ for $j<c$, and
$\ch_c(\widehat{F})=\cl([\widehat{F}]_{g-c})$.
Since $\widehat{F}\ne0$, the cycle $[\widehat{F}]_{g-c}$
is non-zero and effective, so
$\int_{\widehat A}\ch_c(\widehat{F})h_L^{g-c}>0$ by ampleness.
By \eqref{eq:Hilbert-Fourier-coefficients},
$[t^j]P_{F,L}=0$ for $j<c$ and $[t^c]P_{F,L}>0$,
which proves \eqref{eq:Hilbert-support-order}.
\end{proof}

\Needspace{15\baselineskip}
\begin{theorem}
\label{thm:chern-moment-criterion}
Let $0\le d\le g$ and let $F$ be a GV sheaf on $A$.
The following conditions are equivalent.
\begin{enumerate}[label=\textup{(\roman*)}]
\item $F$ is an $\EGV_d$ sheaf.
\item $\ch(F)=\ch_{g-d}(F)$ in $H^\bullet(A,\mathbb Q)$.
\item There are an ample line bundle $L$ and a number $\kappa\ge0$
      such that $P_{F,L}(t)=\kappa t^d$.
\item $\dim\Supp F\le d$ and for any ample line bundle $L$,
\begin{equation}\label{eq:extremal-Hilbert-monomial}
 P_{F,L}(t)
 =\left(\int_A\cl([F]_d)\frac{c_1(L)^d}{d!}\right)t^d.
\end{equation}
\end{enumerate}
When these conditions hold, $\ch_{g-d}(F)=\cl([F]_d)$,
and the coefficient of $t^d$ is positive for any ample $L$
if $F\ne0$.
\end{theorem}

\begin{proof}
For $F=0$ all four conditions hold, with $[0]_d=0$ and
$\kappa=0$. Suppose $F\ne0$.

For any ample $L$, Riemann--Roch gives
$\deg P_{F,L}=\dim\Supp F$ and a positive leading coefficient.
By \eqref{eq:Hilbert-support-order}, we have
$\operatorname{ord}_{t=0}P_{F,L}=\codim_{\widehat A}\Supp\widehat{F}$.
Since neither the degree nor the order of vanishing depends on $L$,
for any fixed ample $L$ we have
\[
 \textup{(iii)}
 \quad\Longleftrightarrow\quad
 \deg P_{F,L}=\operatorname{ord}_{t=0}P_{F,L}=d
 \quad\Longleftrightarrow\quad
 \textup{(i)},
\]
where the last equivalence follows from Definition~\ref{def:EGV-slice}.

Assume \textup{(i)}. Since $\dim\Supp F=d$, we have
$\ch_j(F)=0$ for $j<g-d$ and $\ch_{g-d}(F)=\cl([F]_d)$.
Since $\dim\Supp\widehat{F}=g-d$, we have
$\ch_j(\widehat{F})=0$ for $j<d$. By \eqref{eq:symmetric-Chern-sign},
$\ch_j(F)=0$ for $j>g-d$. This proves \textup{(ii)}.

Under \textup{(ii)}, $\min\{j\mid\ch_j(F)\ne0\}=g-d$, so
$\dim\Supp F=d$ and $\ch_{g-d}(F)=\cl([F]_d)$.
Riemann--Roch gives \eqref{eq:extremal-Hilbert-monomial} for
any ample $L$, proving \textup{(iv)}. Finally, \textup{(iv)}
implies \textup{(iii)} since the leading coefficient is positive.
\end{proof}

For $d=0$, condition \textup{(ii)} holds for any sheaf of finite
length. For $d=1$ and $\dim\Supp F\le1$, it amounts to
$\chi(A,F)=0$.

The numerical criteria require the GV hypothesis, as the following
example shows. Let $A$ be
an elliptic curve and let $L\in\Pic(A)$ with $\deg L>0$.
For any ample line bundle $M$, Riemann--Roch gives
\[
 \chi\bigl(A,(L\oplus L^{-1})\otimes M^t\bigr)
 =2\deg(M)t,
\]
so $L\oplus L^{-1}$ satisfies \textup{(iii)} of
Theorem~\ref{thm:chern-moment-criterion} with $d=1$.
However, $\deg(L^{-1}\otimes P_\alpha)<0$, so
$H^1(A,L^{-1}\otimes P_\alpha)\ne0$ for every $\alpha\in\widehat A$.
Hence $L\oplus L^{-1}$ is not GV and does not belong to $\EGV_1(A)$.

\begin{corollary}
\label{cor:fourier-effective}
For any $\EGV_d$ sheaf $F$ on $A$ we have
\begin{equation}\label{eq:extremal-effective-Fourier}
 (-1)^d\mathscr F_A\bigl(\cl([F]_d)\bigr)
 =\cl([\widehat{F}]_{g-d}).
\end{equation}
\end{corollary}

\begin{proof}
Apply \eqref{eq:symmetric-Chern-sign} with $j=d$ and use
Theorem~\ref{thm:chern-moment-criterion} for $F\in\EGV_d(A)$
and $\widehat{F}\in\EGV_{g-d}(\widehat A)$.
\end{proof}

Let $i:Z\hookrightarrow A$ be the inclusion of an integral
subvariety of dimension $d$ and let $E$ be torsion-free on $Z$ with $\rk_Z E=1$.
At the generic point $\eta$ of $Z$ we have
$\length_{\cO_{A,\eta}}(i_*E)_\eta=1$, so $[i_*E]_d=[Z]$. If $i_*E\in\EGV_d(A)$,
\eqref{eq:extremal-effective-Fourier} identifies
$(-1)^d\mathscr F_A(\cl[Z])$ with the cohomology class of an
effective $(g-d)$-cycle on $\widehat A$.

For coherent sheaves $F$ and $G$, the Euler pairing is
\[
 \chi_A(F,G)=\sum_{k=0}^g(-1)^k
           \dim_{\mathbb C}\Ext_A^k(F,G).
\]

\Needspace{9\baselineskip}
\begin{proposition}
\label{prop:EGV-Euler-orthogonality}
Let $F\in\EGV_d(A)$ and $G\in\EGV_e(A)$.
\begin{enumerate}[label=\textup{(\roman*)}]
\item We have
\[
 \chi_A(F,G)=0
 \qquad\text{if }d+e\ne g.
\]
\item If $d+e=g$, then
\begin{equation*}
 (-1)^{g-d}\chi_A(F,G)
 =\int_A\cl([F]_d)\,\cl([G]_e)\ge0.
\end{equation*}
\end{enumerate}
\end{proposition}

\begin{proof}
By Theorem~\ref{thm:chern-moment-criterion} we have
$\ch(F)=\cl([F]_d)$ and $\ch(G)=\cl([G]_e)$, in
codimensions $g-d$ and $g-e$, respectively, so
$\ch(\mathbf R\cHom_A(F,\cO_A))=(-1)^{g-d}\cl([F]_d)$.
Since $\td(A)=1$,
Hirzebruch--Riemann--Roch gives
\[
 \chi_A(F,G)
 =\chi\bigl(A,\mathbf R\cHom_A(F,\cO_A)\otimes^{\mathbf L}G\bigr)
 =(-1)^{g-d}\int_A\cl([F]_d)\,\cl([G]_e).
\]
Only degree $2g$ contributes, so the integral vanishes unless
$(g-d)+(g-e)=g$, i.e., $d+e=g$. This proves \textup{(i)}. When $d+e=g$, a general
translate of one effective cycle meets the other properly, with
non-negative intersection multiplicities
\cite[Corollary~4\textup{(i)}]{Kle74}. Since translation preserves
the cohomology class, this proves the inequality in \textup{(ii)}.
\end{proof}

\Needspace{15\baselineskip}
We apply Theorem~\ref{thm:chern-moment-criterion} to prove a
divisibility condition on the rank of a sheaf on a smooth theta
divisor.

\begin{setup}\label{setup:smooth-theta}
Let $(A,\Theta)$ be a principally polarized abelian variety of
dimension $g\ge1$ whose theta divisor $\Theta$ is smooth. Let
$i:\Theta\hookrightarrow A$ be the inclusion. Put $L=\cO_A(\Theta)$,
$\theta=c_1(L)$ and $x=i^*\theta$.
\end{setup}

\begin{theorem}\label{thm:theta-rank-singularities}
In Set-up~\ref{setup:smooth-theta}, let $E$ be a non-zero coherent
sheaf on $\Theta$ with $i_*E\in\EGV_{g-1}(A)$.
\begin{enumerate}[label=\textup{(\roman*)}]
\item $E$ is a vector bundle.
\item Every prime $p\le g/2$ divides $\rk_\Theta E$.
\end{enumerate}
\end{theorem}

\begin{proof}
By Proposition~\ref{ext:prop:gv-depth-defect}\textup{(iv)}, $i_*E$ is
Cohen--Macaulay of pure dimension $g-1$, so $E$ is maximal Cohen--Macaulay on
$\Theta$. Since $\Theta$ is smooth, $E$ is locally free by
Auslander--Buchsbaum. This proves \textup{(i)}.

Let $r=\rk_\Theta E$. Since $[i_*E]_{g-1}=r[\Theta]$,
Theorem~\ref{thm:chern-moment-criterion} gives $\ch(i_*E)=r\theta$.
The resolution $0\to\cO_A(-\Theta)\to\cO_A\to i_*\cO_\Theta\to0$
gives $[\mathbf L i^*i_*E]=[E]-[E(-\Theta)]$ in $K^0(\Theta)$.
Taking Chern characters and using $i^*\theta=x$, we obtain
\[
 (1-e^{-x})\ch(E)=rx.
\]

Fix a prime $p$ with $2p\le g$. Since $2p-2<\dim\Theta$, hard
Lefschetz gives an injection
$x\cup-:H^{2p-2}(\Theta,\mathbb Q)\hookrightarrow H^{2p}(\Theta,\mathbb Q)$.
Taking the degree $2p$ part of $(1-e^{-x})\ch(E)=rx$, canceling
$x$ and multiplying by $p!$, we get
\[
 \sum_{j=0}^{p-1}\binom pj(-x)^{p-1-j}s_j(E)=0,
 \qquad s_j(E)=j!\,\ch_j(E).
\]
Since $s_j(E)=j!\,\ch_j(E)$ is the $j$-th power sum of the Chern
roots of $E$, the Newton identities express it as an integer
polynomial in the Chern classes of $E$; in particular, $s_j(E)$
is integral for any $j$.
The integral weak Lefschetz theorem
\cite[Theorem~3.1.17]{Laz04} gives an isomorphism
\[
 H^{2p-2}(A,\mathbb Z)\xrightarrow{\sim}
 H^{2p-2}(\Theta,\mathbb Z).
\]
In particular, $H^{2p-2}(\Theta,\mathbb Z)$ is torsion-free, and the relation
among the $s_j(E)$ holds integrally. Since $p\mid\binom pj$ for
$0<j<p$ and $s_0(E)=r$, reduction modulo $p$ gives
$rx^{p-1}\equiv0\pmod p$.

In a symplectic basis of $H^1(A,\mathbb Z)$ we have
$\theta=\sum_{k=1}^g e_k\wedge f_k$
\cite[\S1.3 and~\S3.1]{BL04}. The coefficient of
$e_1\wedge f_1\wedge\cdots\wedge e_{p-1}\wedge f_{p-1}$ in
$\theta^{p-1}$ is $(p-1)!\not\equiv0\pmod p$. By weak Lefschetz,
$x^{p-1}\not\equiv0\pmod p$. Thus $p\mid r$, proving \textup{(ii)}.
\end{proof}

\section{Derived realization}
\label{sec:beilinson-equivalence}\label{sec:derived-realization}

Let $A$ be as in Set-up~\ref{setup:ambient}. We prove Theorem~B
in the following form.

\begin{theorem}
\label{thm:dr-realization}\label{thm:beilinson-equivalence}
For $0\le d\le g$, the inclusion $\EGV_d(A)\hookrightarrow\Coh(A)$
induces an equivalence of triangulated categories
\[
 D^b(\EGV_d(A))\xrightarrow{\sim}D^b_{\EGV_d(A)}(A)
 =D^b_{\mathrm{supp}\le d}(A)
   \cap\Phi_A^{-1}D^b_{\mathrm{supp}\le g-d}(\widehat A).
\]
\end{theorem}

The equality follows from Theorem~\ref{thm:dr-derived-support}.
The functor $D^b(\EGV_d(A))\to D^b_{\EGV_d(A)}(A)$ is $t$-exact
and identifies the hearts. Both $t$-structures are bounded, so
$\EGV_d(A)$ generates $D^b_{\EGV_d(A)}(A)$ by truncation.
For $F,G\in\EGV_d(A)$ and $q>0$, we say that a monomorphism
$G\hookrightarrow Y$ in $\EGV_d(A)$ \emph{effaces} a morphism
$F\to G[q]$ if the composite $F\to G[q]\to Y[q]$ is zero, and that it
effaces $\Ext_A^q(F,G)$ if it effaces all such morphisms.
By Beilinson's criterion \cite[Lemma~1.4\textup{(iii)}]{Beil87},
\cite[Lemma~2.17 and Corollary~2.19]{LS25}, it suffices to efface
every such morphism. Equivalently, we need surjectivity of
\begin{equation}\label{eq:dr-ext-comparison}
 \Ext^q_{\EGV_d(A)}(F,G)\longrightarrow\Ext_A^q(F,G)
\end{equation}
for all $F,G\in\EGV_d(A)$ and $q>0$.
Indeed, let $G\hookrightarrow Y$ be the initial inclusion of a Yoneda
extension. The pushout of $0\to G\to Y\to Y/G\to0$ along
$G\hookrightarrow Y$ splits, so $G\hookrightarrow Y$ effaces the class
of the extension. Conversely, any $F\to G[q]$ effaced by
$G\hookrightarrow Y$ lifts to $F\to(Y/G)[q-1]$ by the long exact Ext
sequence. Induct on $q$ from fullness in degree zero and splice the
extension representing the lift with $0\to G\to Y\to Y/G\to0$.

\subsection{Convolution and effacement}\label{subsec:dr-infinitesimal}

Recall from \eqref{eq:uniform-WIT-support} that
$\FS(F)=\Supp\mathbb O_A(F)=-\Supp\widehat F$ for extremal $F$. Since
inversion preserves dimensions and common components, conditions on
$\Supp\widehat F\cap\Supp\widehat G$ are equivalent to the same
conditions on $\FS(F)\cap\FS(G)$. In this section we state results in terms of
$\Supp\widehat F$ and use $\FS(F)$ in the proofs.

The unit for $\star$ is $\mathbf1=k(0)$. For $T\in D^b(A)$ set
$T^\star=[-1]_A^*\Delta_AT$, equal to $[-1]_A^*T^\dagger[e]$ if
$T\in\EGV_e(A)$. By \cite[(3.7)--(3.8)]{Muk81}, $\Phi_A$ carries
convolution to derived tensor product and $T^\star$ to
$\mathbf R\cHom(\Phi_AT,\cO_{\widehat A})$. The first identification is
compatible with associativity. Indeed, for $E_1,E_2,E_3\in D^b(A)$, the
bracketings $(E_1\star E_2)\star E_3$ and $E_1\star(E_2\star E_3)$ each
give a relative K\"unneth map
\[
 \Phi_A(E_1)\otimes^{\mathbf L}\Phi_A(E_2)\otimes^{\mathbf L}\Phi_A(E_3)
 \longrightarrow\Phi_A(E_1\star E_2\star E_3).
\]
Both are adjoint to the tensor product of the three pulled-back counits
\cite[Tag~\texttt{0FLQ}]{StacksProject}. They use two identifications
of the pullback of $\cP$ along $(x_1,x_2,x_3,\alpha)\mapsto
(x_1+x_2+x_3,\alpha)$ with the tensor product of its pullbacks along
$(x_1,x_2,x_3,\alpha)\mapsto(x_i,\alpha)$. These agree since both
respect the rigidifications along $\{(0,0,0)\}\times\widehat A$.
Duality of perfect complexes
\cite[Tag~\texttt{0FPC}]{StacksProject} gives
$(-)\star T^\star\dashv(-)\star T$, that is,
\begin{equation}\label{eq:dr-adjoint}
 \Hom_{D^b(A)}(F,K\star T)\simeq\Hom_{D^b(A)}(F\star T^\star,K).
\end{equation}

We say that a sheaf is \emph{filtered by} sheaves of a given kind if it
has a finite filtration whose successive quotients are of that kind.

\begin{proposition}\label{prop:dr-cojet-effacement}\label{cor:dr-edge-realization}
Let $0\le d\le g$.
\begin{enumerate}[label=\textup{(\roman*)}]
\item Let $G$ be a coherent sheaf on $A$ with $\dim\Supp G\le d$. There
are inclusions $G=G_1\hookrightarrow G_2\hookrightarrow\cdots$ of
coherent sheaves, with successive quotients filtered by copies of $G$,
such that for every coherent sheaf $F$ on $A$ and every $q>d$ the map
$\Ext_A^q(F,G)\to\Ext_A^q(F,G_N)$ is zero for all sufficiently
large $N$.
\item Let $F,G\in\EGV_d(A)$ and $q>\min(d,g-d)$. There is a
monomorphism $G\hookrightarrow G'$ in $\EGV_d(A)$, with cokernel filtered
by copies of $G$, which effaces $\Ext_A^q(F,G)$. In particular
$\Supp G'=\Supp G$ and $\Supp\widehat{G'}=\Supp\widehat G$ as sets.
\end{enumerate}
\end{proposition}

\begin{proof}
For \textup{(i)}, let $I$ be the injective hull of the residue field of
$(R,\mathfrak m)=(\cO_{A,0},\mathfrak m_0)$. Then
$I=\bigcup_N I_N$ with $I_N=I[\mathfrak m^N]\simeq(R/\mathfrak m^N)^\vee$
\cite[Tags~\texttt{08Z2}, \texttt{08Z4}]{StacksProject}.
Indeed, $(R/\mathfrak m^N)^\vee$ is injective over $R/\mathfrak m^N$
with one-dimensional socle. View $I_N$ as a sheaf at $0$
and take $G_N=G\star I_N$. Exterior product over the field is exact
and addition is finite on $A$ times any finite subscheme. Hence
a filtration of $I_{N+1}/I_N$ by $k(0)$ induces a filtration of
$G_{N+1}/G_N$ by $G$.

Put $P=F\star G^\star$. Local duality at closed points gives
$\Delta_AG\in D^{\ge-d}$ \cite[Tag~\texttt{0A7U}]{StacksProject}.
Exterior product with $F$ and derived pushforward preserve this
bound, so $P\in D^{\ge-d}$. By \eqref{eq:dr-adjoint} and commutativity,
$\Ext_A^q(F,G_N)\simeq\Hom_{D^b(A)}(P,I_N[q])$ naturally in $N$.
The sheaves $\cExt_A^i(P,I_N)$ are supported at $0$, so we may take
stalks there. Since $P_0$ is perfect,
$\Hom_{D(R)}(P_0,-[q])$ commutes with filtered colimits of modules.
Injectivity of $I$ gives
\[
 \varinjlim_N\Ext_A^q(F,G_N)
 =\varinjlim_N\Hom_{D(R)}(P_0,I_N[q])
 =\Hom_R(\cH^{-q}(P)_0,I)=0\qquad(q>d).
\]
Since $G_1=G$, the vanishing of the direct limit implies that each class $\xi\in\Ext_A^q(F,G)$
maps to zero in $\Ext_A^q(F,G_N)$ for some $N=N_\xi$ and hence for
all $N\ge N_\xi$. For fixed $(F,q)$, $\Ext_A^q(F,G)\to\Ext_A^q(F,G_N)$
vanishes once $N\ge N_\xi$ for all $\xi$ in a basis of the finite-dimensional
space $\Ext_A^q(F,G)$. This proves \textup{(i)}.

For \textup{(ii)}, suppose first that $q>d$. By extension-closure the
sheaves $G_N$ of \textup{(i)} belong to $\EGV_d(A)$, so we can take
$G'=G_N$ for large $N$. For $q>g-d$, apply \textup{(i)}
to $\mathbb O_A(F),\mathbb O_A(G)\in\EGV_{g-d}(\widehat A)$.
Since $\Phi_A[d]$ is exact on these hearts, its inverse gives
$G\hookrightarrow G'$ effacing $\Ext_A^q(F,G)$ with $G'/G$ filtered by $G$.
In both cases the filtration gives $\Supp G'=\Supp G$ and
$\Supp\widehat{G'}=\Supp\widehat G$ by Theorem~A.
\end{proof}

\subsection{Factorization by divisors through the origin}
\label{subsec:dr-auxiliary}

All tensor products in this subsection are derived, and we omit the
superscript $\mathbf L$. We use two consequences of the support criterion.

\begin{lemma}\label{lem:dr-proper-operations}
\leavevmode
\begin{enumerate}[label=\textup{(\roman*)}]
\item Let $B$ be an abelian variety of dimension $n$ and let
$Q_j\in\EGV_{e_j}(B)$ be finitely many sheaves with
$s=n-\sum_j(n-e_j)\ge0$.
If $\dim\bigcap_j\Supp Q_j\le s$, then
the derived tensor product $Q=\bigotimes_jQ_j$ belongs to $\EGV_s(B)$ and
$\FS(Q)\subseteq\sum_j\FS(Q_j)$, where the sum is taken in $\widehat B$.
\item If $Q\in\EGV_s(B)$ and $f:B\to A$ is a homomorphism with
$s\le g$ and $\dim\widehat f^{\,-1}(\FS(Q))\le g-s$, then
$\mathbf Rf_*Q\in\EGV_s(A)$.
\end{enumerate}
\end{lemma}

\begin{proof}
For \textup{(i)}, apply Theorem~\ref{thm:convolution-proper-intersection}
to the $\mathbb O_B(Q_j)$, whose ordinary transforms have supports
$-\Supp Q_j$. Their convolution $U\in\EGV_{n-s}(\widehat B)$ has
support contained in $\sum_j\FS(Q_j)$. By \eqref{eq:balanced-reverse-WIT},
$\mathbb O_{\widehat B}(U)\simeq[-1]_B^*Q$, so $Q\in\EGV_s(B)$
and $\mathbb O_B(Q)\simeq U$, whence $\FS(Q)=\Supp U$.
The empty product is $\cO_B$, with $\FS(\cO_B)=\{0\}$.

For \textup{(ii)}, put $K=\mathbf Rf_*Q$. We have
$\Supp K\subseteq f(\Supp Q)$ and
$\Phi_A(K)[s]\simeq\mathbf L\widehat f^{\,*}\mathbb O_B(Q)$
by \cite[Equation~(8)]{Sch22}. The support of $\Phi_A(K)$ lies in
$\widehat f^{\,-1}(\FS(Q))$, so Theorem~\ref{thm:dr-derived-support}
gives $K\in D^b_{\EGV_s(A)}(A)$. Since $K\in D^{\ge0}$ and
$\Phi_A(K)[s]\in D^{\le0}$, $t$-exactness of $\Phi_A[s]$ gives
$K\in D^{\le0}$, so $K$ is a sheaf.
\end{proof}

\begin{lemma}\label{lem:dr-marked-divisors}
Let $g\ge1$ and let $j:C\hookrightarrow\widehat A$ be the inclusion of a smooth
curve $C=\bigcap_{\nu=1}^{g-1}H_\nu$ cut out by ample divisors $H_\nu$.
For $g=1$ take $C=\widehat A$.
\begin{enumerate}[label=\textup{(\roman*)}]
\item The curve $C$ is connected and the restriction map
$\rho:A=\Pic^0(\widehat A)\to\Pic^0(C)$ is injective.
\item Suppose that $0\in C$, and let $p_1,\ldots,p_m$ be finitely many
non-zero points of $A$. There is a $D\in\EGV_{g-1}(A)$ with
\[
 \FS(D)=C,\qquad 0\in\Supp D,\qquad
 p_1,\ldots,p_m\notin\Supp D,
\]
and there are maps
\[
 \cO_A\longrightarrow D,\qquad D[-1]\longrightarrow\cO_A
\]
which are both non-zero on $H^0$ of the derived fiber at $0$.
\end{enumerate}
\end{lemma}

\begin{proof}
For \textup{(i)}, let $P\in\Pic^0(\widehat A)$. In the Koszul
resolution of $j_*j^*P$, each term of negative degree is a sum of
anti-ample line bundles. By Kodaira vanishing and duality, these line
bundles have cohomology only in degree $g$. The resolution has length
$g-1$, so the negative terms contribute only in positive total degrees
and $H^0(\widehat A,P)\simeq H^0(C,j^*P)$. For $P=\cO_{\widehat A}$
this shows that $C$ is connected. A non-trivial $P$ has no sections,
so $j^*P$ is non-trivial and $\rho$ is injective.

For \textup{(ii)}, we may add an auxiliary non-zero point to the list
and assume $m\ge1$. This ensures that the line bundle $L$ constructed
next has an acyclic twist.

\emph{The line bundle.} Write $o=j^{-1}(0)$ and let $g_C\ge1$ be the
genus of $C$. Since $\rho$ is injective, the spaces
\[
 H^0(C,\omega_C),\qquad H^0(C,\omega_C(-o)),\qquad
 H^0(C,\omega_C\otimes\rho(p_i))\quad(1\le i\le m)
\]
have dimensions $g_C$, $g_C-1$ and $g_C-1$, respectively. Choose
$x_1,\ldots,x_{g_C-1}\in C\setminus\{o\}$ successively. At each step,
consider in each space the sections vanishing at the points already
chosen. Whenever there is a non-zero one, fix it and choose the next point
away from its zeros. This lowers the dimension of each non-zero space of
such sections by one.
Put $L=\cO_C(\sum_\nu x_\nu)$. We obtain
\[
 h^0(\omega_C\otimes L^{-1})=1,\qquad
 h^0(\omega_C\otimes L^{-1}(-o))=0,\qquad
 h^0(\omega_C\otimes L^{-1}\otimes\rho(p_i))=0.
\]
Since $\deg L=g_C-1$, Riemann--Roch and Serre duality give
$h^0(L)=h^1(L)=1$ and show that all $L\otimes\rho(-p_i)$ are acyclic.
The non-zero sections of $L$ vanish only at the $x_\nu$, and those of
$\omega_C\otimes L^{-1}$ do not vanish at $o$. Thus the unique sections
of $L$ and $\omega_C\otimes L^{-1}$ up to scalar are both non-zero at $o$.

\emph{The sheaf $D$.} By Lemma~\ref{lem:acyclic-twist} applied to the
twist by $-p_1$, $j_*L\in\EGV_1(\widehat A)$. Put
$D=[-1]_A^*\Phi_{\widehat A}(j_*L)[1]$. By
Corollary~\ref{thm:ordinary-WIT-equivalence}, $D\in\EGV_{g-1}(A)$ and
$\mathbb O_A(D)\simeq j_*L$, so $\FS(D)=C$. By base change, the derived
fiber of $D$ at $p\in A$ is $\mathbf R\Gamma(C,L\otimes\rho(-p))[1]$.
It vanishes for $p=p_i$, so $p_i\notin\Supp D$.

\emph{The two maps.} The functor $[-1]_A^*\Phi_{\widehat A}$ carries the
first row of
\[
\begin{array}{l@{\qquad}c@{\qquad}c}
 \text{on }\widehat A & k(0)\to j_*L[1] & j_*L\to k(0)\\[2pt]
 \text{on }A & \cO_A\to D & D[-1]\to\cO_A\\[2pt]
 H^0\text{ of the derived fiber at }0
   & \partial_o:\mathbb C\to H^1(C,L)
   & \operatorname{ev}_o:H^0(C,L)\to\mathbb C
\end{array}
\]
to the second. Here $k(0)\to j_*L[1]$ is the boundary map for
$L\subset L(o)$ and $j_*L\to k(0)$ is evaluation at $o$. The third row
is the effect on $H^0$ of the derived fiber at $0$. The map
$\operatorname{ev}_o$ is non-zero since the section of $L$ does not
vanish at $o$. Up to scalar, $\partial_o$ is dual to evaluation of
$H^0(C,\omega_C\otimes L^{-1})$ at $o$, so it is non-zero as well.
Since $H^1(C,L)\ne0$, the derived fiber of $D$ at $0$ is non-zero and
$0\in\Supp D$.
\end{proof}

\Needspace{13\baselineskip}
Let $F\in\EGV_a(A)$ and $G\in\EGV_b(A)$. Morphisms $F\to G[n]$ factor
through shifts of objects of $\EGV_r(A)$ for every $r$ in the range
\eqref{eq:dr-range} below. This range contains all $r$ between $a$ and $b$
and can be larger.

\begin{theorem}[Factorization through an intermediate support dimension]
\label{thm:dr-intermediate-slice}
Let $F\in\EGV_a(A)$ and $G\in\EGV_b(A)$, and let $0\le r\le g$ be an
integer such that
\begin{equation}\label{eq:dr-range}
 \dim(\Supp F\cap\Supp G)\le r\le
 \codim_{\widehat A}(\Supp\widehat F\cap\Supp\widehat G).
\end{equation}
Write $t_+=\max(t,0)$ for $t\in\mathbb Z$. For any $n\in\mathbb Z$, every
morphism $F\to G[n]$ admits both factorizations
\begin{align}
 F&\longrightarrow H[(r-a)_+]\longrightarrow G[n],
     &H&\in\EGV_r(A),\label{eq:dr-intermediate-down}\\
 F&\longrightarrow K[n-(b-r)_+]\longrightarrow G[n],
     &K&\in\EGV_r(A).\label{eq:dr-intermediate-up}
\end{align}
In particular, both factorizations exist for every $r$ between $a$ and $b$.
\end{theorem}

\begin{proof}
For $r$ between $a$ and $b$, \eqref{eq:dr-range} holds since
$\dim(\Supp F\cap\Supp G)\le\min(a,b)$ and since $\Supp\widehat F$ and
$\Supp\widehat G$ have codimensions $a$ and $b$ in $\widehat A$ when
$F,G\ne0$.

\emph{Step 1. Reductions and numerics.}
To get \eqref{eq:dr-intermediate-up} from \eqref{eq:dr-intermediate-down},
factor $\widehat G\to\widehat F[n]$ on $\widehat A$ with
$(a,b,r)$ replaced by $(g-b,g-a,g-r)$. The support bounds
interchange by \eqref{eq:uniform-WIT-support} and symmetric biduality.
Transforming back reverses the arrows and negates the shift
$(b-r)_+$, so after shifting by $[n]$ the intermediate shift is $n-(b-r)_+$.

For \eqref{eq:dr-intermediate-down}, we may assume that $g>0$ and
that $\eta:F\to G[n]$ is non-zero. Both $\Supp F\cap\Supp G$ and
$\Supp\widehat F\cap\Supp\widehat G$ in \eqref{eq:dr-range} are non-empty,
since disjoint supports on either side force all Ext groups to vanish.
The dimension theorem on $A$ and $\widehat A$ gives
$a+b-g\le r\le a+b$. Put
\[
 k=b+(a-r)_+,\qquad l=b-(r-a)_+.
\]
Then $0\le l\le b\le k\le g$ and
\begin{equation}\label{eq:dr-kl}
 a+2b-k-l=r,\qquad b-l=(r-a)_+ .
\end{equation}

\emph{Step 2. Choice of curves and divisors.}
Write $(x,y,t)$ for the coordinates on $A^3$ and $(u,v,w)$ for those on
$\widehat A^3$. Put
\[
 \mathcal X=\Supp F\times\Supp G\times\Supp G\subseteq A^3,\qquad
 \mathcal Y=\FS(F)\times\FS(G)\times\FS(G)\subseteq\widehat A^3 .
\]
Let $\Delta_1,\Delta_2$ be the diagonals $x=t$, $y=t$ on $A^3$ and
$u=w$, $v=w$ on $\widehat A^3$. We divide each of $\mathcal X$ and
$\mathcal Y$ into four locally closed \emph{strata}, according to whether
a point lies on $\Delta_1$ and whether it lies on $\Delta_2$. For a
stratum $Z$ and $\nu=1,2$ let $\varepsilon_\nu(Z)=0$ if
$Z\subseteq\Delta_\nu$, and $\varepsilon_\nu(Z)=1$ if
$Z\cap\Delta_\nu=\varnothing$.

Choose $k+l$ curves $C_1,\ldots,C_k$ and $C'_1,\ldots,C'_l$ independently
in $\widehat A$, each cut out by $g-1$ general members of a sufficiently
ample linear system through $0$. First jets at $0$ and Bertini
elsewhere give smoothness
\cite[Tags~\texttt{0B5U}, \texttt{0FD4}]{StacksProject}.
Put $\Sigma=\sum_{i=1}^kC_i$ and $\Sigma'=\sum_{j=1}^lC'_j$, with empty
sum $\{0\}$. We claim that for a general choice of the curves and every
stratum $Z$ of $\mathcal Y$,
\begin{equation}\label{eq:dr-drop-curves}
 \dim\{(u,v,w)\in Z\mid u-w\in\Sigma',\ v-w\in\Sigma\}
 \le\dim Z-\varepsilon_1(Z)(g-l)-\varepsilon_2(Z)(g-k).
\end{equation}
A zero difference imposes no condition. Consider the condition
$u-w\in\Sigma'$ on a stratum where $u\ne w$. For $l=0$ the locus is
empty. Otherwise write $u-w=\sum_jz'_j$ with $z'_j\in C'_j$ and fix the
set of indices $j$ with $z'_j\ne0$, of cardinality $i\ge1$. Over $(u,v,w)$
these $z'_j$ vary in dimension at most $(i-1)g$ since their sum is fixed.
Each imposes $g-1$ independent conditions on the sections defining the
corresponding $C'_j$. Passing from $Z$ to the incidence variety over the
parameter space $\mathcal M$ of all the curves, the condition thus
contributes at most
\[
 (i-1)g-i(g-1)=-(g-i)\le-(g-l)
\]
to the dimension, relative to $\dim Z+\dim\mathcal M$.
The same count with $k$ in place of $l$ applies to $v-w\in\Sigma$ where
$v\ne w$. The two bounds add since the $C_i$ and $C'_j$ vary
independently. Only components dominating $\mathcal M$ meet the fiber
over a general point of $\mathcal M$, so the fiber dimension theorem
gives \eqref{eq:dr-drop-curves}. The strata and the sets of indices are
finite in number, so one general choice works for all.

Fix the curves. For each $C_i$ and $C'_j$, let $D_i$ and $E_j$,
respectively, be sheaves as in
Lemma~\ref{lem:dr-marked-divisors}\textup{(ii)}. We choose them in turn so
that for every stratum $Z$ of $\mathcal X$,
\begin{equation}\label{eq:dr-drop-divisors}
\begin{aligned}
 &\dim\Bigl\{(x,y,t)\in Z\Bigm|
   x-t\in\bigcap_i\Supp D_i,\ y-t\in\bigcap_j\Supp E_j\Bigr\}\\
 &\qquad\le\dim Z-\varepsilon_1(Z)k-\varepsilon_2(Z)l .
\end{aligned}
\end{equation}
When choosing $D_i$, consider the components of the loci cut out in the
strata by the sheaves already chosen. On each component where $x\ne t$,
pick one point and require $\Supp D_i$ to miss the value of $x-t$ there.
Then $x-t\in\Supp D_i$ defines a proper closed subset of the component,
which drops in dimension or disappears. Proceed in the same way for
$E_j$ and $y-t$. This proves \eqref{eq:dr-drop-divisors}.

Put $D=\bigotimes_{i=1}^k D_i$ and $E=\bigotimes_{j=1}^l E_j$, where empty
products are $\cO_A$. On $A^3$ write $\delta_1=x-t$, $\delta_2=y-t$ and
$\mu=x+y-t$, and define the bifunctor
\[
 \mathcal B(P,Q)=\mathbf R\mu_*\bigl((F\boxtimes G\boxtimes G^\dagger)
                     \otimes\delta_1^*P\otimes\delta_2^*Q\bigr).
\]
Put $H=\mathcal B(D,E)$. We show in Step~3 that $\eta$ factors through
$H[b-l]$ and in Step~4 that $H\in\EGV_r(A)$. By \eqref{eq:dr-kl}, this
proves \eqref{eq:dr-intermediate-down}.

\emph{Step 3. The factorization.}
The maps of Lemma~\ref{lem:dr-marked-divisors}\textup{(ii)} have products
$\varphi:\cO_A\to D$ and $\psi:E[-l]\to\cO_A$. They induce a
split injection $\mathbf1\otimes\varphi$ and a split surjection
$\mathbf1\otimes\psi$. Indeed, for the inclusion $\iota:\{0\}\hookrightarrow A$,
$\mathbf1\otimes\varphi$~and~$\mathbf1\otimes\psi$ are the images under $\iota_*$
of $\mathbf L\iota^*\varphi:\mathbb C\to\mathbf L\iota^*D$ and
$\mathbf L\iota^*\psi:\mathbf L\iota^*E[-l]\to\mathbb C$, each non-zero
on $H^0$ by K\"unneth and hence split over $\mathbb C$.
Write $p$ for a retraction of $\mathbf1\otimes\varphi$ and $s$ for a
section of $\mathbf1\otimes\psi$.
By the unit identity for \eqref{eq:dr-adjoint}, $\eta$ is the composite
\[
 F\xrightarrow{\operatorname{id}\star c} F\star G^\star\star G
  \xrightarrow{\bar\eta\star\operatorname{id}}G[n],
\]
where $c:\mathbf1\to G^\star\star G$ is coevaluation and
$\bar\eta:F\star G^\star\to\mathbf1[n]$ is adjoint to $\eta$.
We construct the commutative diagram
\begin{equation}\label{eq:dr-factorization-diagram}
\begin{tikzcd}[column sep=normal]
 F \arrow[r,dashed,"\widetilde c"] \arrow[dr,"\operatorname{id}\star c"']
  & F\star((G^\star\star G)\otimes E[-l]) \arrow[r,"\varphi"] \arrow[d,"\psi"']
    & H[b-l] \arrow[d,"\psi"]\\
  & F\star G^\star\star G \arrow[r,"\varphi"'] \arrow[dr,"\bar\eta\star\operatorname{id}"']
    & ((F\star G^\star)\otimes D)\star G \arrow[d,dashed,"\widetilde\eta"]\\
  & & G[n].
\end{tikzcd}
\end{equation}
The square is $\mathcal B(-,-)[b]$ applied to $\varphi$ and $\psi$. To identify
its terms, push forward first along $(x,y-t)$ for the two terms in the
middle column and along $(x-t,y)$ for the two terms in the middle row.
Both use the projection formula in convolution order $(x,-t,y)$ since
$G^\star=[-1]_A^*G^\dagger[b]$. The dashed arrows are
\[
 \widetilde c=\operatorname{id}_F\star((c\otimes\operatorname{id})\circ s),\qquad
 \widetilde\eta=(p[n]\circ(\bar\eta\otimes\operatorname{id}_D))\star\operatorname{id}_G .
\]
The two triangles commute since $(\mathbf1\otimes\psi)s=\operatorname{id}$ and
$p(\mathbf1\otimes\varphi)=\operatorname{id}$. The path through $F\star G^\star\star G$ is
$\eta$, so the path through $H[b-l]$ is $\eta$ as well.

\emph{Step 4. The support bounds.}
The exterior product $F\boxtimes G\boxtimes G^\dagger$ is extremal
by K\"unneth. By Corollary~\ref{lem:dr-cm-duality}\textup{(ii)}, its
ordinary transform has support $\FS(F)\times\FS(G)\times(-\FS(G))$.
Since $\delta_1,\delta_2$ are quotients with connected kernels,
Proposition~\ref{prop:subvariety-quotient-functoriality} shows that
$\delta_1^*D_i$ and $\delta_2^*E_j$ are extremal of codimension one
with
\[
 \FS(\delta_1^*D_i)=\{(z,0,-z)\mid z\in C_i\},\qquad
 \FS(\delta_2^*E_j)=\{(0,z',-z')\mid z'\in C'_j\}.
\]
We apply Lemma~\ref{lem:dr-proper-operations}\textup{(i)} to all
factors at once, with expected dimension $a+2b-k-l=r$, and then
\textup{(ii)} to $\mu$. We must bound by $r$ the dimension of the
intersection of the supports on $A^3$, which is the union over the
strata of $\mathcal X$ of the loci in \eqref{eq:dr-drop-divisors}. On
$\widehat A$ we must bound by $g-r$ the dimension of the set of $\alpha$
for which $\widehat\mu(\alpha)=(\alpha,\alpha,-\alpha)$ has the form
\[
 (u,v,-w)+(z,0,-z)+(0,z',-z'),\qquad
 (u,v,w)\in\mathcal Y,\quad z\in\Sigma,\quad z'\in\Sigma'.
\]
Comparing coordinates gives $\alpha=u+z=v+z'=w+z+z'$, that is,
\begin{equation}\label{eq:dr-incidence}
 u-w=z'\in\Sigma',\qquad v-w=z\in\Sigma,\qquad \alpha=u+v-w .
\end{equation}
Since $\alpha$ is determined by $(u,v,w)$, it suffices to bound by
$g-r$ the dimensions of the loci in \eqref{eq:dr-drop-curves}.

Both bounds follow from one computation. In each row of the table,
$\bar a,\bar b,\bar b$ are the dimensions of the three factors of
$\mathcal X$ or $\mathcal Y$, $\bar r$ is the required bound, and
$\bar k,\bar l$ are the drops off $\Delta_1,\Delta_2$ in
\eqref{eq:dr-drop-divisors} or \eqref{eq:dr-drop-curves}, and $\bar c$ is
the dimension of the intersection of the first two factors.
\[
\begin{array}{c|cccccc}
 &\bar a&\bar b&\bar r&\bar k&\bar l&\bar c\\ \hline
 \mathcal X&a&b&r&k&l&\dim(\Supp F\cap\Supp G)\\
 \mathcal Y&g-a&g-b&g-r&g-l&g-k&\dim(\FS(F)\cap\FS(G))
\end{array}
\]
On $\Delta_1\cap\Delta_2$ all three coordinates coincide, so the bound
there is $\bar c$. On
$\Delta_1\setminus\Delta_2$ it is $\bar c+\bar b-\bar l$, on
$\Delta_2\setminus\Delta_1$ it is $\bar a+\bar b-\bar k$, and off
$\Delta_1\cup\Delta_2$ it is $\bar a+2\bar b-\bar k-\bar l$. Their maximum is
\[
 \max\{\bar c,\bar a+\bar b-\bar k\}+\max\{0,\bar b-\bar l\}
 =\min(\bar a,\bar r)+(\bar r-\bar a)_+=\bar r,
\]
since $\bar c\le\min(\bar a,\bar r)$ by \eqref{eq:dr-range} and in both rows
$\bar a+\bar b-\bar k=\min(\bar a,\bar r)$ and
$\bar b-\bar l=(\bar r-\bar a)_+$. This proves both
bounds, hence $H\in\EGV_r(A)$.
\end{proof}

\subsection{Effacement and the proof of realization}\label{subsec:dr-proof}

\begin{lemma}\label{lem:dr-two-effacements}\label{thm:dr-mixed}
Let $Y\in\EGV_d(A)$ and $q>0$. Each morphism of either of the
following types can be effaced by some monomorphism
$Y\hookrightarrow Y'$ in $\EGV_d(A)$.
\begin{enumerate}[label=\textup{(\roman*)}]
\item $X\to Y[q]$ with $X\in\EGV_d(A)$, where $\Supp X$ and $\Supp Y$ have no
common component or $\Supp\widehat X$ and $\Supp\widehat Y$ have no
common component.
\item $W\to Y[q+d-a]$ with $W\in\EGV_a(A)$ and $0\le a<d$, provided that
the map
\[
 \Ext^q_{\EGV_a(A)}(T,T')\longrightarrow\Ext^q_A(T,T')
\]
is surjective for all $T,T'\in\EGV_a(A)$.
\end{enumerate}
\end{lemma}

\begin{proof}
It suffices to factor the given morphism so that its last factor is a
shift of a morphism $K\to Y[1]$ with $K\in\EGV_d(A)$. Indeed, by
extension-closure, $K\to Y[1]$ is represented by an exact sequence
$0\to Y\to Y'\to K\to0$ in $\EGV_d(A)$, and $Y\hookrightarrow Y'$
effaces $K\to Y[1]$ and hence the given morphism.

In \textup{(i)}, we may assume that $X\to Y[q]$ is non-zero, so
$\Supp X\cap\Supp Y$ and $\Supp\widehat X\cap\Supp\widehat Y$ are
non-empty. If $\Supp X$ and $\Supp Y$ share no component, put $r=d-1$.
Then
\[
 0\le\dim(\Supp X\cap\Supp Y)\le r\le d
 \le\codim_{\widehat A}(\Supp\widehat X\cap\Supp\widehat Y).
\]
Otherwise $\Supp\widehat X$ and $\Supp\widehat Y$ share no component,
and we put $r=d+1$. Then
\[
 \dim(\Supp X\cap\Supp Y)\le d\le r
 \le\codim_{\widehat A}(\Supp\widehat X\cap\Supp\widehat Y)\le g.
\]
In either case \eqref{eq:dr-range} holds for $(X,Y)$.
Use \eqref{eq:dr-intermediate-up} first for $X\to Y[q]$ in dimension
$r$, then for the resulting morphism $X\to H[q-(d-r)_+]$ in dimension
$d=\dim\Supp X$. We get
\[
 X\longrightarrow K[q-1]\longrightarrow H[q-(d-r)_+]
       \longrightarrow Y[q],\qquad K\in\EGV_d(A),\quad H\in\EGV_r(A),
\]
since $(d-r)_++(r-d)_+=1$. The composite $K[q-1]\to Y[q]$ is a
shift of a morphism $K\to Y[1]$.

In \textup{(ii)}, we construct a commutative diagram with
$Z,T\in\EGV_a(A)$ and $K\in\EGV_d(A)$,
\begin{equation}\label{eq:dr-two-factorizations}
\begin{tikzcd}[column sep=large]
 W \arrow[r] & Z[q-1] \arrow[r] \arrow[d,dashed] & T[q] \arrow[d]\\
  & K[q-1+d-a] \arrow[r,dashed] & Y[q+d-a].
\end{tikzcd}
\end{equation}
By \eqref{eq:dr-intermediate-up} with $r=a$, the morphism
$W\to Y[q+d-a]$ factors through some $T[q]$ with $T\in\EGV_a(A)$. By
hypothesis, $W\to T[q]$ is a Yoneda product in $\EGV_a(A)$. Let
$Z[q-1]\to T[q]$ be its last degree-one factor, where $Z=W$ if $q=1$.
Shifting $Z[q-1]\to T[q]\to Y[q+d-a]$ by $[1-q]$
gives $Z\to Y[d-a+1]$. By \eqref{eq:dr-intermediate-down} with $r=d$,
this factors through $K[d-a]$ for some $K\in\EGV_d(A)$, which gives the
dashed arrows. The lower one is a shift of a morphism $K\to Y[1]$.
\end{proof}

\begin{remark}\label{rem:dr-avoidance}
The following refinement is not used below.
In Lemma~\ref{lem:dr-two-effacements}\textup{(ii)} we may choose
$Y\hookrightarrow Y'$ with $\dim(\FS(Y')\cap P)<g-d$
for a fixed closed $P\subseteq\widehat A$ if $\dim P\le g-d$ and
$\dim(\FS(Y)\cap P)<g-d$.
Indeed, in the last application of \eqref{eq:dr-intermediate-down}
we have $l=a$. Hence \eqref{eq:dr-incidence} gives
$\FS(K)\subseteq\FS(Y)+\Sigma'$, where $\Sigma'=\sum_{j=1}^aC'_j$.
Include the pairs $\alpha\in P$, $v\in\FS(Y)$ with
$\alpha\ne v$ in the incidence count when choosing $C'_1,\ldots,C'_a$.
The condition $\alpha-v\in\Sigma'$ leaves dimension at most
$2(g-d)-(g-a)<g-d$. For $\alpha=v$ the bound follows from
$\dim(\FS(Y)\cap P)<g-d$.
By exactness, $\FS(Y')=\FS(Y)\cup\FS(K)$.
\end{remark}

\begin{lemma}\label{lem:dr-moving}
Let $0<d<g$ and $F\in\EGV_d(A)$. There is an exact sequence
$0\to M\to V\to W\to0$ in $\Coh(A)$ with $M\in\EGV_d(A)$ and
$W\in\EGV_{d-1}(A)$, such that $F$ is a direct summand of $M$ and the
following holds. For every $Y\in\EGV_d(A)$ there is an exact sequence
$0\to N\to V\to W'\to0$ with the same $V$ and
\[
 N\in\EGV_d(A),\qquad W'\in\EGV_{d-1}(A),\qquad
 \dim(\Supp\widehat N\cap\Supp\widehat Y)<g-d .
\]
Here $N$ and $W'$ may depend on $Y$.
\end{lemma}

\begin{proof}
\emph{Step 1. Homogeneous bundles from a curve.}
Take smooth curves $i:Z=\bigcap_{\nu=1}^{g-1}H_\nu\hookrightarrow A$
and $C=\bigcap_{\nu=1}^{g-1}H'_\nu\subset\widehat A$ cut out by ample
divisors through $0$. Both are connected by
Lemma~\ref{lem:dr-marked-divisors}\textup{(i)}.
Fix a non-zero point on each component of $\Supp F$.
By Lemma~\ref{lem:dr-marked-divisors}\textup{(ii)} there is a
$D\in\EGV_{g-1}(A)$ with $\FS(D)=C$ such that $\Supp D$ misses these
marked points.

Let $g_Z$ be the genus of $Z$. The Abel image of $Z^{g_Z-1}$ is closed and
proper in the irreducible $g_Z$-dimensional $\Pic^{g_Z-1}(Z)$
\cite[Tag~\texttt{0BA0}]{StacksProject}. By Riemann--Roch,
its complement $\Omega$ consists of the acyclic line bundles. For $L\in\Omega$, Lemma~\ref{lem:acyclic-twist} gives
$i_*L\in\EGV_1(A)$. We show that
\begin{equation}\label{eq:dr-homogeneous-from-curve}
 U_L=D\star i_*L\in\EGV_g(A),\qquad
 \FS(U_L)=C\cap\FS(i_*L).
\end{equation}
By \eqref{eq:uniform-WIT-support}, $\FS(i_*L)=V^0(A,i_*L)$ is a non-empty
divisor. It misses $0$ since $L$ is acyclic. As $C$ is irreducible and
contains $0$, the intersection $C\cap\FS(i_*L)$ is finite. It is
non-empty since $C\cdot\FS(i_*L)>0$ by ampleness of the $H'_\nu$.
Now \eqref{eq:dr-homogeneous-from-curve} follows from
Theorem~\ref{thm:convolution-proper-intersection}, which gives
$\mathbb O_A(U_L)\simeq\mathbb O_A(D)\otimes\mathbb O_A(i_*L)$.

\emph{Step 2. The common middle term.}
Fix $L_0\in\Omega$. Put $X=F\otimes U_{L_0}^\vee$ and
\[
 \Xi(P)=X\otimes^{\mathbf L}(D\star i_*P)\qquad(P\in D^b(Z)).
\]
By Remark~\ref{rem:extreme-slices}, $U_L,U_L^\vee$ have positive rank
and are filtered by line bundles in $\Pic^0(A)$. Hence $X$ and
$\Xi(L)=X\otimes U_L$ are filtered by twists of $F$ by such line bundles
and belong to $\EGV_d(A)$. Coevaluation and $\operatorname{tr}/\rk U_{L_0}$ make
$F$ a direct summand of $M=\Xi(L_0)=F\otimes U_{L_0}^\vee\otimes U_{L_0}$.

For $z$ in an open neighborhood $Z^\circ$ of $0$ in $Z$, the translate
$D\star k(i(z))$ still misses the marked points of $\Supp F=\Supp X$.
Hence $\dim(\Supp X\cap\Supp(D\star k(i(z))))\le d-1$,
so $\Xi(k(z))\in\EGV_{d-1}(A)$ by
Lemma~\ref{lem:dr-proper-operations}\textup{(i)}.
Fix a single $J\in\Pic^{3g_Z}(Z)$. For $L\in\Omega$, $J\otimes L^{-1}$ has
degree $2g_Z+1$ and is globally generated, so we can choose
$L\hookrightarrow J$ non-vanishing on the finite set $Z\setminus Z^\circ$.
Its cokernel $Q_L=J/L$ is filtered by skyscraper sheaves $k(z)$ with
$z\in Z^\circ$, so $W_L=\Xi(Q_L)\in\EGV_{d-1}(A)$ by extension-closure.
Applying $\Xi$ to $L\to J\to Q_L$ now shows that $V=\Xi(J)$ is a sheaf,
independent of $L$, and gives an exact sequence
\[
 0\longrightarrow\Xi(L)\longrightarrow V\longrightarrow W_L\longrightarrow0
 \qquad(L\in\Omega).
\]
We use it for $L_0$ and for a second line bundle $L\in\Omega$, which
will depend on $Y$. With $W=W_{L_0}$, $N=\Xi(L)$ and $W'=W_L$, the row
and the column of
\begin{equation}\label{eq:dr-moving-diagram}
\begin{tikzcd}[row sep=small]
 & N=\Xi(L) \arrow[d,hook] & \\
 M=\Xi(L_0) \arrow[r,hook] & V=\Xi(J) \arrow[r,two heads] \arrow[d,two heads]
   & W=\Xi(J/L_0)\\
 & W'=\Xi(J/L) &
\end{tikzcd}
\end{equation}
are the two required exact sequences. It remains to choose $L$.

\emph{Step 3. Moving $N$.}
Fix $Y\in\EGV_d(A)$. By Lemma~\ref{lem:dr-proper-operations}\textup{(i)},
\begin{equation}\label{eq:dr-moving-support}
 \FS(N)\subseteq\bigcup_{\beta\in\FS(U_L)}(\beta+\FS(X)),
\end{equation}
where both sides are empty or of pure dimension $g-d$. The elements
$\beta\in\widehat A$ for which $\beta+\FS(X)$ and $\FS(Y)$ share a
component form a finite union of cosets of the stabilizers of the
components of $\FS(X)$. These stabilizers are closed and proper since
the components have dimension $g-d<g$.
None of the cosets contains $C$. Otherwise, since $0\in C$, the coset is
the stabilizer itself, and $C$, being connected, lies in a proper
abelian subvariety $B'\subset\widehat A$. A
non-trivial line bundle in $\Pic^0(\widehat A/B')$ pulls back to a
non-trivial line bundle in $\Pic^0(\widehat A)$, which would then
restrict trivially to $C$, contradicting
Lemma~\ref{lem:dr-marked-divisors}\textup{(i)}.
Since $C$ is irreducible, only finitely many $\beta_j\in C$ lie in these
cosets.

Since $\Omega$ is dense open, we can choose
$L\in\Omega\cap\bigcap_j(\Omega\otimes i^*P_{-\beta_j})$,
so all $L\otimes i^*P_{\beta_j}$ are acyclic. Then
$\beta_j\notin V^0(A,i_*L)=\FS(i_*L)$ for all $j$, and
\eqref{eq:dr-homogeneous-from-curve} shows that $\FS(U_L)\subseteq C$
contains none of the $\beta_j$. By \eqref{eq:dr-moving-support},
$\FS(N)$ and $\FS(Y)$ share no component. Since both are empty or of
pure dimension $g-d$, their intersection has dimension less than $g-d$.
The same holds for $\Supp\widehat N\cap\Supp\widehat Y=-(\FS(N)\cap\FS(Y))$.
\end{proof}

\Needspace{11\baselineskip}
\begin{proof}[Proof of Theorem~\ref{thm:dr-realization}]
We prove surjectivity of the Ext comparison by induction on $d$,
with $d=0,g$ given by Proposition~\ref{prop:dr-cojet-effacement}\textup{(ii)}.
For $0<d<g$, let
$\eta:F\to G[q]$ be as in \eqref{eq:dr-ext-comparison}.
Extension-closure gives the case $q=1$, so take $q\ge2$.

Let $M$ and $V$ be as in Lemma~\ref{lem:dr-moving}. Extend $\eta$ by zero on a
complement of $F$ in $M$ to $\eta_M:M\to G[q]$. We construct
monomorphisms $G\hookrightarrow Y\hookrightarrow Y'\hookrightarrow Y''$
in $\EGV_d(A)$ and a commutative diagram
\begin{equation}\label{eq:dr-effacement-diagram}
\begin{tikzcd}[column sep=large]
  M \arrow[r] \arrow[d,"\eta_M"']
  & V \arrow[r] \arrow[d,dashed,"\widetilde\eta"]
  & W' \arrow[d,dashed,"\zeta"] \arrow[dr,"0"] & \\
 G[q] \arrow[r] & Y[q] \arrow[r] & Y'[q] \arrow[r] & Y''[q].
\end{tikzcd}
\end{equation}
Here $M\to V$ and $V\to W'$ come from the two different exact sequences
in Lemma~\ref{lem:dr-moving}. The top row need not be exact. The kernel
of $V\to W'$ is $N$, whereas $M$ is the kernel of $V\to W$. Given the diagram, the composite
$M\to G[q]\to Y''[q]$ is zero. Restricting it to
$F\subseteq M$ shows that $G\hookrightarrow Y''$ effaces $\eta$.

\emph{The object $Y$ and the map $\widetilde\eta$.}
The Ext sequence of $0\to M\to V\to W\to0$
gives the obstruction $\xi\in\Ext_A^{q+1}(W,G)$ to extending $\eta_M$ to $V$.
By induction, \eqref{eq:dr-ext-comparison} is surjective for
$\EGV_{d-1}(A)$, so Lemma~\ref{lem:dr-two-effacements}\textup{(ii)} applies
with $a=d-1$ in degree $q$. It gives $G\hookrightarrow Y$ effacing $\xi$,
so $M\to G[q]\to Y[q]$ extends to $\widetilde\eta:V\to Y[q]$.

\emph{The object $Y'$ and the map $\zeta$.}
Choose the second sequence $0\to N\to V\to W'\to0$ of
Lemma~\ref{lem:dr-moving} for this $Y$.
Since $\Supp\widehat N$ and $\Supp\widehat Y$ share no component,
Lemma~\ref{lem:dr-two-effacements}\textup{(i)} gives $Y\hookrightarrow Y'$
effacing the restriction $\widetilde\eta|_N$. Hence $V\to Y[q]\to Y'[q]$
vanishes on $N$ and factors through some $\zeta:W'\to Y'[q]$.

\emph{The object $Y''$.}
Lemma~\ref{lem:dr-two-effacements}\textup{(ii)} with $a=d-1$ in degree
$q-1>0$ gives $Y'\hookrightarrow Y''$ effacing $\zeta$.
\end{proof}

Compare \cite[Lemma~2.1]{Orl11} for each finite closed support
when $d=0$ and \cite[Theorems~2.9 and~2.12]{Bri20} for homogeneous
bundles via representations when $d=g$.

\Needspace{6\baselineskip}
\begin{corollary}\label{cor:dr-serre}
Let $0\le d\le g$. The category $D^b(\EGV_d(A))$ is Hom-finite with Serre functor
$(-\otimes\omega_A)[g]\simeq[g]$, hence $g$-Calabi--Yau.
The Yoneda global dimension of $\EGV_d(A)$ is $g$. If $g>0$,
then $\EGV_d(A)$ has no non-zero projective or injective objects.
\end{corollary}

\begin{proof}
By Theorem~\ref{thm:dr-realization}, Serre duality on $A$
\cite[Tag~\texttt{0FY8}]{StacksProject} restricts to
$D^b_{\EGV_d(A)}(A)$. Hence Ext vanishes above $g$ and
$\Ext^g(F,F)\simeq\End(F)^\vee$, which is non-zero for $F\ne0$
and thus rules out non-zero projectives and injectives when $g>0$.
Each $\EGV_d(A)$ is non-zero since $\cO_A\twoheadrightarrow k(0)$
factors through $H\in\EGV_d(A)$ by Theorem~\ref{thm:dr-intermediate-slice}.
\end{proof}

\Needspace{6\baselineskip}
\subsection{Further consequences of intermediate factorization}
\label{subsec:dr-further-factorization}

\begin{corollary}[Possible shifts]\label{cor:dr-all-shifts}
Let $F$, $G$ and $r$ be as in Theorem~\ref{thm:dr-intermediate-slice}, and
let $F\to G[n]$ be a non-zero morphism. For $p\in\mathbb Z$, it factors
through $H[p]$ for some $H\in\EGV_r(A)$ if and only if
\[
 (r-a)_+\le p\le n-(b-r)_+.
\]
Put $p_0=(r-a)_+$ and $p_1=n-(b-r)_+$. Then $p_0\le p_1$ and the
morphism is the composite of a single chain through all these shifts,
\[
 F\longrightarrow H_{p_0}[p_0]\longrightarrow H_{p_0+1}[p_0+1]
  \longrightarrow\cdots\longrightarrow H_{p_1}[p_1]\longrightarrow G[n],
\]
with $H_p\in\EGV_r(A)$ for $p_0\le p\le p_1$.
\end{corollary}

\begin{proof}
If $F\to G[n]$ factors through $H[p]$, both maps in $F\to H[p]\to G[n]$
are non-zero. By Corollary~\ref{lem:dr-cm-duality}\textup{(iii)} and
vanishing in negative degrees, $p$, $p-(r-a)$, $n-p$ and $n-p-(b-r)$ are
all non-negative, so $p_0\le p\le p_1$.

Conversely, use \eqref{eq:dr-intermediate-down}, then apply
\eqref{eq:dr-intermediate-up} in dimension $r$ to
$H[p_0]\to G[n]$ shifted by $[-p_0]$. This gives
\[
 F\longrightarrow H[p_0]\longrightarrow K[p_1]
     \longrightarrow G[n],\qquad H,K\in\EGV_r(A).
\]
The middle map is non-zero, so $p_0\le p_1$.
By Theorem~\ref{thm:dr-realization}, it is a shifted Yoneda product in
$\EGV_r(A)$. Its degree-one factors give the chain. If $p_0=p_1$, there is
nothing to insert.
\end{proof}

\begin{corollary}[Simultaneous factorizations]
\label{cor:dr-uniform-intermediate}\label{cor:dr-adjacent-factorization}
\label{cor:dr-intermediate-cover}
Fix $G\in\EGV_b(A)$ and finitely many $F_\nu\in\EGV_{a_\nu}(A)$.
Let $I$ be the set of integers $0\le r\le g$ which satisfy
\eqref{eq:dr-range} for every pair $(F_\nu,G)$. For each $r\in I$ there are
$H_r,K_r\in\EGV_r(A)$ and maps
\[
 u_r:G\to H_r[(r-b)_+],\qquad v_r:K_r\to G[(b-r)_+]
\]
inducing surjections for every $\nu$ and every $n\in\mathbb Z$,
\begin{equation}\label{eq:dr-uniform-intermediate}
\begin{aligned}
 u_r^*:\Ext_A^{n-(r-b)_+}(H_r,F_\nu)&\twoheadrightarrow\Ext_A^n(G,F_\nu),\\
 (v_r)_*:\Ext_A^{n-(b-r)_+}(F_\nu,K_r)&\twoheadrightarrow\Ext_A^n(F_\nu,G).
\end{aligned}
\end{equation}
We may take $H_b=K_b=G$ and $u_b=v_b=\operatorname{id}_G$ and choose the other $u_r$ and
$v_r$, for $r\in I$, as composites along the chains
\[
\begin{aligned}
 G&\to H_{b+1}[1]\to H_{b+2}[2]\to\cdots,
  &\qquad G&\to H_{b-1}\to H_{b-2}\to\cdots,\\
 \cdots&\to K_{b-2}[-2]\to K_{b-1}[-1]\to G,
  &\qquad \cdots&\to K_{b+2}\to K_{b+1}\to G .
\end{aligned}
\]
A step has degree one if its target has the larger support
dimension, and degree zero otherwise.
For $r\in I$ with $r\le b$, any $G\twoheadrightarrow F_\nu$ factors
as $G\xrightarrow{u_r}H_r\twoheadrightarrow F_\nu$.
\end{corollary}

\begin{proof}
The interval $I$ contains $b$. For $t\in\{\min I,\max I\}\setminus\{b\}$,
factor all basis vectors $\xi\in\Ext_A^n(G,F_\nu)$ through $H_\xi[(t-b)_+]$
by \eqref{eq:dr-intermediate-down} and $\zeta\in\Ext_A^n(F_\nu,G)$ through
$K_\zeta[n-(b-t)_+]$ by \eqref{eq:dr-intermediate-up}.
Properness and Serre duality make the sums $H_t=\bigoplus_\xi H_\xi$,
$K_t=\bigoplus_\zeta K_\zeta$ over all $\nu,n$ and basis vectors finite,
so we take $G\to H_\xi[(t-b)_+]$ as components of $u_t$ and, after shifting
by $[(b-t)_+-n]$, $K_\zeta\to G[(b-t)_+]$ as components of $v_t$.
Factor $u_t,v_t$ successively from $t$ toward $b$ by
Theorem~\ref{thm:dr-intermediate-slice}.
For $r$ between $b$ and $t$, $(r-b)_++(t-r)_+=(t-b)_+$ and likewise
with $b,t$ interchanged. Thus $\xi$ factors through $u_r$ and
$\zeta$ through $v_r[n-(b-r)_+]$. For $n=0$ and $r\le b$, surjectivity
of $u_r^*$ gives $\epsilon=\lambda\circ u_r$ for any
$\epsilon:G\twoheadrightarrow F_\nu$, so $\lambda:H_r\to F_\nu$ is surjective.
\end{proof}

\begin{corollary}[Factorization through an interval]
\label{cor:dr-interval-factorization}
For integers $0\le s\le t\le g$, let $\mathcal T_{[s,t]}$ be the thick
subcategory of $D^b(A)$ generated by $\EGV_r(A)$ for $s\le r\le t$.
Let $F$ and $G$ be extremal sheaves, and let $I$ be the set of integers
$0\le r\le g$ which satisfy \eqref{eq:dr-range}.
If $[s,t]\cap I\ne\varnothing$, the Verdier quotient functor
$\pi:D^b(A)\to D^b(A)/\mathcal T_{[s,t]}$ sends every morphism
$F\to G[n]$ and $G\to F[n]$, $n\in\mathbb Z$, to zero. This applies in particular when
$\dim\Supp F<s\le t<\dim\Supp G$.
\end{corollary}

\begin{proof}
For any integer $r\in[s,t]\cap I$, the morphisms $F\to G[n]$ and
$G\to F[n]$ factor through $H[p]$ and $K[p']$, respectively, with
$H,K\in\EGV_r(A)$, by Theorem~\ref{thm:dr-intermediate-slice}.
\end{proof}

\begin{remark}\label{rem:dr-intermediate-localization}
Corollary~\ref{cor:dr-interval-factorization} concerns only the
morphisms $\pi(\alpha)$ and $\pi(\beta)$ for $\alpha:F\to G[n]$ and
$\beta:G\to F[n]$ in $D^b(A)$. It does not assert that
$\Hom(\pi F,\pi G[n])=0$ in the quotient. A general morphism there is
represented by a roof $F\xleftarrow{u}Z\xrightarrow{f}G[n]$ with
$\operatorname{Cone}(u)\in\mathcal T_{[s,t]}$. It vanishes precisely
when $\pi(f)=0$, and the corollary does not apply to $f$ since $Z$
need not be extremal.

By Theorem~\ref{thm:dr-derived-support},
\[
 \mathcal T_{[s,t]}\subseteq
 D^b_{\mathrm{supp}\le t}(A)\cap
 \Phi_A^{-1}D^b_{\mathrm{supp}\le g-s}(\widehat A),
\]
since the right-hand side is thick and contains the generators.
When $s=t$, standard truncations give equality.
\end{remark}

\section{Minimal self-extensions and reconstruction}
\label{sec:minimal-self-extensions}
\subsection{Minimal self-extensions}
\label{subsec:self-extension-rigidity}

We prove Theorem~C. In Set-up~\ref{setup:ambient}, suppose $g>0$
and let $0\le d\le g$. By Theorem~\ref{thm:dr-realization}, the
self-extension groups of an $\EGV_d$ sheaf on $A$ agree with its
Yoneda extension groups in $\EGV_d(A)$. We apply the classification by de Jong and Olsson
\cite[Theorem~1.1]{dJO22} of point objects in $D^b(A)$, that is,
complexes $K$ with $\End_{D^b(A)}(K)=\mathbb C$,
$\Ext_A^j(K,K)=0$ for $j<0$, and $\dim_{\mathbb C}\Ext_A^1(K,K)\le g$.

\begin{theorem}
\label{thm:minimal-self-extension-rigidity}
\label{ext:cor:linear-self-ext}
Let $F$ be an $\EGV_d$ sheaf with $\End_A(F)=\mathbb C$.
\begin{enumerate}[label=\textup{(\roman*)}]
\item We have
\[
 \dim_{\mathbb C}\Ext_A^1(F,F)\ge g.
\]
\item Equality holds if and only if
\begin{equation}\label{eq:linear-simple-EGV}
 F\simeq t_a^*i_*P_\beta
\end{equation}
for some $d$-dimensional abelian subvariety $i:B\hookrightarrow A$,
some point $a\in A$ and some $\beta\in\widehat B=\Pic^0(B)$.
\item If \eqref{eq:linear-simple-EGV} holds, then $F$ is simple in
$\EGV_d(A)$ and
\begin{equation}\label{eq:linear-self-ext-polynomial}
 \sum_{k\ge0}\dim_{\mathbb C}\Ext_A^k(F,F)t^k=(1+t)^g.
\end{equation}
\end{enumerate}
\end{theorem}

\begin{proof}
Suppose $\dim_{\mathbb C}\Ext_A^1(F,F)\le g$.
Together with $\End_A(F)=\mathbb C$ and the vanishing of
$\Ext_A^j(F,F)$ for $j<0$ (since $F$ is a sheaf), this
is precisely the hypothesis on self-extensions in the classification
of point objects. By \cite[Theorem~1.1]{dJO22},
$F$ is a shift of the direct image of a vector bundle on a
translate $B-a$ of an abelian subvariety $B$. The shift is zero
since $F$ is a non-zero sheaf. Since $F\in\EGV_d(A)$, we
have $\dim B=\dim\Supp F=d$ and
\[
 F\simeq t_a^*i_*E
\]
for the inclusion $i:B\hookrightarrow A$ and a non-zero vector
bundle $E$ on $B$.

Since $\dim\Supp i_*E=\dim\Supp F$ and
$V^j(A,i_*E)=V^j(A,F)$ for all $j$ by translation invariance,
$i_*E\in\EGV_d(A)$. By
Proposition~\ref{prop:subvariety-quotient-functoriality}\textup{(i)},
$E\in\EGV_d(B)$ and $\End_B(E)\simeq\End_A(F)=\mathbb C$.

Since $\dim B=d$, Theorem~A\textup{(iii)} gives
$\widehat E=\FM_B(E)\in\EGV_0(\widehat B)$ and
$\End_{\widehat B}(\widehat E)=\mathbb C$.
Decompose the finite length sheaf $\widehat E$ into summands
supported at distinct points. Since $\mathbb C$ has no non-trivial
idempotents, $\Supp\widehat E=\{\beta\}$ for some
$\beta\in\widehat B$. Every element of the maximal ideal
$\mathfrak m_\beta\subset\cO_{\widehat B,\beta}$ acts on
$\widehat E_\beta$ by a nilpotent scalar, that is, by zero. Hence
$\widehat E\simeq k(\beta)^{\oplus m}$ with
$\operatorname{Mat}_m(\mathbb C)\simeq\End_{\widehat B}(\widehat E)=\mathbb C$.
It follows that $m=1$. By Example~\ref{ex:subvariety-line-bundle} and
symmetric biduality, $E\simeq P_\beta$, proving
\eqref{eq:linear-simple-EGV}.

Conversely, suppose that \eqref{eq:linear-simple-EGV} holds.
By Example~\ref{ex:subvariety-line-bundle}, $i_*P_\beta$ is simple
in $\EGV_d(A)$. Since $t_a^*$ is an exact autoequivalence of
$\EGV_d(A)$, the sheaf $F$ is simple as well.

Since $\widehat i:\widehat A\to\widehat B$ is
surjective, choose $\alpha\in\widehat A$ with $\widehat i(\alpha)=\beta$.
The projection formula gives $i_*P_\beta\simeq i_*\cO_B\otimes P_\alpha$.
Since $t_a^*$ and $-\otimes P_\alpha$ are autoequivalences of
$D^b(A)$, we have $\Ext_A^k(F,F)\simeq\Ext_A^k(i_*\cO_B,i_*\cO_B)$.

Let $q:A\to A/B$ be the quotient map. Choose a regular system of
parameters $u_1,\ldots,u_{g-d}$ at $0\in A/B$, defined on an open
neighborhood $U$ of $0$ on which their common zero scheme is
$\{0\}$. Put $V=q^{-1}(U)$ and let $i_V:B\hookrightarrow V$
be the inclusion. Since $q$ is flat and $B=q^{-1}(0)$, the Koszul
complex on the $q^*u_j$ resolves $i_{V*}\cO_B$ on $V$.
Since $(q^*u_j)|_B=0$ for all $j$, applying
$\cHom_V(-,i_{V*}\cO_B)$ gives a complex with zero differentials.
By excision
\cite[Tag~\texttt{08DF}]{StacksProject} and derived global sections,
\[
 \begin{aligned}
 \Ext_A^k(i_*\cO_B,i_*\cO_B)
 &\simeq \Ext_V^k(i_{V*}\cO_B,i_{V*}\cO_B)\\
 &\simeq\bigoplus_{\substack{p+j=k\\0\le p\le d,\ 0\le j\le g-d}}
 H^p(B,\cO_B)\otimes_{\mathbb C}\bigwedge^j\mathbb C^{g-d}.
 \end{aligned}
\]
The last isomorphism uses the chosen parameters. Since
$h^p(B,\cO_B)=\binom dp$, the generating polynomial is
$(1+t)^d(1+t)^{g-d}=(1+t)^g$. This proves
\eqref{eq:linear-self-ext-polynomial} and completes \textup{(iii)}.

The coefficient of $t$ in \eqref{eq:linear-self-ext-polynomial}
gives $\dim_{\mathbb C}\Ext_A^1(F,F)=g$ for any sheaf of
the form \eqref{eq:linear-simple-EGV}. We have proved that
$\dim_{\mathbb C}\Ext_A^1(F,F)\le g$ implies
\eqref{eq:linear-simple-EGV}. The dimension is therefore at least $g$,
with equality precisely in \eqref{eq:linear-simple-EGV}. This
proves \textup{(i)} and \textup{(ii)}.
\end{proof}

\begin{corollary}\label{cor:self-ext-detects-subvarieties}
Let $0<d<g$.
\begin{enumerate}[label=\textup{(\roman*)}]
\item $\EGV_d(A)$ contains a simple object $F$
with $\dim_{\mathbb C}\Ext_A^1(F,F)=g$ if and only if $A$
contains an abelian subvariety of dimension $d$.
\item If $A$ is simple, every $F\in\EGV_d(A)$ with
$\End_A(F)=\mathbb C$ satisfies
\[
 \dim_{\mathbb C}\Ext_A^1(F,F)\ge g+1.
\]
\end{enumerate}
\end{corollary}

\begin{proof}
For a simple object $F\in\EGV_d(A)$, we have
$\End_A(F)=\mathbb C$ by Corollary~\ref{cor:extremal-Hom-vanishing}, and the
forward implication in \textup{(i)} follows from
Theorem~\ref{thm:minimal-self-extension-rigidity}. For the converse,
take $F=i_*\cO_B$ for the inclusion $i:B\hookrightarrow A$ of
such a subvariety. Example~\ref{ex:subvariety-line-bundle} gives
simplicity and Theorem~\ref{thm:minimal-self-extension-rigidity}
gives equality, proving \textup{(i)}.

If $A$ is simple, no such $B$ exists. If $\End_A(F)=\mathbb C$, then
Theorem~\ref{thm:minimal-self-extension-rigidity}\textup{(i)--(ii)}
gives $\dim_{\mathbb C}\Ext_A^1(F,F)>g$, which proves \textup{(ii)}.
\end{proof}

On an abelian surface, Serre duality and the Euler pairing express
the dimension of the space of first-order deformations of $F$ in terms of
$\End_A(F)$ and $[F]_d$, without the assumption of scalar endomorphisms.
This gives the following
numerical form of the bound (see also Mukai \cite{Muk84} on
deformations of sheaves on surfaces).

\begin{corollary}
\label{cor:surface-self-ext-numerical}
Let $A$ be an abelian surface and let $F$ be an $\EGV_d$ sheaf
on $A$.
\begin{enumerate}[label=\textup{(\roman*)}]
\item We have
\[
 \dim_{\mathbb C}\Ext_A^1(F,F)
 =2\dim_{\mathbb C}\End_A(F)+
 \begin{cases}
  \displaystyle\int_A\cl([F]_1)^2,&d=1,\\
  0,&d=0\text{ or }2.
 \end{cases}
\]
\item If $F\ne0$, then $\dim_{\mathbb C}\Ext_A^1(F,F)\ge2$,
with equality if and only if $F$ is of the form
\eqref{eq:linear-simple-EGV}.
\end{enumerate}
\end{corollary}

\begin{proof}
Since $\omega_A\simeq\cO_A$, Serre duality gives
\[
 \chi_A(F,F)
 =2\dim_{\mathbb C}\End_A(F)-\dim_{\mathbb C}\Ext_A^1(F,F).
\]
By Proposition~\ref{prop:EGV-Euler-orthogonality},
$\chi_A(F,F)=0$ for $d=0,2$ and
$\chi_A(F,F)=-\int_A\cl([F]_1)^2\le0$ for $d=1$.
Substitution gives \textup{(i)}.

If $F\ne0$, we obtain
\[
 \dim_{\mathbb C}\Ext_A^1(F,F)
 \ge 2\dim_{\mathbb C}\End_A(F)\ge2.
\]
In particular, $\dim_{\mathbb C}\Ext_A^1(F,F)=2$ implies
$\End_A(F)=\mathbb C$. By
Theorem~\ref{thm:minimal-self-extension-rigidity}\textup{(ii)},
$F$ then has the form \eqref{eq:linear-simple-EGV}. Conversely,
the formula in part~\textup{(iii)} of that theorem gives equality
for any sheaf of this form.
\end{proof}

\subsection{A Torelli theorem}
\label{subsec:egv-torelli}

To state Theorem~D in normalized form, put $(A',d')=(A,d)$ and
$T_{A,d}=\mathrm{id}$ if $2d\le g$. Otherwise put
$(A',d')=(\widehat A,g-d)$ and $T_{A,d}=\mathbb O_A$.
Then $T_{A,d}:\EGV_d(A)\xrightarrow{\sim}\EGV_{d'}(A')$ by
Theorem~A\textup{(iii)}. Define $B',e',T_{B,e}$ similarly. An equivalence
$\Psi:\EGV_d(A)\xrightarrow{\sim}\EGV_e(B)$ induces a \emph{normalized}
equivalence $\Psi'$ by the commutative square
\begin{equation}\label{eq:torelli-normalization}
\begin{tikzcd}
 \EGV_d(A) \arrow[r,"\Psi"] \arrow[d,"T_{A,d}"',"\simeq"]
   & \EGV_e(B) \arrow[d,"T_{B,e}","\simeq"']\\
 \EGV_{d'}(A') \arrow[r,"\Psi'"'] & \EGV_{e'}(B').
\end{tikzcd}
\end{equation}
Supports are reduced unless the scheme structure is indicated.

\begin{theorem}\label{thm:egv-torelli}
Let $A$ and $B$ be complex abelian varieties. Put $g=\dim A$ and let
$0<d<g$ and $0<e<\dim B$. Suppose there is a $\mathbb C$-linear exact equivalence
\[
 \Psi:\EGV_d(A)\xrightarrow{\sim}\EGV_e(B).
\]
\begin{enumerate}[label=\textup{(\roman*)}]
\item We have $\dim B=g$ and $e\in\{d,g-d\}$.
In particular, $2d=g$ if and only if $2e=g$.
\item Suppose $g\ge3$ and $d\in\{1,g-1\}$. Then $d'=e'=1$.
For the normalized equivalence
\[
 \Psi'=T_{B,e}\circ\Psi\circ T_{A,d}^{-1}:
 \EGV_1(A')\xrightarrow{\sim}\EGV_1(B')
\]
there is a unique isomorphism of varieties $f:A'\xrightarrow{\sim}B'$
such that
\begin{equation}\label{eq:torelli-support}
 f(\Supp F)=\Supp\Psi'(F)\qquad\text{for every }F\in\EGV_1(A').
\end{equation}
In particular, $B\simeq A$ if $e=d$ and $B\simeq\widehat A$
if $e=g-d$, as abelian varieties.
\end{enumerate}
\end{theorem}

The proof occupies the rest of this subsection. Part \textup{(i)} uses
only the degrees in which Ext groups are non-zero. For part \textup{(ii)}
we first show that the dimensions of first extension groups detect
inclusions of supports (Lemma~\ref{lem:torelli-inclusion}), tangent
spaces and line bundles on smooth curves
(Lemma~\ref{lem:torelli-tangent}), and the points of such a curve inside a
linear system (Lemma~\ref{lem:torelli-kernel}). We then construct $f$ on
closed points, prove that it is regular on sufficiently many curves, and
conclude by addition. By Theorem~\ref{thm:dr-realization}, we may compute
all extensions in $D^b(A)$. We work with closed points.

\subsubsection*{Extension degrees and dimensions}

\begin{lemma}\label{lem:torelli-finite}
Let $F,G\in\EGV_d(A)$. For all $q$ we have
\begin{equation}\label{eq:torelli-finite}
 \Ext_A^q(F,G)^\vee\simeq
 \mathbb H^{d-q}(A,F\otimes^{\mathbf L}G^\dagger).
\end{equation}
If $\Supp F\cap\Supp G$ is finite, then $\Ext_A^q(F,G)=0$ for $q<d$
and
\begin{equation}\label{eq:torelli-crossing}
 \dim_{\mathbb C}\Ext_A^d(F,G)=\length(F\otimes G^\dagger).
\end{equation}
\end{lemma}

\begin{proof}
Serre duality identifies $\Ext_A^q(F,G)^\vee$ with
$\Ext_A^{g-q}(G,F)$. Hence \eqref{eq:dr-cm-dual-identities} gives
\eqref{eq:torelli-finite}. If $\Supp F\cap\Supp G$ is finite, the sheaves
$\cH^i(F\otimes^{\mathbf L}G^\dagger)$ have finite support, so
\[
 \mathbb H^{d-q}(A,F\otimes^{\mathbf L}G^\dagger)
 =H^0\bigl(A,\cH^{d-q}(F\otimes^{\mathbf L}G^\dagger)\bigr).
\]
This vanishes for $q<d$ since $\cH^i(F\otimes^{\mathbf L}G^\dagger)=0$ for
$i>0$. For $q=d$ it has dimension $\length(F\otimes G^\dagger)$.
\end{proof}

\begin{proof}[Proof of Theorem~\ref{thm:egv-torelli}\textup{(i)}]
We show that for any $F\ne0$ in $\EGV_d(A)$,
\begin{equation}\label{eq:torelli-index}
 \max_{\substack{G\ \mathrm{simple}\\\Ext^\bullet(F,G)\ne0}}
     \min\{q\mid\Ext^q(F,G)\ne0\}=\min(d,g-d).
\end{equation}

\emph{Upper bound.}
Let $G\in\EGV_d(A)$ with $\Ext_A^\bullet(F,G)\ne0$ and let $q$ be
the least degree with $\Ext_A^q(F,G)\ne0$. A sheaf $Q$ filtered
by copies of $G$ has $\Ext_A^{q-1}(F,Q)=0$ by exactness along the
filtration, so any monomorphism $G\hookrightarrow G'$ with cokernel
filtered by copies of $G$ induces an injection
$\Ext_A^q(F,G)\hookrightarrow\Ext_A^q(F,G')$.
If $q>\min(d,g-d)$, Proposition~\ref{prop:dr-cojet-effacement}\textup{(ii)}
gives such a monomorphism for which this map is zero, contradicting
$\Ext_A^q(F,G)\ne0$. Hence $q\le\min(d,g-d)$.

\emph{Equality.}
We may assume $2d\le g$ by the ordinary Fourier equivalence, which
preserves Ext and simplicity.
Fix $x\in\Supp F$. By Lemma~\ref{lem:dr-marked-divisors}\textup{(ii)} and
translation, we can choose $D_1,\ldots,D_{g-d}\in\EGV_{g-1}(A)$ with
$x\in\Supp D_i$ for all $i$ such that $\Supp D_i$ misses a point
other than $x$ on each positive-dimensional component of
$\bigcap_{j<i}\Supp D_j$ and of $\Supp F\cap\bigcap_{j<i}\Supp D_j$.
Each of these components then drops in dimension.
The tensor product $\bigotimes_i D_i$ belongs to $\EGV_d(A)$ by
Lemma~\ref{lem:dr-proper-operations}\textup{(i)} and is non-zero at
$x$ by Nakayama. Taking stalks at $x$ in a composition series of
$\bigotimes_i D_i$ gives a simple factor $G$ with $x\in\Supp G$.
Since $\Supp G\subseteq\bigcap_i\Supp D_i$ and $g-d\ge d$, the
intersection $\Supp F\cap\Supp G$ is finite. By
Lemma~\ref{lem:torelli-finite}, $\Ext_A^q(F,G)=0$ for $q<d$, and
$\Ext_A^d(F,G)\ne0$ because $F_x\otimes G^\dagger_x\ne0$. The least
degree for this $G$ is therefore $d=\min(d,g-d)$, proving \eqref{eq:torelli-index}.

The equivalence $\Psi$ preserves Yoneda extensions and simple objects.
By Corollary~\ref{cor:dr-serre}, the Yoneda global dimensions of the two
categories are $\dim A$ and $\dim B$, so $\dim B=g$. By
\eqref{eq:torelli-index}, $\min(d,g-d)=\min(e,g-e)$, so $e\in\{d,g-d\}$, proving \textup{(i)}.
\end{proof}

\subsubsection*{Two auxiliary lemmas}

\begin{lemma}\label{lem:prescribed-curves}
Let $g\ge3$. Let $p_1,\ldots,p_N$ be distinct points of $A$, let
$\ell_i\subset T_{p_i}A$ be lines, and let $Z\subset A$ be a finite union
of curves. There are a very ample line bundle $L$ on $A$ and
$H_1,\ldots,H_{g-1}\in|L|$ such that $C=H_1\cap\cdots\cap H_{g-1}$ is a
smooth integral curve with
\[
 p_i\in C,\qquad T_{p_i}C=\ell_i\quad(1\le i\le N),\qquad
 C\cap Z\subseteq\{p_1,\ldots,p_N\}.
\]
\end{lemma}

\begin{proof}
Take $L$ sufficiently ample and consider the sections vanishing on the
length-two subschemes defined by the $\ell_i$. All first jets at the $p_i$
can be prescribed before imposing vanishing, so at each $p_i$ the
differentials of $g-1$ general members span the annihilator of
$\ell_i$. Away from the $p_i$ the system defines an immersion, so Bertini
applies successively
\cite[Tags~\texttt{0B5U}, \texttt{0FD4}]{StacksProject}. Thus $C$ is
smooth with the prescribed tangent lines. It is connected by
Lemma~\ref{lem:dr-marked-divisors}\textup{(i)} applied to $A$ in place of
$\widehat A$, hence integral.

A further point $y$ imposes one condition on each $H_j$, hence
$g-1$ independent conditions. Varying $y$ in $Z\setminus\{p_1,\ldots,p_N\}$
adds only one parameter. Since $g-1\ge2$, a general choice of the $H_j$
satisfies $C\cap Z\subseteq\{p_1,\ldots,p_N\}$.
\end{proof}

\begin{lemma}\label{lem:bijective-normal}
Let $\pi:X\to Y$ be a morphism of complex projective integral varieties
which is bijective on closed points. If $Y$ is normal, then $\pi$ is an
isomorphism.
\end{lemma}

\begin{proof}
The morphism $\pi$ is surjective by properness. The diagonal
$X\to X\times_Y X$ is surjective since its closed image contains all
closed points. Thus $\pi$ is radicial with finite fibers, and
$\pi^*\mathbb C(Y)=\mathbb C(X)$ in characteristic zero.
Hence $\pi$ is finite and birational, so an isomorphism since $Y$ is normal
\cite[Tags~\texttt{01S4}, \texttt{02OG}, \texttt{0AB1}]{StacksProject}.
\end{proof}

\subsubsection*{What first extensions detect}

For $F,T\in\EGV_1(A)$ put $h(F,T)=\dim_{\mathbb C}\Ext_A^1(F,T)$. By
\eqref{eq:torelli-crossing}, $h(F,T)=\length(F\otimes T^\dagger)$ if
$\Supp F\cap\Supp T$ is finite. In that case $h(F,T)>0$ if and only if
$\Supp F\cap\Supp T\ne\varnothing$.

\begin{lemma}\label{lem:torelli-inclusion}
Let $g\ge3$ and $F,G\in\EGV_1(A)$. Then $\Supp F\subseteq\Supp G$ if and
only if the set
\begin{equation}\label{eq:torelli-inclusion}
 \{h(F,T)\mid T\in\EGV_1(A)\text{ simple},\ h(G,T)=0\}
\end{equation}
is bounded.
\end{lemma}

\begin{proof}
For any $F,T$, the local-to-global spectral sequence gives
\begin{equation}\label{eq:torelli-local-global}
 0\to H^1(A,\cHom_A(F,T))\to\Ext^1_A(F,T)
 \to H^0(A,\cExt_A^1(F,T))\to0
\end{equation}
since $\cHom_A(F,T)$ has at most one-dimensional support and hence
zero $H^2$ \cite[Tag~\texttt{0BQP}]{StacksProject}.

Suppose $\Supp F\subseteq\Supp G$. We need only consider simple $T$
with $\Supp T\cap\Supp G\ne\varnothing$, since otherwise $h(F,T)=0$.
Then $h(G,T)=0$ forces $\Supp G$ and $\Supp T$ to share a component
$Z$ by \eqref{eq:torelli-crossing}. At the generic point $\eta$ of $Z$, both
$G_\eta$ and $T_\eta$ have finite length, so there are maps
$G_\eta\twoheadrightarrow k(\eta)\hookrightarrow T_\eta$, and
$\mathcal K=\cHom_A(G,T)$ has one-dimensional support. The sequence
\eqref{eq:torelli-local-global} for $(G,T)$
gives $H^1(A,\mathcal K)=0$, so $\mathcal K$ is GV by semicontinuity.
By \eqref{eq:hat-support-rank}, $\Hom_A(G,T\otimes P_\alpha)\ne0$
for some $\alpha$. As twisting preserves simplicity, $T\otimes P_\alpha$
is a quotient of $G$. Since $G$ has finite length as an object of
$\EGV_1(A)$, it has only finitely many simple quotients $Q_i$ up to
isomorphism, so
$T\simeq Q_i\otimes P_{-\alpha}$ for some $i$. For fixed $i$, the
outer terms $H^1(A,\cHom_A(F,Q_i)\otimes P_{-\alpha})$ and
$H^0(A,\cExt_A^1(F,Q_i)\otimes P_{-\alpha})$ of
\eqref{eq:torelli-local-global} have bounded dimensions
by semicontinuity over the quasi-compact $\widehat A$
\cite[Tag~\texttt{0BDN}]{StacksProject}. Hence $h(F,T)$ is bounded.

If $\Supp F\not\subseteq\Supp G$, let $N\ge1$ and choose distinct points
$p_1,\ldots,p_N$ of $\Supp F\setminus\Supp G$. By
Lemma~\ref{lem:prescribed-curves} there is a smooth integral curve
$i:C\hookrightarrow A$ with
$C\cap(\Supp F\cup\Supp G)=\{p_1,\ldots,p_N\}$. For an acyclic line bundle
$M$ on $C$, $T=i_*M$ is simple by Corollary~\ref{cor:reduced-curves}.
Then $h(G,T)=0$ since the supports are disjoint, and
$h(F,T)\ge N$ since $F\otimes T^\dagger$
is non-zero at each $p_i$. As $N$ is arbitrary, the set in
\eqref{eq:torelli-inclusion} is unbounded.
\end{proof}

We next recognize tangent directions. For $0\ne F\in\EGV_1(A)$ and
$x\in\Supp F$, let
\[
 V_x(F)=
 \begin{cases}
  T_x\Supp_{\mathrm{sch}}F,&\text{if the $\cO_{A,x}$-module $F_x$ is cyclic},\\
  T_xA,&\text{otherwise}.
 \end{cases}
\]
These subspaces of $T_xA$ are non-zero by purity. For reduced curves $U,V$
of pure dimension one in $A$ sharing no component, write $U\perp V$ if
$h(F,T)=1$ for \emph{some} $F,T\in\EGV_1(A)$ with $\Supp F=U$ and
$\Supp T=V$.

\begin{lemma}\label{lem:torelli-tangent}
Let $g\ge3$.
\begin{enumerate}[label=\textup{(\roman*)}]
\item If $F,T\in\EGV_1(A)$ satisfy $\Supp F\cap\Supp T=\{x\}$, then
\begin{equation}\label{eq:torelli-cyclic}
 h(F,T)=1\quad\Longleftrightarrow\quad
 V_x(F)\cap V_x(T^\dagger)=0 .
\end{equation}
\item Let $U,V$ be reduced curves of pure dimension one in $A$ sharing no
component. Then $U\perp V$ if and only if $U\cap V=\{x\}$ for some $x$ and
$T_xU\cap T_xV=0$.
\item Let $F,G\in\EGV_1(A)$ and $x\in\Supp F\cap\Supp G$. Then
$V_x(G)\subseteq V_x(F)$ if and only if
\[
 h(F,T)=1\ \Longrightarrow\ h(G,T)=1
\]
for all $T\in\EGV_1(A)$ with $\Supp T\cap(\Supp F\cup\Supp G)=\{x\}$.
\item Fix $x\in A$, and let $F$ run through the objects of $\EGV_1(A)$ with
$x\in\Supp F$. The minimal subspaces among the $V_x(F)$ are the
lines in $T_xA$, and the largest is $T_xA$.
\item Let $F\in\EGV_1(A)$ be such that $C=\Supp F$ is integral. Then
$V_x(F)$ is a line for every $x\in C$ if and only if $C$ is smooth and
$F$ is a line bundle on $C$.
\end{enumerate}
\end{lemma}

\begin{proof}
For \textup{(i)}, put $(R,\mathfrak m,k)=(\cO_{A,x},\mathfrak m_x,k(x))$.
The fiber of $F_x\otimes_R T^\dagger_x$ is
$(F_x/\mathfrak m F_x)\otimes_k(T^\dagger_x/\mathfrak m T^\dagger_x)$.
Its dimension is the product of the dimensions of the two factors.
Since $h(F,T)=\length(F_x\otimes_R T^\dagger_x)$, the condition $h(F,T)=1$
forces $F_x$ and $T^\dagger_x$ to be cyclic by Nakayama. The condition
$V_x(F)\cap V_x(T^\dagger)=0$ also forces both modules to be cyclic, since
$V_x(F)$ and $V_x(T^\dagger)$
are non-zero and neither can then equal $T_xA$.
For $F_x\simeq R/I$ and $T^\dagger_x\simeq R/J$, the
tensor product $F_x\otimes_R T^\dagger_x\simeq R/(I+J)$ has length one
exactly when $I+J=\mathfrak m$.
By Nakayama applied to $\mathfrak m/(I+J)$, this is equivalent to
$I+J+\mathfrak m^2=\mathfrak m$, that is, to
$V_x(F)\cap V_x(T^\dagger)=(\mathfrak m/(I+J+\mathfrak m^2))^\vee=0$.

For \textup{(ii)}, suppose first that $h(F,T)=1$ with $\Supp F=U$ and
$\Supp T=V$. Each point of $U\cap V$
contributes positive length, so $U\cap V=\{x\}$. Passing to reduced
supports gives $T_xU\subseteq V_x(F)$ and $T_xV\subseteq V_x(T^\dagger)$,
so $T_xU\cap T_xV=0$ by \textup{(i)}.
Conversely, let $i_U:U\hookrightarrow A$ and $i_V:V\hookrightarrow A$ be
the inclusions and choose acyclic line bundles $L_U$ and $L_V$ by
Corollary~\ref{cor:reduced-curves}. Put $F=(i_U)_*L_U$ and let $T$ be the
CM dual of $(i_V)_*L_V$, so that $T^\dagger\simeq(i_V)_*L_V$ by CM biduality.
Then $V_x(F)=T_xU$ and $V_x(T^\dagger)=T_xV$, so $h(F,T)=1$ by \textup{(i)}.

For \textup{(iii)}, if $V_x(G)\subseteq V_x(F)$, then
$V_x(F)\cap V_x(T^\dagger)=0$ implies
$V_x(G)\cap V_x(T^\dagger)=0$, and \textup{(i)} gives the implication.
Conversely, suppose that $V_x(G)\not\subseteq V_x(F)$ and choose
$v\in V_x(G)\setminus V_x(F)$. By
Lemma~\ref{lem:prescribed-curves}, there is a smooth integral curve
$i:C\hookrightarrow A$ with $T_xC=\mathbb C v$ and
$C\cap(\Supp F\cup\Supp G)=\{x\}$. Choose $T$ with $T^\dagger\simeq i_*M$
for an acyclic line bundle $M$ on $C$. Then $V_x(T^\dagger)=\mathbb C v$, so
$h(F,T)=1$ but $h(G,T)\ne1$ by \textup{(i)}.

For \textup{(iv)}, every line $\ell\subset T_xA$ equals $V_x(i_*M)$ for a
smooth curve $i:C\hookrightarrow A$ with $T_xC=\ell$ and an acyclic line
bundle $M$ on $C$. As all $V_x(F)$ are non-zero, the lines are the minimal
ones. The largest is $V_x(F\oplus F)=T_xA$.

For \textup{(v)}, suppose that all $V_x(F)$ are
lines. Then each $F_x$ is cyclic, so $F_x\simeq R/\Ann F_x$.
The ring $R/\Ann F_x$ has dimension and embedding dimension one,
hence is regular. Thus $\Supp_{\mathrm{sch}}F=C$ is smooth and reduced
and $F$ is locally free of rank one on $C$. The converse is immediate.
\end{proof}

\begin{lemma}\label{lem:torelli-kernel}
Let $g\ge3$, let $C\subset A$ be a smooth integral curve, and let
$F\in\EGV_1(A)$ be a line bundle on $C$. For $x\in C$ let
$K_x(F)\subseteq\Ext_A^1(F,F)$ be the set of classes of extensions
$0\to F\to E\to F\to0$ with $V_x(E)=T_xA$. There is a natural surjection
$e_F:\Ext_A^1(F,F)\twoheadrightarrow H^0(C,N_{C/A})$ such that
\begin{equation}\label{eq:torelli-kernel}
 K_x(F)=\ker\bigl(\Ext_A^1(F,F)\xrightarrow{\ e_F\ } H^0(C,N_{C/A})
                    \longrightarrow N_{C/A}|_x\bigr).
\end{equation}
\end{lemma}

\begin{proof}
Put $(R,\mathfrak m,k)=(\cO_{A,x},\mathfrak m_x,k(x))$. Trivialize $F$
locally and let $I\subset R$ be the ideal
of $C$. Applying $\Hom_R(-,R/I)$ to $0\to I\to R\to R/I\to0$
identifies $\Ext^1_R(R/I,R/I)$ with $\Hom_{R/I}(I/I^2,R/I)$.
On overlaps the transition factors of $F$ in the two arguments cancel, giving
$\cExt_A^1(F,F)=N_{C/A}$ on $C$. Let $e_F$ be the surjection in
\eqref{eq:torelli-local-global} for $T=F$.

Let $\xi$ be the class of $0\to F\to E\to F\to0$.
A representative $u:I\to R/I$ of its local class gives
$E_x=(R\oplus R/I)/\{(i,-u(i)):i\in I\}$ by pushout, and
$e_F(\xi)(x)=u\bmod\mathfrak m$ is, up to sign, the boundary
$\partial_\xi$ in
\[
 \Tor_1^R(R/I,k)=I/\mathfrak m I
   \xrightarrow{\partial_\xi} k\longrightarrow E_x/\mathfrak m E_x
   \longrightarrow k\longrightarrow0 .
\]
Hence $\dim_k(E_x/\mathfrak m E_x)=2-\operatorname{rank}\partial_\xi$.
If $e_F(\xi)(x)=0$, then $E_x$ needs two generators and $V_x(E)=T_xA$.
If $e_F(\xi)(x)\ne0$, a lift of $1\in R/I$ generates $E_x$
by Nakayama, so $E_x\simeq R/\Ann E_x$. The quotient
$R/\Ann E_x\twoheadrightarrow R/I$ has cyclic kernel $I/\Ann E_x\simeq R/I$.
A generator of $I/\Ann E_x$ and a lift of a uniformizer of $R/I$
generate the maximal ideal of $R/\Ann E_x$, so
$\dim V_x(E)\le2<g$ and $V_x(E)\ne T_xA$. This proves
\eqref{eq:torelli-kernel}.
\end{proof}

\subsubsection*{Construction of the isomorphism}

\begin{proof}[Proof of Theorem~\ref{thm:egv-torelli}\textup{(ii)}]
By \textup{(i)}, $e\in\{1,g-1\}$, so $d'=e'=1$ since $g\ge3$. We first
construct $f$. To simplify notation, until the last step we write $A,B,\Psi$
for $A',B',\Psi'$. Then $\Psi:\EGV_1(A)\xrightarrow{\sim}\EGV_1(B)$ is a
$\mathbb C$-linear exact equivalence. It preserves simple objects and the
numbers $h(F,T)$.

\emph{Step 1. Curves.}
By Lemma~\ref{lem:torelli-inclusion}, $\Supp F\subseteq\Supp G$ if and
only if $\Supp\Psi(F)\subseteq\Supp\Psi(G)$. By
Corollary~\ref{cor:reduced-curves}, the supports of non-zero objects are
precisely the reduced curves of pure dimension one, and
\[
 \psi(\Supp F)=\Supp\Psi(F)
\]
defines a bijection $\psi$, compatible with inclusions, from the reduced
curves of pure dimension one in $A$ to those in $B$. The integral curves
are the minimal elements, and unions are least upper bounds. Hence $\psi$
preserves integral curves and finite unions. Since $\Psi$ preserves $h$,
$\psi$ also preserves the relation $\perp$ and, by
\eqref{eq:torelli-crossing}, the relation $C_1\cap C_2\ne\varnothing$
between distinct integral curves.

\emph{Step 2. Points.}
Let $C_1\perp C_2$ be integral curves, with $C_1\cap C_2=\{x\}$. Let
$\mathcal R(C_1,C_2)$ be the set of integral curves $Z$ with
\[
 Z\cap C_1\ne\varnothing,\qquad Z\cap C_2\ne\varnothing,\qquad
 Z\perp(C_1\cup C_2),
\]
and let $\mathcal S(C_1,C_2)$ be the set of integral curves which meet
every $Z\in\mathcal R(C_1,C_2)$. We claim that if
$\mathcal R(C_1,C_2)\ne\varnothing$, then
\begin{equation}\label{eq:torelli-pencil}
 \mathcal S(C_1,C_2)=\{Z_0\text{ integral curve}\mid x\in Z_0\}.
\end{equation}
For $Z\in\mathcal R(C_1,C_2)$, Lemma~\ref{lem:torelli-tangent}\textup{(ii)}
shows that $Z\cap(C_1\cup C_2)$ is a single point. Since $Z$ meets both
$C_1$ and $C_2$, this point is $x$. Thus every integral
curve through $x$ belongs to $\mathcal S(C_1,C_2)$. Moreover, $T_xZ\ne0$ and
$T_xZ\cap T_x(C_1\cup C_2)=0$, so $T_x(C_1\cup C_2)\ne T_xA$. Now let $Z_0$
be an integral curve with $x\notin Z_0$. By
Lemma~\ref{lem:prescribed-curves}, there is a smooth integral curve $Z$ with
$T_xZ\not\subseteq T_x(C_1\cup C_2)$ and
$Z\cap(Z_0\cup C_1\cup C_2)=\{x\}$. Then $Z\in\mathcal R(C_1,C_2)$ and
$Z\cap Z_0=\varnothing$, so $Z_0\notin\mathcal S(C_1,C_2)$. This proves
\eqref{eq:torelli-pencil}.

Every $x\in A$ occurs. Indeed, choose smooth integral $C_1,C_2$ with
$C_1\cap C_2=\{x\}$ and $T_xC_1\ne T_xC_2$. Then
$\cI_{C_1,x}+\cI_{C_2,x}=\mathfrak m_x$, so $C_1\cup C_2$
has local ring $\cO_{C_1,x}\times_{k(x)}\cO_{C_2,x}$ and tangent plane
$T_xC_1+T_xC_2$ at $x$. Since $g\ge3$, Lemma~\ref{lem:prescribed-curves} gives
a smooth curve $Z$ through $x$ with tangent line outside this plane and
$Z\cap(C_1\cup C_2)=\{x\}$, so $\mathcal R(C_1,C_2)\ne\varnothing$.
For $x\ne y$, the same lemma gives an
integral curve containing $x$ but not $y$, so a point is determined by
the set of integral curves through it.

The definitions of $\mathcal R$ and $\mathcal S$ involve only relations
preserved by $\psi$, so $\psi$ carries $\mathcal S(C_1,C_2)$ to
$\mathcal S(\psi(C_1),\psi(C_2))$. By \eqref{eq:torelli-pencil}, there
is a bijection $f:A(\mathbb C)\to B(\mathbb C)$ such that
$x\in C$ if and only if $f(x)\in\psi(C)$ for every integral curve $C$.
Since each support is a finite union of integral curves, we obtain
$f(\Supp F)=\Supp\Psi(F)$ for all $F$. Moreover, any bijection with
this property sends the point $x$ of $C_1\cap C_2=\{x\}$ to the point of
$\psi(C_1)\cap\psi(C_2)$, so $f$ is unique.

\emph{Step 3. Tangent spaces and line bundles.}
By Lemma~\ref{lem:torelli-tangent}\textup{(iii)}, whose criterion uses only
$h$ and supports,
\[
 V_x(G)\subseteq V_x(F)\quad\Longleftrightarrow\quad
 V_{f(x)}(\Psi G)\subseteq V_{f(x)}(\Psi F).
\]
We do not need to know that $\Psi$ commutes with CM duality. By
Lemma~\ref{lem:torelli-tangent}\textup{(iv)}, $\Psi$ preserves the
conditions that $V_x(F)$ is a line and that $V_x(F)=T_xA$. By part
\textup{(v)} of that lemma, if $F$
is a line bundle on a smooth integral curve $C$, then $\Psi(F)$ is a line
bundle on the smooth integral curve $C'=\psi(C)$. Since $\Psi$ carries an
extension of $F$ by $F$ with middle term $E$ to one with middle term
$\Psi(E)$, we get a commutative diagram with exact rows
\begin{equation}\label{eq:torelli-kernel-diagram}
\begin{tikzcd}
 0 \arrow[r] & K_x(F) \arrow[r] \arrow[d,"\simeq"']
   & \Ext_A^1(F,F) \arrow[r] \arrow[d,"\Psi_*","\simeq"'] & N_{C/A}|_x\\
 0 \arrow[r] & K_{f(x)}(\Psi F) \arrow[r]
   & \Ext_B^1(\Psi F,\Psi F) \arrow[r] & N_{C'/B}|_{f(x)}.
\end{tikzcd}
\end{equation}
The rows are those of Lemma~\ref{lem:torelli-kernel}.

\emph{Step 4. Regularity on curves.}
Let $C=H_1\cap\cdots\cap H_{g-1}$ be a smooth integral curve with
$H_j\in|L|$ for a very ample $L$, and let $F$ be an acyclic line bundle on
$C$. We have $N_{C/A}\simeq(L|_C)^{\oplus(g-1)}$. Choose a subspace
$W\subseteq\Ext_A^1(F,F)$ which $e_F$ maps isomorphically onto one summand
$H^0(C,L|_C)$ of $H^0(C,N_{C/A})$. By \eqref{eq:torelli-kernel},
$K_x(F)\cap W$ corresponds to the sections of $L|_C$ vanishing at $x$. Thus
$x\mapsto K_x(F)\cap W$ is the embedding $\iota$ of $C$ by $|L|_C|$ in
the space $\mathbb P(W^\vee)$ of hyperplanes in $W$.

On the smooth curve $C'=\psi(C)$, the $\mathbb C$-linear map
$e_{\Psi F}\circ\Psi_*|_W$ followed
by evaluation gives a bundle map $\theta:W\otimes\cO_{C'}\to N_{C'/B}$.
By \eqref{eq:torelli-kernel-diagram},
$\ker(\theta|_{f(x)})=K_x(F)\cap W$, which is a hyperplane. Thus $\theta$
has rank one at every closed point. Since $C'$ is reduced, the $2\times2$
minors of $\theta$ vanish and $\operatorname{im}\theta$ is a line bundle.
The quotient $W\otimes\cO_{C'}\twoheadrightarrow\operatorname{im}\theta$
defines a morphism $\gamma:C'\to\mathbb P(W^\vee)$ with
$\gamma(f(x))=K_x(F)\cap W=\iota(x)$. Since $C'$ is reduced and
$\gamma(C')\subseteq\iota(C)$, we obtain a commutative triangle
\begin{equation}\label{eq:torelli-regularity-diagram}
\begin{tikzcd}[column sep=large,row sep=small]
 C' \arrow[r,"\bar\gamma"] \arrow[dr,"\gamma"'] & C \arrow[d,hook,"\iota"]\\
 & \mathbb P(W^\vee)
\end{tikzcd}
\qquad \bar\gamma(f(x))=x .
\end{equation}
By Lemma~\ref{lem:bijective-normal}, $\bar\gamma$ is an isomorphism.
Its inverse is $f|_C$ on closed points, so $f$ is regular on $C$. For
$a\in A$, the translate $a+C$ is the intersection of the divisors
$a+H_j\in|t_{-a}^*L|$, so $f$ is regular on $a+C$ as well.

\emph{Step 5. Passage to the abelian variety.}
By Lemma~\ref{lem:prescribed-curves}, choose such a $C$ through $0$ and
through points $p_1,\ldots,p_g$ at which the tangent lines $T_{p_i}C$,
translated to $0$, span $T_0A$.
Addition $\sigma:C^g\to A$ is dominant since $d\sigma$ at $(p_1,\ldots,p_g)$
has full rank, and surjective by properness.

There are only countably many pointed morphisms $(C,0)\to(B,0)$.
Indeed, finite generation gives only countably many homomorphisms
$H_1(C,\mathbb Z)\to H_1(B,\mathbb Z)$. If two pointed morphisms
$\lambda,\lambda'$ induce the same homomorphism, then
$\lambda-\lambda'$ lifts holomorphically
to $\mathbb C^g$ since $\pi_1(B)$ is abelian.
The lift is constant by compactness and $(\lambda-\lambda')(0)=0$, so
$\lambda=\lambda'$.

For $a\in A$, regularity on $a+C$ gives a pointed morphism
\[
 \varphi_a:C\longrightarrow B,\qquad c\longmapsto f(a+c)-f(a).
\]
Fix $c\in C$. By the preceding paragraph, $a\mapsto\varphi_a(c)$ has
countable image. For $b\in A$, both terms in $f(a+c)-f(a)$ are regular in
$a\in b+C$, since $f$ is regular on $b+c+C$ and on $b+C$. The map
$a\mapsto\varphi_a(c)$ is therefore constant on $b+C$, since otherwise its
image would be uncountable.
Since $\sigma$ is surjective, moving successively by elements
of $C$ gives $\varphi_a(c)=\varphi_0(c)=f(c)-f(0)$ for all $a\in A$.
Writing any point as $c_1+\cdots+c_g$ with $c_i\in C$ and adding
the increments gives additivity of $f-f(0)$. The graph
$\Gamma\subseteq A\times B$ of $f-f(0)$ is the image of $C^g$ under
$(c_i)\mapsto(\sum_i c_i,\sum_i\varphi_0(c_i))$, hence closed and
irreducible. Both projections $\Gamma_{\mathrm{red}}\to A$ and
$\Gamma_{\mathrm{red}}\to B$ are bijective on closed points, hence
isomorphisms by Lemma~\ref{lem:bijective-normal}. Thus $f$ is an
isomorphism of varieties and $f-f(0)$ is an isomorphism of abelian
varieties.

\emph{Step 6. Undoing the normalization.}
Returning to the original notation, we have an isomorphism of varieties
$f:A'\xrightarrow{\sim}B'$ satisfying \eqref{eq:torelli-support}, unique by
Step~2, and $A'\simeq B'$ as abelian varieties. If $e=d$, then
$(A',B')$ is $(A,B)$ or $(\widehat A,\widehat B)$, and $B\simeq A$, by
duality in the second case. If $e=g-d$, then $(A',B')$ is
$(A,\widehat B)$ or $(\widehat A,B)$, and $B\simeq\widehat A$, by duality in
the first case.
\end{proof}

\Needspace{12\baselineskip}
\section{Open questions}
\label{sec:open-questions}

\subsection{The Planck-cell question}
\label{sec:planck-cell}

Let $C$ be a smooth projective curve of genus $g\ge2$. Let
$W_r(C)\subset J(C)$ be the image of $C^{(r)}$ under the Abel map.
For $0<d<g$, the sheaf $F_d$ of Example~\ref{ex:Wd-simple-EGV}
satisfies $\rk_{W_d(C)}(F_d)=1$. Put
$\theta_C=c_1(\cO_{J(C)}(\Theta_C))$, where $\Theta_C$ is a theta
divisor defining the canonical principal polarization. By Poincar\'e's formula
\cite[Ch.~I, \S5]{ACGH85}, \cite[\S11.2]{BL04},
$\cl[W_d(C)]=\theta_C^{g-d}/(g-d)!$, so
\eqref{eq:extremal-Hilbert-monomial} gives
\[
 \chi(J(C),F_d\otimes\cO_{J(C)}(\Theta_C))
 =\int_{W_d(C)}\frac{\theta_C^d}{d!}=\binom gd.
\]
We ask whether $\chi(A,F\otimes L)\ge\binom gd$ under the
hypotheses of Question~\ref{ques:planck-cell}, and whether equality
characterizes the loci $W_d(C)$ and $W_{g-d}(C)$ up to translation
and inversion. In the uncertainty-principle analogy, we think of
a sheaf attaining equality as a \emph{Planck cell}.

\Needspace{6\baselineskip}
An integral subvariety $Y\subseteq A$ of dimension $r$ is
\emph{geometrically non-degenerate} (cf.~\cite{Ran81,Deb95}) if, for all
$\omega_1,\ldots,\omega_r\in H^0(A,\Omega_A^1)$,
\[
 (\omega_1\wedge\cdots\wedge\omega_r)|_{Y_{\mathrm{reg}}}=0
 \quad\Longrightarrow\quad
 \omega_1\wedge\cdots\wedge\omega_r=0.
\]

For a principally polarized abelian variety $(A,\Theta)$ of dimension $g$
and an $\EGV_d$ sheaf $F$ on $A$, put
\[
 \nu_\Theta(F)=\frac{\chi(A,F\otimes\cO_A(\Theta))}{\binom gd}.
\]

\begin{question}\label{ques:planck-cell}
Let $(A,\Theta)$ be an indecomposable principally polarized complex
abelian variety of dimension $g$, and put $L=\cO_A(\Theta)$.
Let $0<d<g$ and let $F$ be a non-zero $\EGV_d$ sheaf on $A$.
Let $\phi_L:A\xrightarrow{\sim}\widehat A$ be the principal
polarization as in Set-up~\ref{setup:polarization}. Put
\[
 X=\Supp_{\mathrm{sch}}(F),\qquad
 Z=\phi_L^{-1}\bigl(\Supp_{\mathrm{sch}}(\widehat{F})\bigr).
\]
Suppose that $X$ and $Z$ are integral and geometrically
non-degenerate and that $\rk_X(F)=\rk_Z(\phi_L^*\widehat{F})=1$.
\begin{enumerate}[label=\textup{(\roman*)}]
\item Is it true that $\nu_\Theta(F)\ge1$?
\item Does $\nu_\Theta(F)=1$ hold if and only if there exist a smooth projective
curve $C$ of genus $g$ and an isomorphism of principally polarized
abelian varieties $f:(A,\Theta)\xrightarrow{\sim}(J(C),\Theta_C)$
such that
\[
 f(X)=x+\varepsilon W_d(C),\qquad
 f(Z)=z+\delta W_{g-d}(C)
\]
for some $x,z\in J(C)$ and independent signs
$\varepsilon,\delta\in\{1,-1\}$?
\end{enumerate}
\end{question}

Put $\theta=c_1(L)$ and $\theta_j=\theta^j/j!$. Since
$\chi(A,L)=1$, $[F]_d=[X]$ and
$[\phi_L^*\widehat{F}]_{g-d}=[Z]$,
\eqref{eq:Hilbert-Fourier-coefficients} with $j=d$ and
\eqref{eq:extremal-Hilbert-monomial} give
\begin{equation}\label{eq:planck-degrees}
 \chi(A,F\otimes L)=\int_X\theta_d=\int_Z\theta_{g-d}.
\end{equation}
In particular, the question is symmetric in $X$ and $Z$.

By Corollary~\ref{cor:fourier-effective} and
\eqref{eq:polarized-Fourier-powers}, we have
\[
 \cl[X]=\theta_{g-d}\quad\Longleftrightarrow\quad \cl[Z]=\theta_d.
\]
Either condition gives $\nu_\Theta(F)=1$ by
\eqref{eq:planck-degrees}. Since translation and inversion preserve
the cohomology class of $W_d(C)$, Poincar\'e's formula gives
equality for the Jacobian loci in
Question~\ref{ques:planck-cell}\textup{(ii)}. For the converse, one could first try to prove
\[
 \int_X\theta_d=\binom gd\quad\Longrightarrow\quad\cl[X]=\theta_{g-d}.
\]
For subvarieties of minimal cohomology class $\theta_{g-d}$, see
\cite{Ran81,Deb95} and \cite[\S11.8]{BL04}.

\Needspace{8\baselineskip}
\subsection{Ranks on a theta divisor}
\label{subsec:theta-existence}

For $d=g-1$, Example~\ref{ex:Wd-simple-EGV} gives a sheaf of
rank one on a theta divisor of $J(C)$. We ask which ranks occur
on the theta divisor of a very general principally polarized
abelian variety.

In Set-up~\ref{setup:smooth-theta}, let $i:\Theta\hookrightarrow A$
be the inclusion. Set
\[
 \mathcal R_\Theta
 =\{\rk_\Theta E\mid E\in\Coh(\Theta),\ \rk_\Theta E>0,
                         \ i_*E\in\EGV_{g-1}(A)\}.
\]
For any $r\in\mathcal R_\Theta$, choose a sheaf $E$ of rank $r$
as in the definition and let $F=i_*E$. Then
$[F]_{g-1}=r[\Theta]$. By Corollary~\ref{cor:fourier-effective}
and \eqref{eq:polarized-Fourier-powers}, the effective one-cycle
of $\phi_L^*\widehat{F}$ has class
\[
 \cl\bigl([\phi_L^*\widehat{F}]_1\bigr)
 =r\frac{\theta^{g-1}}{(g-1)!}
 \quad\text{in }H^{2g-2}(A,\mathbb Z),
\]
since the integral cohomology of $A$ is torsion-free.

For fixed $n\in\mathbb Z$, the principally polarized abelian varieties
of dimension $g$ on which $n\,\theta^{g-1}/(g-1)!$ is the class of an
algebraic one-cycle form a countable union of closed subsets of the
moduli space, since the relative Hilbert schemes have countably many
components, each proper over the base. The moduli space is irreducible,
so the set of such $n$ is the same for all very general $(A,\Theta)$.
For such $(A,\Theta)$, define $N_g>0$ by
\[
 N_g\mathbb Z=
 \left\{n\in\mathbb Z\,\middle|\,
 n\frac{\theta^{g-1}}{(g-1)!}\in\cl\bigl(Z_1(A)\bigr)\right\}.
\]
Here $Z_1(A)$ consists of algebraic one-cycles with integer
coefficients of either sign, and $\cl$ takes values in integral
cohomology. Since $\theta^{g-1}$ is an intersection of divisor
classes, $N_g\mid(g-1)!$. By Engel and Schreieder
\cite[Corollary~1.2]{ES26}, $p\mid N_g$ for any prime $p\le g/2$.
The cycle $[\phi_L^*\widehat{F}]_1$ above gives
$N_g\mid r$ for any $r\in\mathcal R_\Theta$.

\Needspace{11\baselineskip}
For very general $(A,\Theta)$ the divisor $\Theta$ is smooth. By
Theorem~\ref{thm:theta-rank-singularities}, every
$0\ne E\in\Coh(\Theta)$ with $i_*E\in\EGV_{g-1}(A)$ is then a vector
bundle, and every prime $p\le g/2$ divides $\rk_\Theta E$.

\begin{question}\label{que:theta-EGV-existence}
Let $(A,\Theta)$ be a very general complex principally polarized abelian
variety of dimension $g$.
\begin{enumerate}[label=\textup{(\roman*)}]
\item Is $\mathcal R_\Theta$ non-empty?
\item If $\mathcal R_\Theta\ne\varnothing$, does one have
$\gcd\mathcal R_\Theta=N_g$?
\end{enumerate}
\end{question}

\Needspace{8\baselineskip}
\subsection{A Torelli conjecture}
\label{subsec:torelli-conjecture}

By Theorem~\ref{thm:egv-torelli}\textup{(i)}, the category
$\EGV_d(A)$ determines $g$ and the unordered pair $\{d,g-d\}$
for $0<d<g$. Applying the ordinary Fourier--Mukai transform on
either side as in Subsection~\ref{subsec:egv-torelli}, we may
therefore take the same support dimension $d\le g/2$ on both
sides. Part~\textup{(ii)} of the theorem treats $d=1$ for $g\ge3$.
We conjecture the following extension to higher support dimensions.

\begin{conjecture}\label{conj:egv-torelli}
Let $A$ and $B$ be complex abelian varieties of dimension $g$,
let $2\le d\le g/2$, and let
\[
 \Psi:\EGV_d(A)\xrightarrow{\sim}\EGV_d(B)
\]
be a $\mathbb C$-linear exact equivalence. Then, after possibly replacing
$(B,\Psi)$ by $(\widehat B,\mathbb O_B\circ\Psi)$ if $2d=g$, there exists an
isomorphism of varieties $f:A\xrightarrow{\sim}B$ such that
\[
 f(\Supp F)=\Supp\Psi(F)\qquad\text{for every }F\in\EGV_d(A),
\]
where both supports are given their reduced structures.
\end{conjecture}

The option of replacing $B$ by its dual is necessary when $2d=g$. Indeed,
$\mathbb O_A$ then preserves the support dimension and takes all
translates of a fixed non-zero $F$ to twists of $\mathbb O_A(F)$.
These twists have the same support, whereas the translates of
$\Supp F$ vary.

\Needspace{10\baselineskip}
Together with Theorem~\ref{thm:egv-torelli}, the conjecture would
classify these categories up to $\mathbb C$-linear exact
equivalence. For $\dim A=\dim B=g\ge3$ and $0<d,e<g$ we would have
\[
 \EGV_d(A)\simeq_{\mathbb C}\EGV_e(B)
 \quad\Longleftrightarrow\quad
 \begin{cases}
 e=d \ \text{and}\ B\simeq A,\quad\text{or}\\
 e=g-d \ \text{and}\ B\simeq\widehat A.
 \end{cases}
\]
Here the isomorphisms of abelian varieties are unpolarized.
The reverse implication follows from transport by an isomorphism
and Theorem~A\textup{(iii)}.

\section*{Acknowledgments}
This manuscript was developed collaboratively by the author and ChatGPT Astra, based on a very rough draft by the author. The author checked all conclusions and takes responsibility for them.

\end{document}